\documentclass[11pt]{article}
\usepackage[utf8]{inputenc}

\usepackage{latexsym}
\usepackage{enumitem}
\usepackage[all]{xy}
\usepackage{amsmath, amsthm}
\usepackage{amssymb}
\usepackage{amsfonts}
\usepackage{color}
\usepackage{mathtools}
\usepackage[T1]{fontenc}
\usepackage{mathtools}
\usepackage{stmaryrd}
\usepackage{hyperref}
\usepackage{graphicx}
\usepackage{xcolor}
\hypersetup{colorlinks=true,urlcolor=blue,linkcolor=blue,citecolor=blue}

\usepackage{cite}

\newcommand {\Perf} {\mathsf{Perf}}

\newcommand {\QCoh} {\mathsf{QCoh}}

\newcommand {\CAlg} {\mathsf{CAlg}}
\newcommand {\Fib} {\mathsf{Fib}}
\newcommand {\Alg} {\mathsf{Alg}}
\newcommand {\Mod} {\mathsf{Mod}}
\newcommand {\Mon} {\mathsf{Mon}}
\newcommand {\LMod} {\mathsf{LMod}}

\newcommand{\Ind}{\mathsf{Ind}}
\newcommand{\Tan}{\s\text{-}\mathbf{Tan}^\Theta}
\newcommand{\Fun}{\mathsf{Fun}}

\newcommand{\colim}[1]{\underset{#1}{\mathrm{colim}}}

\newcommand{\heart}{\ensuremath\heartsuit}

\newcommand{\W}{\mathbb{W}}

\newcommand{\ZZ}{\mathbb{Z}}
\newcommand{\NN}{\mathbb{N}}

\newcommand {\C} {\mathcal{C}}
\newcommand {\F} {\mathcal{F}}

\newcommand {\A} {\mathcal{A}}
\newcommand {\M} {\mathcal{M}}
\newcommand{\D}{\mathcal{D}}
\newcommand{\B}{\mathcal{B}}

\newcommand{\IP}{\mathbf{IP}}

\newcommand {\Map} {\mathbf{Map}}

\newcommand {\Parf} {\mathsf{Perf}}

\newcommand {\rh} {\mathbb{R}\underline{Hom}}

\newcommand {\OO} {\mathcal{O}}

\newcommand {\Spec} {\mathbf{Spec}}

\newcommand  {\dg}     {\mathbf{dg}}
\newcommand  {\scdg}     {\mathbf{sc}}

\newcommand {\scat} {\s\text{-}\mathbf{Cat}}

\newcommand  {\St}     {\mathbf{St}}
\newcommand  {\Aff}     {\mathbf{Aff}}

\newcommand  {\Sym}   {\mathrm{Sym}}
\newcommand  {\LSym}   {\mathrm{LSym}}
\newcommand  {\LGamma}   {\mathrm{L}\Gamma}

\newcommand{\s}{\infty}

\newcommand{\E}{\mathbb{E}}

\newcommand {\T} {\mathbb{T}}

\newcommand{\WW}{\mathbb{W}}
\newcommand{\PP}{\mathbb{P}}

\newcommand{\mcat}{\s\text{-}\mathbf{Cat}^\mu}
\newcommand{\tcat}{\s\text{-}\mathbf{Cat}_{pr}^\Theta}
\newcommand{\atcat}{\s \text{-} \mathbf{Cat}^{\Theta,\mathrm{alg}}}
\newcommand{\ratcat}{\s \text{-} \mathbf{Cat}^{\Theta,\mathrm{rig}}}

\newcommand{\TCAlg}{\Theta\text{-}\Alg}
\newcommand{\LCAlg}{\LSym\text{-}\Alg}
\newcommand{\dgcat}{\mathbf{dgcat}}
\newcommand{\sccat}{\mathbf{sccat}}
\newcommand{\ascat}{\s\text{-}\mathbf{Cat}^{\mathrm{alg}}}
\newcommand{\gscat}{\s\text{-}\mathbf{Cat}^{\mathrm{geo}}}
\newcommand{\mgscat}{\s\text{-}\mathbf{Cat}^{\mu,\mathrm{geo}}}
\newcommand{\tgscat}{\s\text{-}\mathbf{Cat}^{\Theta,\mathrm{geo}}}

\newcommand{\hotimes}{\widehat{\otimes}}

\theoremstyle{plain}
\newtheorem{thm}{Theorem}[section]
\newtheorem{prop}[thm]{Proposition}
\newtheorem{lem}[thm]{Lemma}

\newtheorem{cor}[thm]{Corollary}

\theoremstyle{definition}
\newtheorem{df}[thm]{Definition}

\newtheorem{rmk}[thm]{Remark}

\newtheorem{nota}[thm]{Notation}

\title{Algebraic $\s$-categories, $\Theta$-categories and Tannakian duality}
\author{Joost Nuiten, Bertrand Toen, Gabriele Vezzosi}
\date{December 2026}

\begin{document}

\maketitle

\begin{abstract}
	This work is a follow-up of \cite{nuitentoen}. We introduce the notion of
	\emph{algebraic} $\Theta$-categories, a refined version of $\Theta$-categories which is better behaved for $\s$-categories of algebro-geometric origin.
	Using this, we prove a general Tannakian duality statement for algebraic Tannakian $\Theta$-categories over a general base
	ring, including the non-neutral case.
\end{abstract}

\tableofcontents

\phantomsection
\addcontentsline{toc}{section}{Introduction}
\section*{Introduction}

The present work is a follow up to \cite{nuitentoen}. Its main purpose is to introduce the notion of \emph{algebraic $\Theta$-category}, which is
a refinement of the notion of $\Theta$-category, and to prove a full version of the Tannakian duality theorem in the
$\s$-categorical context, including the non-neutral case over
arbitrary ground rings. By doing so we obtain stronger versions of the partial results proved in \cite{nuitentoen}. \\

\textbf{Tannakian duality for $\s$-categories.} The standard Tannakian duality has been established, following Grothendieck, Saavedra, and Deligne,
for tensor abelian categories over a base field (see e.g. \cite{Deligne}). The idea that this duality can be
also extended to the derived or $\s$-categorical setting is an old story and goes back to a letter of Grothendieck to Verdier from 1966
(see \cite{GrothendieckVerdier}).
More recently, partial results have been obtained
by Jacob Lurie,  James Wallbridge and Isamu Iwanari (see \cite{arXiv:1204.5787,LurieTan,zbMATH06902492}),
but restricted to a base field of characteristic zero. Over more general bases, particularly in the positive and mixed characteristic
settings, general obstructions prevent to have a reasonable form of the Tannakian duality solely based on the notion of symmetric monoidal
$\s$-categories. We refer the reader to the introduction of
\cite{nuitentoen} for more explanations on this particular point. The notion of $\Theta$-category has been introduced precisely as an enrichment of the
notion of symmetric monoidal $\s$-categories suited to provide a stronger relationship with stacks and derived stacks and hopefully to obtain
Tannakian duality statements over arbitrary base rings. Unfortunately, the results of \cite{nuitentoen} are only partial and unsatisfactory
and it has been realized by the authors that the notion of $\Theta$-categories is yet not strong enough. This has motivated us to develop the content
of the present work by enriching further the notion of $\Theta$-categories so that a satisfactory Tannakian duality theorem can be established. \\

\textbf{Geometric/Algebraic $\s$-category theory.} One important drawback of the notion of $\Theta$-categories is the fact that
it does not make sense for small $\s$-categories. It is then particularly complicated, if not impossible,
for $\Theta$-structures to interact nicely with fully dualizable objects, which is one of the necessary features during the proof of the Tannakian
duality theorem. A different,
but related, problem is the absence of change of base rings: for a morphism of rings $k \to k'$,
a $\Theta$-structure on a $k$-linear $\s$-category $\C$, does not define
an induced $\Theta$-structure on the base change $k'$-linear $\s$-category $C\otimes_k k'$. This second problem is particularly important
for the non-neutral case of the Tannakian duality for which base changing along a flat cover turns out to be necessary to reduce the statement to
the neutral case.

In the present work we solve these two problems by introducing the notion of \emph{geometric $\s$-categories over a ring $k$}. This provides a setting suited to deal with
$\s$-categories of algebro-geometric origin, and we think can be a useful notion outside of the Tannakian formalism.
We then combine this with the $\Theta$-structures of \cite{nuitentoen} and obtain this way the notion of \emph{geometric $\Theta$-categories},
which is the core of the present work. By definition, a geometric $\s$-category is a family of $\s$-categories
parametrized by derived rings, i.e. a functor $\C : \LCAlg_k \to \scat$, from the $\s$-category of $k$-linear $LSym$-algebras to the
$\s$-category of $\s$-categories. The fact that geometric $\s$-categories can be
naturally base changed along any maps $k \to k'$ is therefore built-in their definition. The geometric $\s$-categories form a nice $(2,\s)$-category in which the general
framework of \cite{nuitentoen} can be reinjected, and which naturally leads to the notion of \emph{geometric $\Theta$-categories}, which now come
equipped, again almost by definition, with base change constructions.

We further restrict the class of geometric $\s$-categories by imposing some extra conditions. We first isolate
the class of \emph{algebraic $\s$-categories} over $k$, which are the functors of the form $k \to \C \otimes_k k'$ for
some $k$-linear $\s$-category $\C$. More importantly, we introduce
the class of \emph{algebraic functors} between algebraic $\s$-functors, which are functors $f$ that admits a
\emph{polynomial decomposition} $f \simeq \oplus_i f_i$ where each $f_i$ is given by an (strict) \emph{homogeneous polynomial functor of degree $i$}.
We note here that the notion of polynomial functor used in this work is not the notion coming from Goodwillie calculus,
but rather the notion of \emph{strict polynomial functors}, introduced for instance by Friedlander-Suslin in \cite{zbMATH01026485}, suitably
extended to the $\s$-categorical setting. Algebraic $\Theta$-categories are then defined accordingly by imposing that the
monad defining the $\Theta$-structure, which is a geometric monad by definition, is furthermore assumed to be
an \emph{algebraic monad}. As such, it decomposes canonically along its polynomial degrees, and each homogeneous
pieces can then be imposed some conditions, for instance to preserve fully dualizable objects. This is the key new feature of algebraic
$\Theta$-structures as opposed to the $\Theta$-structures on \cite{nuitentoen}.  \\

\textbf{Tannakian duality.} With the notion of algebraic $\Theta$-categories at our disposal we proceed to the
Tannakian duality theorem. We introduce the notion of \emph{rigid algebraic $\Theta$-categories with
	compatible $t$-structures} over some base ring $k$. We establish the existence of an adjunction
between those and the $\s$-category of (here underived) stacks over $k$. One side of this adjunction
sends such an algebraic $\Theta$-category $\C$ to its stack of fiber functors
$\Fib_k^\Theta(\C)$ (see \ref{dfib}). In the other direction, any derived stack $X$ over $k$ defines
an algebraic $\Theta$-category with $t$-structure $IP^\Theta(X)$ whose underlying  $\s$-category
is the $\s$-category of ind-perfect complexes on $X$ (see definition \ref{d13}). These two constructions
are adjoints and thus for any rigid algebraic $\Theta$-category with compatible $t$-structure
we have a canonical algebraic $\Theta$-functor induced by adjunction
$$\C \to \IP^\Theta(\Fib_k^\Theta(\C)).$$
Our Tannakian duality statement is two-fold (see \ref{ttan}): its provides conditions on $\C$ insuring that the
above adjunction is an equivalence, and it also describes, under these conditions, the stack
$\Fib_k^\Theta(C)$ as a \emph{Tannakian gerbe}
(which form a very special class of stacks). As a result, the $\s$-functor $\Fib_k^\Theta$, sending
a Tannakian $\Theta$-category to its stack of $\Theta$-fiber functors,
becomes fully faithful.

It should be noted here that Theorem \ref{ttan} is proven in the general non-neutral case. It has appeared to us
that the correct definition of a fiber functor over some flat extension $k'$ of the base ring $k$ is not quite
what one would first expect. Indeed, such a functor is usually defined as a $t$-exact and conservative
$\omega: \C \to \D(k')$, but the correct definition includes the stronger condition that
the functor $\omega\otimes_k k' : \C\otimes_k k' \to \D(k')$, induced by base change,
remains $t$-exact and conservative (see \ref{d16}). It should be noted that when $k$ and $k'$ are fields
these two conditions are equivalent, and that statement is precisely the content of the gap in Saavedra's thesis
which is fixed by Deligne in \cite{Deligne}. Over arbitrary rings the two notions diverge and only the stronger notion turns out to
be reasonable (see remark \ref{r4} and the comment before). \\

\textbf{Future works.} We have not included the typical applications of Tannakian duality, and these will be studied elsewhere. Let us mention
however that it applies notably in the context of the schematization construction (see e.g. \cite{zbMATH05292808,chaff,MR4191417}) over general base rings, but also
to more exotic situations such as the \emph{exponential sheaf theory} of \cite{zbMATH05380327,arXiv:2211.17247}, as well as in the motivic setting. \\

\textbf{Acknowledgements.} We thank Lukas Brantner for some discussions about the content of \cite{nuitentoen} during which
he suggested to use some form of Goodwillie calculus to improve the notion of $\Theta$-structure. This suggestion has been obviously decisive to us. \\

\textbf{IA disclosure.} An LLM has been used (unsuccessfully) to correct typos.

\section{Notations}\label{sec:notations}

\begin{itemize}
	\item \emph{$\s$-category} means $(\s,1)$-category.
	\item $\T$ is the $\s$-category of spaces and $\scat$ is the $(\s,2)$-category of $\s$-categories.
	\item $\dg_k$ the $\s$-category of dg-modules over $k$, also denoted by $\D(k)$. Similarly, $\scdg_k$ is the $\s$-category of simplicial-cosimplicial modules.
	\item $\dgcat_k$ the $\s$-category of $k$-linear dg-categories.
	\item For a small dg-category $\C$ we have $\D(\C)$ the $\s$-category of $\C$-dg-modules (quasi-isomorphisms inverted), as well as
	      $\D_{dg}(\C)$ the dg-category of $\C$-dg-modules (quasi-isomorphisms inverted as well).
	\item For two small dg-categories we have an $\s$-category of dg-functors
	      $\Fun_{\dgcat_k}(\C,\D)$.
	\item Any dg-category $\C$ defines an underlying $\s$-category $|\C|$, and if $\C$ is compactly generated
	      then $|\C|$ is a stable $\s$-category of the form $\Ind(|\C_c|)$, where $\C_c \subset \C$ denotes the full sub-dg-category
	      of compact objects. We will sometimes omit the $|-|$ symbol and denote by
	      the underlying $\s$-category of a dg-category $\C$ simply by $\C$.
	\item We have
	      $$|\rh_k(\C,\D)| \simeq \Fun_{\dgcat_k}(\C,\D).$$
	\item For an $\s$-category $\C$ we denote by $\Map_\C(x,y)$ the mapping space between two objects
	      $x$ and $y$. When $\C$ is furthermore a $(\s,2)$-category, the $\s$-category of morphisms between $x$ and $y$
	      will be denoted by $\Fun_\C(x,y)$.
\end{itemize}

\section{Reminders on \texorpdfstring{$\LSym$}{} and \texorpdfstring{$\LGamma$}{}-operations}\label{sec:GammaOperations}

This section gathers reminders on the derived symmetric and divided powers constructions and their 
basic properties. We will mainly use the simplicial-cosimplicial approach of \cite{MR5003477} as it seems to us the
more direct and economical.

\subsection{Simplicial-cosimplicial \texorpdfstring{$k$}{k}-modules}

We denote by $\Mod_k^{sc}$ the category of simplicial-cosimplicial $k$-modules. An object in
$\Mod_k^{sc}$ will be denoted by $E_*^*$, where the lower index $q$ denotes the degree in the
simplicial direction, and the upper index $p$ the degree in the cosimplicial direction.
We have a totalization functor
$Tot : \Mod_k^{sc} \to C(k)$
sending $E_*^* \in \Mod_k^{sc}$ to the total cochain complex $Tot(E^*_*)$, defined in degree $n$ by
$$
Tot(E_*^*)^n = \bigoplus_{p-q=n} E_{q}^p.
$$
The category $\Mod_k^{sc}$ admits a model structure such that $Tot$ is a left Quillen equivalence
(when $C(k)$ is endowed with the projective model category structure). 
The equivalences for this model category structure
are defined via the functor $Tot$. The cofibrations are the maps $E_*^*\to F^*_*$ such that $E_n^*\to F_n^*$ is a cofibration in the model category of cosimplicial modules for each $n\in \Delta^{op}$. Equivalently, the map $Tot(E_n^*)\to Tot(F_n^*)$ of normalized complexes is a projective cofibration for each $n\in \Delta^{op}$.
Consequently, the cofibrant objects in $\Mod_k^{sc}$ are (in particular) levelwise
projective $k$-modules.
For more details, we refer
to \cite{MR5003477}, where the totalization functor is denoted by $Tot^\oplus$.

We endowe the category $\Mod_k^{sc}$ with its natural symmetric monoidal structure, 
defined levelwise in the simplicial and cosimplicial
direction
$$(E^*_* \otimes F_*^*)_q^p := E_q^p \otimes F_q^p.$$

\begin{lem}\label{lsc0}
The functor $Tot$ comes equipped with a natural non-symmetric lax-monoidal structure, whose structure maps
$$
Tot(E)\otimes Tot(F) \to Tot(E\otimes F)\qquad\qquad k\to Tot(k)
$$
are equivalences for all $E$ and $F$ in $\Mod_k^{sc}$.
\end{lem}

\begin{proof}[Proof of the lemma]
To describe the lax-monoidal structure, we first use the total complex in
the cosimplicial direction $Tot^c : \Mod_k^{sc} \to C(k)^s$. This totalisation functor
is (non-symmetric) lax-monoidal by using the dual Alexander--Whitney maps.
We can then compose this with the totalisation functor in the simplicial direction
$Tot^{s} : C(k)^s \to \text{2-}C(k)$
which produces from a simplicial object in $C(k)$ a bi-complex of $k$-modules.
This simplicial totalisation is lax-monoidal using the Eilenberg-Zilber maps.
Finally, we have the functor
$\int : \text{2-}C(k) \to C(k)$ sending a bicomplex to its total complex (using the direct sum), which has a natural lax-monoidal structure
according to \cite[\S 1.2.2, 1.2.3]{zbMATH03355180}. As our functor $Tot$ is obtained
as the composition of the three above functors, we deduce that it carries a natural (non-symmetric) lax-monoidal
structure. Inspection of each of these individual functors shows that
$E$ and $F$ in $\Mod_k^{sc}$ the natural morphism
$$Tot(E)\otimes Tot(F) \to Tot(E\otimes F)$$
is a chain homotopy equivalence, so in particular a quasi-isomorphism. The natural map $k\to Tot(k)$
is easily seen to be a quasi-isomoprhism.
\end{proof}

\begin{rmk}\label{rsc0}
The lax-monoidal structure on $Tot : \Mod_k^{sc} \to C(k)$ induces, after inverting
		      weak equivalences, a lax-monoidal $\s$-functor
		      $$Tot : \scdg_k \to \dg_k.$$
		      Lemma \ref{lsc0} shows that this lax-monoidal structure on the $\s$-functor $Tot$ is in fact a monoidal structure.
		      Since $Tot$ is a left Quillen equivalence by \cite{MR5003477}, the above $\s$-functor
		      is a monoidal equivalence of $\s$-categories.
\end{rmk}

\begin{lem}\label{lsc1}
	The symmetric monoidal structure on $\Mod_k^{sc}$ defines a symmetric monoidal model category which is combinatorial and
	satisfies the monoid axiom of \cite[Def. 3.3]{zbMATH01463619}.
\end{lem}

\begin{proof}[Proof of the lemma]
The model category $\Mod_k^{sc}$ is clearly combinatorial. To prove that the monoidal structure on $\Mod_k^{sc}$ is compatible with the model category structure
in the sense of \cite[Def. 4.2.6]{hov}, first note that the unit $k$ is cofibrant. We therefore only need to check that
$\otimes : \Mod_{k}^{sc} \times \Mod_{k}^{sc} \to \Mod_k^{sc}$ is a Quillen bi-functor.
For this, let
$i : A \to B$ and $j : C \to D$ be two cofibrations in $\Mod_{k}^{sc}$, and let us prove that the morphism
$$i\Box j : A \otimes D \coprod_{A\otimes C}B\otimes C \to B\otimes D$$
remains a cofibration. Using the levelwise description of cofibrations given above (see also \cite[Lem.~5.7]{MR5003477}), the map $i\Box j$ remains a cofibration because the model category of cosimplicial modules is a monoidal model
category for the levelwise tensor product.

If we assume furthermore that either $i$ or $j$ is a weak equivalence, then $Tot(i\Box j)$ is weakly equivalent to $Tot(i) \Box Tot(j)$ by Lemma \ref{lsc0}. As $Tot$ is a left Quillen functor and $C(k)$ is monoidal model category, this second map is an equivalence.
The monoid axiom follows from a similar argument, using Lemma \ref{lsc0} and
the fact that $Tot$ is a left Quillen functor.
\end{proof}

\begin{rmk}\label{rsc1}
The monoidal structure on $Tot : \scdg_k \to \dg_k$ can be promoted into a symmetric monoidal structure by the following general observation. Suppose that $\C$ and $\D$ are presentable symmetric monoidal $\s$-categories and that $f\colon \C\to \D$ is a symmetric lax-monoidal $\s$-functor. The $\s$-functor
$$
Tot : \C^{sc}\to \D ; \quad X_*^* \mapsto \colim{p \in\Delta^{op}}\underset{q \in \Delta}{\lim}X_p^q$$
then inherits a symmetric lax-monoidal structure, where the $\s$-category $\C^{sc}$ of simplicial-cosimplicial objects is endowed with the levelwise tensor product. Indeed, because $\Delta^{op}$ is a sifted category, the limit $\s$-functor is lax symmetric monoidal and the colimit $\s$-functor is symmetric monoidal (since $\D$ is closed symmetric monoidal).
		      
We now note that the $\s$-functor
		      $Tot : \Mod_k^{sc}\to C(k) \to \dg_k$ is of the above form. The resulting symmetric lax-monoidal structure descends to a symmetric lax-monoidal structure on $Tot : \scdg_k\to \dg_k$. It is easy to check that this is a refinement of the monoidal structure induced from the lax-monoidal
		      structure on the left Quillen functor $Tot$. In particular, $Tot : \scdg_k\to \dg_k$ will be considered as 
              a (strong) symmetric monoidal $\s$-functor.
\end{rmk}

\subsection{The \texorpdfstring{$\LSym$}{} and \texorpdfstring{$\LGamma$}{} filtered \texorpdfstring{$\s$}{}-monads}\label{subsec:GradedMonads}

Fix a commutative ground ring $k$. For a projective $k$-module $E$ of finite rank we denote by
$Sym^{q}(E)$ the usual (underived) $q$-th symmetric power of $E$ (using co-invariants)
$$Sym^q(E) := (E^{\otimes q})_{\Sigma_q}.$$
Dually, the $\Gamma$-powers of $E$ are defined (using invariants) by
$$\Gamma^q(E) := (E^{\otimes q})^{\Sigma_q}.$$
As $E$ is projective of finite rank, both $Sym^q(E)$ and
$\Gamma^q(E)$ are again projective of finite rank, and are related by
natural duality isomorphisms
$$\Gamma^q(E^\vee) \simeq (Sym^q(E))^\vee \qquad \Gamma^q(E)^\vee \simeq Sym^q(E^\vee).$$
Let us recall some basic additional structures on these operations.
\begin{enumerate}[label=(\alph*)]
\item The operations $Sym^q$ and $\Gamma^q$ have an exponential structure: there are natural isomorphisms
$$
Sym^q(E\oplus F) \cong \bigoplus_{q_1+q_2=q} Sym^{q_1}(E)\otimes Sym^{q_2}(F)
$$
and likewise for $\Gamma^q$ (by duality), subject to standard associativity and unit conditions.

\item The operations $Sym^q$ and $\Gamma^q$ are, respectively, co-lax and lax symmetric monoidal with respect to the tensor product
of $k$-modules:  they come equipped with functorial morphisms
$$Sym^{q}(E\otimes F) \to Sym^{q}(E) \otimes \Sym^q(F) \qquad
	\Gamma^q(E)\otimes \Gamma^q(F) \to \Gamma^q(E\otimes F),$$
as well as unit isomorphisms
$$Sym^q(k) \simeq k \qquad \Gamma^q(k) \simeq k,$$
satisfying the standard associativity, commutativity and unit conditions.

\item For each decomposition $r=p_1q_1+\dots+p_nq_n$ with all $p_i\geq 1$, there is a natural map
$$
\theta_{p_i, q_i}\colon Sym^{p_1}(Sym^{q_1}(E))\otimes \dots\otimes Sym^{p_n}(Sym^{q_n}(E))\longrightarrow Sym^r(E).
$$
This map is constructed using the natural inclusion $\prod_{i=1}^n\Sigma_{p_iq_i}\hookrightarrow \Sigma_r$ induced by the partition of $r$ into $n$ classes, together with the natural maps $\Sigma_{q_i}\wr \Sigma_{p_i}\to \Sigma_{p_iq_i}$. The maps $\theta_{p_i, q_i}$ satisfy standard associativity and unit conditions.

Passing to duals, we obtain canonical maps
$$
\theta_{p_i, q_i}^\vee\colon \Gamma^r(E)\longrightarrow \Gamma^{p_1}(\Gamma^{q_1}(E))\otimes\dots\otimes \Gamma^{p_n}(\Gamma^{q_n}(E))
$$
for each decomposition as above, satisfying standard co-associativity and co-unit conditions. These can also be understood as the maps on invariants induced by $(\Sigma_{q_1}\wr \Sigma_{p_1})\times \dots\times (\Sigma_{q_n}\wr \Sigma_{p_n})\to \Sigma_{p_1q_1+\dots+p_nq_n}$.
\end{enumerate}
The multiplicative structure in (c) can be described more conveniently in terms of the functors
$$
Sym^{\leq q} = \bigoplus_{p\leq q} Sym^p, \qquad\qquad\Gamma^{\leq q} = \bigoplus_{p\leq q} \Gamma^p.
$$
Using the exponential property (a), the maps in (c) then endow the families $\{Sym^{\leq q}\}_{q}$ and $\{\Gamma^{\leq q}\}_q$ with the structure of a filtered monad and a cofiltered comonad in the sense of \cite[\S 4.1]{raksit2020}: they define (op)lax monoidal functors
\begin{align*}
Sym^{\leq *}\colon (\NN_{\leq}, \times) \xrightarrow{\otimes\text{-}lax} &\ \Fun(Proj^{ft}_k, Proj^{ft}_k)\\
\Gamma^{\leq *}\colon (\NN^{op}_{\leq}, \times) \xrightarrow{\otimes\text{-}oplax} &\ \Fun(Proj^{ft}_k, Proj^{ft}_k)
\end{align*}
where $(\mathbb{N}_{\leq}, \times)$ is the poset of natural numbers ordered by inclusion, with monoidal structure given by the product. Each $\Gamma^{\leq q}$ inherits a component-wise lax monoidal structure (a co-lax monoidal structure for $\Sym^{\leq q}$)
$$\Gamma^{\leq q}(E) \otimes \Gamma^{\leq q}(F) \longrightarrow \bigoplus_{i\leq q} \Gamma^i(E)\otimes\Gamma^i(F) \longrightarrow \Gamma^{\leq q}(E\otimes F),$$
with unit given by the diagonal map
$$k \longrightarrow \Gamma^{\leq q}(k) = \bigoplus_{i\leq q}\Gamma^i(k)\simeq \bigoplus_{i\leq q}k.$$

The functors $Sym^{q}$ and $\Gamma^q$ can be extended by filtered colimits to flat modules, and in particular to projective modules of infinite type. They can then be extended levelwise to simplicial-cosimplicial $k$-modules:
the operations $\Gamma^q$ and $Sym^q$ defined on projective modules then induce
endofunctors on the full sub-category $(\Mod^{sc}_k)^{proj}$ of levelwise projective objects in $\Mod^{sc}_k$.
These endofunctors preserve weak equivalences of objects in $(\Mod^{sc}_k)^{proj}$, and
by inverting weak equivalences we obtain a family of endofunctors of the
$\s$-category of simplicial-cosimplicial $k$-modules
$$\LGamma^q, \LSym^q : \scdg_k \to \scdg_k \qquad q\geq 0.$$
Using the equivalence of $\s$-categories $Tot : \scdg_k \to \dg_k=\D(k)$, we
obtain a corresponding families of endofunctors of $\D(k)$
$$\LGamma^q, \LSym^q : \D(k) \to \D(k) \qquad q\geq 0.$$
These operations preserve perfect complexes and commute with sifted colimits. They are also related via duality: for any perfect complex $E \in \D(k)$
there are natural equivalences in $\D(k)$
$$
\LGamma^q(E^\vee) \simeq (\LSym^q(E))^\vee \qquad \LGamma^q(E)^\vee \simeq \LSym^q(E^\vee).
$$
The structures (a)-(c) above now extend naturally to $\LSym^q$ and $\LGamma^q$. For example, we obtain a filtered $\s$-monad and a cofiltered $\s$-comonad
\begin{align*}
\LSym^{\leq *}\colon (\NN_{\leq}, \times) \xrightarrow{\otimes\text{-}lax} & \ \Fun(\D(k), \D(k))\\
\LGamma^{\leq *}\colon (\NN^{op}_{\leq}, \times) \xrightarrow{\otimes\text{-}colax} & \ \Fun(\D(k), \D(k)).
\end{align*}
As the $Tot$ equivalence $\scdg_k \simeq \dg_k$ is a symmetric monoidal
equivalence, the functors $\LGamma^{\leq q}$ and $\LSym^{\leq q}$ come equipped with natural lax and co-lax monoidal structures
with respect to the symmetric monoidal structure $\otimes_k$ on $\D(k)$ induced
by the derived tensor product of complexes.

\begin{rmk}
Using the above simplicial-cosimplicial models, one sees that the filtered endofunctor $\LSym^{\leq *}$ comes with a natural splitting of its filtration, i.e.\ with natural equivalences $\LSym^{\leq q+1}\simeq\LSym^{\leq q}\oplus \LSym^{q+1}$. However, it is not so simple to describe the monad structure at the level of the graded endofunctor $\LSym^{*}$, because the functors $\LSym^q$ do not preserve direct sums (which is why we needed to use the exponential structure (a) in the above discussion).
\end{rmk}

Taking the (filtered) colimit of the filtered $\s$-monad $\LSym^{\leq *}$ on $\D(k)$, we obtain an $\s$-monad $\LSym$ on $\D(k)$ (sending $E$ to $\bigoplus_i \LSym^i(E)$). The $\s$-category
of algebras over $\LSym$ is denoted by $\LCAlg_k$ and its objects are called\footnote{They are also called \emph{derived commutative $k$-algebras} in the literature, see \cite{raksit2020}.}
\emph{$k$-linear $\LSym$-algebras}. By \cite[Cor.~5.29]{MR5003477} the $\s$-category
$\LCAlg_k$ can be described as the localization along the (projective) weak equivalences of the category
of simplicial-cosimplicial commutative $k$-algebras.

By construction, the filtered monad $\LSym^{\leq *}$ receives a canonical morphism
from the filtered $\E_\s$-monad $\Sym^{\leq *}_{\E_\s}$ defined via
$$\Sym^n_{\E_\s}(E) := (E^{\otimes n})_{h\Sigma_n}.$$
After taking colimits, we obtain this way a morphism of monads $\Sym_{\E_\s} \to \LSym$ which  can be used to define a forgetful $\s$-functor from $\LSym$-algebras to $\E_\s$-algebras. This allows us to see any $\LSym$-algebra $A$ as an $\E_\s$-algebra called the \emph{underlying} $\E_\s$-algebra of $A$. In particular, for any
$A \in \LCAlg_k$ we will denote by $\D(A)$ the $\s$-category of modules over the underlying
$\E_\s$-algebra of $A$, equipped with its natural symmetric monoidal structure $\otimes_A$.\\

The above construction of the operations $\LSym^*$ and $\LGamma^*$ then remains valid with very little change when
$k$ is replaced by a general $\LSym$-algebra $A$ in $\D(k)$. According to \cite[Thm.~5.26]{MR5003477} $A$ can be written
as the totalization of a simplicial-cosimplicial commutative ring $A_*^*$. We can then redo the previous constructions
by replacing $\Mod_k^{sc}$ with $\Mod_{A_*^*}^{sc}$ of simplicial-cosimplicial $A_*^*$-modules.
To summarize, for any $\LSym$-algebra $A$, and its corresponding symmetric monoidal
$\s$-category of $A$-modules $\D(A)$, we thus obtain the following objects.
\begin{enumerate}[label=(\roman*)]
	\item A filtered $\s$-monad $\LSym_A^{\leq *}$ on $\D(A)$.
	\item A co-filtered $\s$-comonad $\LGamma_A^{\leq *}$ on $\D(A)$.
	\item Symmetric, associative and unital oplax-monoidal structures
	      $$\LSym_A^*(E\otimes_A F) \to \LSym_A^*(E)\otimes \LSym_A^*(F).$$
	\item Symmetric, associative and unital lax-monoidal structures
	      $$\LGamma_A^*(E) \otimes \LGamma_A^*(F) \to \LGamma_A^*(E\otimes F).$$
\end{enumerate}

\begin{rmk}\label{rhopfmonad}
	Using the above strict simplicial-cosimplicial models, one can construct further
	compatibility data between the structures above. For instance,
	$\LSym^{\leq *}_A$ is in fact a \emph{filtered Hopf monad on $\D(A)$}: it has the structure of a lax monoidal $\s$-functor
	$(\NN_{\leq},\times) \to \Fun^{\otimes-lax}(\D(A),\D(A))$, where $\Fun^{\otimes-lax}(\D(A),\D(A))$ is the monoidal $\s$-category of
	symmetric lax-monoidal endo-functors of $(\D(A), \otimes_A)$.
	
\end{rmk}

If $k \to R$ is a morphism of commutative rings, and $E$ is a projective $k$-module
we have canonical isomorphisms of $R$-modules
$$R\otimes_k (E^{\otimes_k q}) \simeq (R\otimes_k E)^{\otimes_R q},$$
which after taking invariants and coinvariants induces canonical isomorphisms of $R$-modules
$$R\otimes_k \Gamma^q_k(E) \simeq \Gamma_R^q(R\otimes_k E) \quad R\otimes_k Sym^q_k(E) \simeq Sym_R^q(R\otimes_k E).$$
Extending these isomorphisms to simplicial-cosimplicial modules provides, for any
morphisms of $\LSym$-algebras $A \to B$, functorial equivalences of graded objects in $\D(A)$
\begin{equation}\label{bcgammaandsym}B\otimes_A \LGamma^*_A(E) \simeq \LGamma_{B}^*(B\otimes_A E) \quad B\otimes_A \LSym^*_A(E) \simeq \LSym^*_{B}(B\otimes_A E)\end{equation}
expressing the fact that the $\LSym^*$ and $\LGamma^*$ operations are \emph{stable under change of base rings}.\\

To finish this part, let us consider the limit of the tower of functors $\LGamma_A^q$. For our purposes, it will be convenient to consider the limit in the $\infty$-category of ind-pro-perfect complexes
$$
\D_{ipp}(A):=\mathsf{Ind}(\mathsf{Pro}_\omega(\Perf(A))).
$$
Here we only use the countable pro-completion of $\Perf(A)$ (which is a small $\s$-category), so that the resulting $\s$-category is presentable. Note that there is a canonical fully faithful colimit-preserving functor $\D(A)\hookrightarrow \D_{ipp}(A)$, induced by $\Perf(A)\subset \mathsf{Pro}_\omega(\Perf(A))$. We will systematically use this to view modules as ind-pro-perfect complexes.
\begin{df}\label{dgam}
For any $\LSym$-algebra $A$ in $\D(k)$ and each $E \in \Perf(A)$, let us define
$$
\LGamma_A^{\infty}(E) :=``\lim_q"\LGamma_A^{\leq q}(E) \in \mathsf{Pro}_\omega(\Perf(A)). 
$$
to be the pro-object defined by the
natural projections $\LGamma_A^{\leq q+1}(E) \to \LGamma_A^{\leq q}(E)$. 
We extend this by filtered colimits to all $A$-modules: for any $E\in \D(A)$, we define
$$
\LGamma_A^{\infty}(A) = ``\colim{E'\to E}" \LGamma_A^\infty(E')\in \mathsf{Ind}(\mathsf{Pro}_\omega(\Perf(A)))
$$
where the colimit is taken over all $E'\to E$ with $E'\in \Perf(A)$.
\end{df}
The symmetric monoidal structure on $\Perf(A)$ extends by filtered limits and filtered colimits to a symmetric monoidal structure on $\D_{ipp}(A)$. The lax symmetric monoidal structure on the $\s$-functors $\LGamma_A^{\leq q}$ then induces a natural
lax monoidal structure on $\LGamma_A^\infty$. For each $q$, there is a natural retract diagram of lax monoidal functors
$$
\Gamma_A^{q}\to \Gamma_A^{\infty}\to \Gamma_A^q
$$
where the left- and rightmost functors are constant pro-objects. Finally, we note that the comonadic structure on $\Gamma^{\leq *}_A$ can
also be extended to a give an $\s$-comonad $\LGamma_A^{\infty}$ on ind-pro-objects, but we will not use such an extension in the present work.

\subsection{Polynomial maps between complexes}\label{sec:PolynomialMaps}

We fix a base ($\ZZ$-linear\footnote{I.e. $k=\mathbb{Z}$, in the notations of the previous subsection.}) $\LSym$-algebra $A$.
When $E$ is a perfect $A$-module, and $F$ is any $A$-module, we have by duality
$$\Map_{\D(A)}(\LGamma_A^q(E),F) \simeq \Map_{\D(A)}(A,\LSym_A^q(E^\vee)\otimes_A F) \simeq DK(\LSym_A^q(E^\vee)\otimes_A F).$$
Here $DK$ stands for the Dold-Kan correspondence between complexes of abelian groups and simplicial abelian groups.
When $E$ is an object in $\D(A)$, written as a filtered colimit $E = \colim{i} E_i$ with $E_i$ perfect, we therefore have
\begin{align*}
\Map_{\D(A)}(\LGamma_A^q(E),F) &\simeq \lim_i \Map_{\D(A)}(A,\LSym_A^q(E_i^\vee)\otimes_A F)\\
&\simeq
	\lim_i DK(\LSym_A^q(E_i^\vee)\otimes_A F).
\end{align*}
\begin{df}\label{d1}
For two $A$-modules $E$ and $F$, the \emph{space of homogeneous polynomial maps of degree $q$} is the space
$$
\Map_A^{pol, q} = \Map_{\D(A)}(\LGamma_A^q(E),F).
$$
Similarly, we define the spaces of polynomial maps of degree $\leq q$ by
$$\Map_A^{pol, \leq q}(E,F) = \prod_{i\leq q}\Map_A^{pol,i}(E,F).$$
Finally, we define the space of \emph{polynomial maps} by
$$
\Map_A^{pol}(E, F) = \lim_{E_i\to E}\colim{q} \, \Map_A^{pol, \leq q}(E_i, F)
$$ 
where $E=\colim{i}\, E_i$ with $E_i$ perfect.
\end{df}

\begin{rmk}\label{polymapsviaGammainfinity}
	Using the ind-pro-object $\LGamma_A^{\s}$ introduced in Definition \ref{dgam},
	we have by definition of mapping spaces between ind-pro-perfect complexes that 
	$$
	\Map^{pol}(E,F) \simeq \Map_{\D_{ipp}(A)}(\LGamma_A^{\s}(E),F).
	$$
\end{rmk}
\begin{rmk}
	It is important to note that the notion of polynomial maps depends on the base $\LSym$-algebra $A$
	and is not an absolute notion. However, for sake of simplicity we will often avoid mentioning the base ring
	unless the situation is ambiguous and requires such specification.
\end{rmk}

We denote by $\LCAlg_A$ the $\s$-category of algebras over the $\LSym_A$ monad on $\D(A)$. This $\s$-category is also
naturally equivalent to the comma $\s$-category $A/\LCAlg_\ZZ$.
To any $E \in \D(A)$ we associate an $\s$-functor
\begin{equation}\label{DefOfW} \WW(E) : \LCAlg_A \to \T
\end{equation}
sending $A \to B$ to the simplicial set $\Map_{\D(A)}(A,B\otimes_A E) \simeq DK(B\otimes_A E)$.
The following result
shows that polynomial maps $E \to F$ between $A$-modules can be described as natural transformations
between the corresponding $\s$-functors $\WW(E) \to \WW(F)$.

\begin{prop}\label{p1}
	For two $A$-modules $E$ and $F$, there exists a functorial equivalence of spaces
	$$\Map(\WW(E),\WW(F)) \simeq \Map_A^{pol}(E,F),$$
	where the $\Map$ on the left hand side is taken in the $\s$-category $\Fun(\LCAlg_A,\T)$ of $\s$-functors $\LCAlg_A \to \T$.
\end{prop}

\begin{proof}
	By writing $E$ as a filtered colimit of perfect $A$-modules, we reduce immediately to the case where $E$ is perfect.
	In this case the $\s$-functor $\WW(E)$ is corepresented by the free $\LSym$-algebra $\LSym_A(E^\vee)$, and thus
	\begin{align*}
	\Map(\WW(E),\WW(F)) &\simeq \WW(F)(\LSym_A(E^\vee))\\
	&\simeq DK(\LSym_A(E^\vee) \otimes_A F) \simeq  \Map_A^{pol}(E,F)\end{align*}
	(where the last equivalence follows from writing the infinite direct sum $\oplus_{q\geq 0}$ as the filtered colimit over $q$ of its finite subsums $\oplus_{i\leq q}$).
\end{proof}

Let $E$ be a perfect $A$-module. Then there exists a \emph{universal polynomial pro-map} $s\colon E\leadsto \LGamma_A^{\infty}(E)$, that is, a universal system of polynomial maps $s_q\colon E\leadsto \LGamma_A^{\leq q}(E)$. This is simply the polynomial pro-map corresponding to the identity of $\LGamma_A^\infty(E)$ under the equivalence of Remark \ref{polymapsviaGammainfinity}.
By Proposition \ref{p1}, this polynomial map corresponds to a morphism of $\s$-functors
$$s : \WW(E) \longrightarrow \WW(\LGamma_A^\infty(E)),$$
where the target of the above morphism uses the pro-structure on $\LGamma_A^\infty(E)$, and
must be understood as $\lim_q \WW(\LGamma_A^{\leq q}(E))$. 

\begin{df}\label{UnivPol}
Let $E\in \D(A)$ be an $A$-module. We define the \emph{universal polynomial map}
$$
s\colon \W(E)\to \W(\LGamma^\infty_A(E))
$$
in $\Fun(\LCAlg_A, \T)$ to be the colimit over all $E'\in \Perf(A)/E$ of the universal maps $\W(E')\to \W(\LGamma^\infty_A(E'))$ described above.
\end{df}

Finally, we note that the base change property (\ref{bcgammaandsym}) of $\LSym^*$ and $\LGamma^*$ allows us to \emph{base-change} polynomial maps, as follows.
Let $A \to B$ be a morphism of $\LSym$-algebras.
If a polynomial map $E \to F$ between $A$-modules $E$ and $F$ is represented by a morphism of $A$-modules (for some $q$)
$$\LGamma_A^{\leq q}(E) \to F,$$
we produce by (\ref{bcgammaandsym}) a morphism of $B$-modules
$$\LGamma_B^q(B\otimes_A E) \simeq B\otimes_A \Gamma_A^{\leq q}(E) \longrightarrow B\otimes_A F,$$
and therefore a polynomial map (relative to $B$) $B\otimes_A E \to B\otimes_A F$. For a general polynomial map $E\to F$, one applies the above analysis to all restrictions along maps $E'\to E$ with $E'\in\Perf(A)$ and then takes the limit.
Using Proposition \ref{p1} we
can also describe this base change of locally polynomial maps in terms of natural transformations $\WW(E) \to \WW(F)$: it consists of restricting the $\s$-functors $\WW(E), \WW(F)$ along the natural forgetful $\s$-functor
$\LCAlg_B \to \LCAlg_A$ induced by the morphism $A \to B$.

Therefore, even though
polynomial maps are non-linear, they can still be base-changed along a morphism of $\LSym$-algebras. Morphisms
of $\LSym$-algebras $A \to B$ induce morphisms of spaces of polynomial maps
$$B\otimes_A - : \Map_A^{pol}(E,F) \longrightarrow \Map^{pol}_B(B\otimes_A E,B\otimes_A F).$$
$$B\otimes_A - : \Map_A^{pol,q}(E,F) \longrightarrow \Map^{pol,q}_B(B\otimes_A E,B\otimes_A F),$$
and the standard adjunction property carries over to the polynomial setting
$$\Map_{A}^{pol}(E,B\otimes_A F) \simeq \Map_{B}^{pol}(B\otimes_A E,B\otimes_A F).$$

\section{Geometric and algebraic \texorpdfstring{$\s$}{}-category theory}\label{sec:AlgebraicCategories}

We let $k$ be a base ($\mathbb{Z}$-linear) $\LSym$-algebra.

\subsection{Geometric \texorpdfstring{$\s$}{}-categories}\label{subsec:GeometricCategories}

We let $\scat_{pr}^L$ be the $(\s,2)$-category of presentable $\s$-categories and colimit preserving $\s$-functors.
A \emph{geometric $\s$-category over $k$} is an $\s$-functor
$$\C_{-} : \LCAlg_k \to \scat$$
such that for any $k$-linear $\LSym$-algebra $A$, $\C_A$ lies in $\scat_{pr}^L$, and for any
morphism $A \to B$ in $\LCAlg_k$ the $\s$-functor $\C_A \to \C_B$ is a left adjoint.

\begin{df}\label{d2}
	We define the \emph{$(\s,2)$-category of geometric $\s$-categories over $k$} to be the non-full sub-$(\s,2)$-category
	$$
	\gscat_k\hookrightarrow \Fun(\LCAlg_k,\scat)
	$$
	whose objects are geometric $\s$-categories, and where a morphism is a natural transformation
$\C \to \D$ between $\s$-functors $\C,\D : \LCAlg_k \to \scat$ such that for any $\LSym$-algebra $A$,
the induced $\s$-functor $f_A : \C_A \to \D_A$ preserves filtered colimits. 
	Morphisms in $\gscat_k$ will be called \emph{geometric $\s$-functors}.
\end{df}

For a $k$-linear presentable $\s$-category $\C$, we can define a geometric $\s$-category $\widetilde{\C}$ by sending a
$k$-linear $\LSym$-algebra $A$ to the $A$-linear presentable
$\s$-category 
$$
\widetilde{\C}_A := \D(A) \hotimes_{\D(k)} \C.
$$
Here the tensor product is taken in the $\s$-category of
presentable $\s$-categories, and will also be written as $\hotimes_k$. Note that
the $\s$-category $\widetilde{\C}_A$ can be described as the $\s$-category of $A$-modules in $\C$, where
$A$ is considered as an $\E_1$-algebra by the forgetful functor $\LCAlg_k \to \E_1-\Alg_k$.
This defines a $(\s,2)$-functor from the $(\s,2)$-category of
$k$-linear presentable $\s$-categories and $k$-linear continuous $\s$-functors into the $(\s,2)$-category
of geometric $\s$-categories over $k$. We will see below that this $\s$-functor is faithful, though it is not full.

\begin{rmk}
	Given two $k$-linear presentable $\s$-categories $\C$ and $\D$, we will often abuse notation, and
	use the expression/notation \emph{geometric $\s$-functor $f : \C \to \D$} to mean a morphism
	$\widetilde{\C} \to \widetilde{\D}$
	in $\gscat_k$.
\end{rmk}

Any geometric $\s$-category $\C$ over $k$ possesses an \emph{underlying} presentable $\s$-category $\C_k$. This
defines a forgetful $(\s,2)$-functor $\gscat_k \to \scat$, taking values in the $(\s,2)$-category of presentable $\s$-categories
and filtered colimit preserving $\s$-functors.

\begin{df}\label{d3}
	A geometric $\s$-category over $k$ is called \emph{(stable) algebraic} if it is of the form
	$\widetilde{\C}$ for some $k$-linear presentable compactly generated $\s$-category $\C$.
\end{df}

The notion of \emph{algebraic} $\s$-functor between algebraic $\s$-categories will be defined later (see Definition \ref{d5}).

\begin{rmk}
In the above definition we have mentioned the word \emph{stable} as we think there is a more general,
		      but still useful, notion of algebraic $\s$-categories that includes non-stable $\s$-categories. Typically, the geometric $\s$-categories of
		      algebras over algebraic monads will not be stable, but they should still be considered as algebraic $\s$-categories.
		      We will however not discuss this more general notion of algebraic $\s$-categories in the present work
		      and therefore we will drop the term \emph{stable} in the rest of this paper.
\end{rmk}

As a final comment, we will often refer to properties of geometric $\s$-functors $f : \C \to \D$, such as being fully faithful or
commuting with limits or colimits. By this we will mean that for any $A \in \LCAlg_k$, the induced $\s$-functor $f_A : \C_A \to \D_A$
has the corresponding property. A special care should be taken with the notion of \emph{possessing an adjoint}, as this will
refer to the existence of an adjoint in the $(\s,2)$-category $\gscat_k$, which is a stronger condition than the mere
existence of individual adjoints for each $f_A$. We recall the following criterion (see
\cite[Cor. A-8]{zbMATH08213305}).

\begin{prop}\label{p2}
	Let $I$ be a small $\s$-category and $f : \C \to \D$ be a morphism in the $\s$-category $\Fun(I,\scat)$ of $I$-diagrams in $\scat$.
	Then $f$ possesses a right adjoint in $\Fun(I,\scat)$ if and only if the following two conditions are satisfied.
	\begin{enumerate}
		\item For any $i \in I$, the induced $\s$-functor $f_i : \C_i \to \D_i$ possesses a right adjoint $g_i : \D_i \to \C_i$.
		\item For any morphism $u : i \to j$ in $I$, the canonical
		      natural transformation $u_* \circ g_j \to g_i \circ u_*$ is an equivalence.
	\end{enumerate}
\end{prop}

\subsection{Algebraic \texorpdfstring{$\s$}{}-categories and dg-categories}\label{subsec:algebraicCategories}

We have seen in the last section the notion of \emph{algebraic} $\s$-categories. Our objective is now to
provide a description of a large class of geometric $\s$-functors between algebraic $\s$-categories. As a first step in this direction, we will explain how geometric $\s$-functors can be defined by geometric $\s$-functors on small subcategories of compact generators. We will then use this in Section \ref{subsec:PolynomialFunctors} to introduce the notion of \emph{algebraic $\s$-functors}.\\

Let us start by noting that for every small dg-category $\C$ and every $A\in \LCAlg_k$, the naive tensor product $A\otimes_k \C$ is a dg-category with the same set of objects as $\C$ and mapping complexes $(A\otimes_k \C)(x, y)= A\otimes_k \C(x, y)$. Taking the underlying $\s$-category\footnote{Recall from our Notations setup in $\S$ \ref{sec:notations} that for a
	dg-category $\C$, we denote by $|\C|$ its underlying $\s$-category}, we obtain a functor
$$
|-\otimes_k\C|\colon \LCAlg_k \to \scat.
$$
Since the dg-categories $A\otimes_k \C$ all have the same set of objects, we can also understand $|-\otimes_k\C|$ as a category enriched in $\Fun(\LCAlg_k,\T)$. This can be made more precise as follows.

Given two complexes $E, F$ and an associative dg-algebra $A$, there are natural maps of simplicial sets
$$
DK(A\otimes_k E)\times DK(A\otimes_k F)\to DK(A\otimes_k (E\otimes_k F)) \qquad \ast\to DK(A\otimes_k k)
$$
sending $(a\otimes e, a'\otimes f)\mapsto (aa'\otimes e\otimes f)$ and the point to $1\otimes 1$. Restricting to dg-algebras $A$ coming from $\LSym$-algebras, these maps induce a lax monoidal structure on the $\s$-functor
$$
\W\colon \dg_k\to \Fun(\LCAlg_k,\T)
$$
from \eqref{DefOfW}. Here the monoidal structure on $\Fun(\LCAlg_A,\T)$ is the cartesian product. Using this, we obtain a functor
$$\xymatrix{
\dgcat_k\ar[r]^-{\W_*} & Cat_\infty(\Fun(\LCAlg_k,\T))\ar[r] & \Fun(\LCAlg_k, \scat).
}$$
Here the first functor applies $\W$ to Hom's (see Appendix \ref{app}), and the second functor is the canonical functor sending a category enriched in diagrams to a diagram of categories (which is constant on objects); see \cite[\S 5.1]{MR4930552}. The composite is naturally equivalent to the $\s$-functor sending a $\C$ to $|-\otimes_k \C|$.

\begin{rmk}\label{ripp1}
The above discussion carries over to the $\s$-category $\dgcat_k^{ipp}$ of $\s$-categories enriched over ind-pro-perfect complexes: extending the $\W$ functor from \eqref{DefOfW} by filtered limits and colimits, we obtain a lax monoidal functor $\W\colon \D_{ipp}(k)\to \Fun(\LCAlg_k,\T)$. 
This induces a functor 
$$
\dgcat_k^{ipp}\to \Fun(\LCAlg_k, \scat).
$$
For every $\C\in \dgcat_k^{ipp}$, we will continue to denote its image under this functor by $|-\otimes_k \C|\colon  \LCAlg_k\to \scat$.
\end{rmk}

Now, let $\C$ be a compactly generated presentable $k$-linear $\s$-category. 
Using \cite{cohn2016differentialgradedcategoriesklinear} (see also
\cite[\S 2]{MR3070515}) we will represent $k$-linear presentable $\s$-categories by presentable
$k$-linear dg-categories in the sense of \cite{MR2957304}.
We can then consider the full sub-dg-category $\C_c \subset \C$ of compact objects of $\C$.
For any $A \in \LCAlg_k$, the naive tensor product $A \otimes_k \C_c$ possesses a canonical
$\s$-functor to $\widetilde{\C}_A\simeq \Mod_A(\C)$ sending an object $x$ to the free $A$-module
$A\otimes_k x$ in $\C$. This defines
a tautological natural transformation of $\s$-functors
$$|- \otimes_k \C_c| \longrightarrow \widetilde{\C}.$$
For each $A\in\LCAlg_k$, we now show that the presentable $\s$-category $\widetilde{\C}$ is freely generated by $|A\otimes_k \C_c|$ under sifted colimits, subject to certain relations.
\begin{prop}\label{p3}
	With the notations above, and for any $A \in \LCAlg_k$, the natural fully faithful $\s$-functor
	$i_A\colon |A \otimes_k \C_c| \hookrightarrow \widetilde{\C}_A$ has the following universal property: for any presentable $\infty$-category $\D$, the functor
	$$
	i_A^*\colon \Fun(\widetilde{\C}_A, \D)\to \Fun(|A \otimes_k \C_c|, \D)
	$$
	restricts to an equivalence between:
	\begin{enumerate}
	\item The full sub-category $\Fun^{\Sigma}(\widetilde{\C}_A, \D)$ of functors preserving sifted colimits.
	
	\item The full subcategory $\Fun^{\sigma}(|A\otimes_k \C_c|, \D)$ of functors $f\colon |A\otimes_k \C_c|\to \D$ such that $f(A\otimes_k -)\colon |\C_c|\to \D$ preserves geometric realisations of simplicial diagrams that are $n$-skeletal for some $n$.
	\end{enumerate}
\end{prop}

\begin{proof}
Recall that $\widetilde{\C}_A =\Mod_A(\C)$ and consider the usual free-forgetful adjunction
	$$F : \C \leftrightarrows \widetilde{\C}_A : U.$$
	Here $F(x) = A\otimes_k x$ takes the free $A$-module and $U$ is the forgetful functor. The left adjoint restricts to $F\colon |\C_c|\to |A\otimes_k \C_c|$. We have a commuting square of restriction functors
	$$\xymatrix{
	\Fun(\widetilde{\C}_A, \D)\ar[r]^-{i_A^*}\ar[d]_-{F^*} & \Fun(|A\otimes_k \C_c|, \D)\ar[d]^-{F^*}\\
	\Fun(\C, \D)\ar[r]_-{i_k^*} & \Fun(|\C_c|, \D).
	}$$	
	Each of these functors admits a left adjoint given by left Kan extension. Since $i_A$ and $i_k$ are fully faithful, the left Kan extension functors $i_{A!}$ and $i_{k!}$ are fully faithful. In addition, we have a natural equivalence $F_!\simeq U^*$ between functors $\Fun(\C, \D)\to \Fun(\widetilde{\C}_A, \D)$
	
	Now suppose that $f\in \Fun^\sigma(|\C_c|, \D)$. Then $i_{k!}(f)\colon \C\to \D$ preserves sifted colimits: it preserves filtered colimits because $\C\simeq\mathsf{Ind}(|\C_c|)$ and geometric realisations because every simplicial diagram in $\C$ is a filtered colimit of skeletal simplicial diagrams in $|\C_c|$. Since the forgetful functor $U$ preserves sifted colimits, the functor
	$$
	i_{A!}F_!(f)\simeq U^*i_{k!}(f)\colon \widetilde{\C}_A\to \D
	$$
	preserves sifted colimits as well. Restricting along $i_A$ and using that $i_A^*i_{A!}\simeq Id$, it follows that $F_!(f)\in \Fun^{\sigma}(|A\otimes_k \C_c|, \D)$. The adjoint pair $(F_!, F^*)$ therefore restricts to
	$$
	F_!: \Fun^{\sigma}(|\C_c|, \D)\leftrightarrows \Fun^{\sigma}(|A\otimes_k \C_c|, \D) : F^*.
	$$
	We note that $F^*$ preserves colimits and detects equivalences, since $|\C_c|\to |A\otimes_k \C_c|$ is surjective on objects. Every functor $g\in \Fun^{\sigma}(|A\otimes_k \C_c|, \D)$ therefore has a simplicial resolution
	$$
	g\simeq \colim{n\in\Delta^{op}} g_n
	$$
	where $g_n\simeq F_!(f_n)$ for some $f_n\in \Fun^{\sigma}(|\C_c|, \D)$. We have already seen that $i_{A!}(g_n)=i_{A!}F_!(f_n)\in \Fun^{\Sigma}(\widetilde{\C}_A, \D)$ for all $n$. Taking the colimit, it follows that $i_{A!}(g) \in \Fun^{\Sigma}(\widetilde{\C}_A, \D)$ as well.
	
	The adjoint pair $(i_{A!}, i_A^*)$ therefore restricts to
	$$
	i_{A!}\colon\Fun^{\sigma}(|A\otimes_k\C_c|, \D)\leftrightarrows \Fun^{\Sigma}(\widetilde{\C}_A, \D) : i_A^*.
	$$
	Since $i_{A!}$ was fully faithful, this adjunction is an equivalence as soon as $i_A^*$ is conservative. This follows from the fact that every $A$-module in $\C$ is a sifted colimit of free $A$-modules on objects in $|\C_c|$.
\end{proof}

\subsection{Algebraic and polynomial \texorpdfstring{$\s$}{}-functors}\label{subsec:PolynomialFunctors}

Our objective is now to
provide a description of a large class of geometric $\s$-functors between algebraic $\s$-categories
by introducing the notion of \emph{polynomial $\s$-functors} and \emph{polynomial approximation}.
These polynomial $\s$-functors will then be used in order to define the important notion of
\emph{algebraic $\s$-functors} between algebraic $\s$-categories (Definition \ref{d5} and Theorem \ref{t1}).\\

Our first objective is to describe
the $\s$-category of all geometric $\s$-functors between linear presentable $\s$-categories,
that commute with sifted colimits. This description will be
in terms of $\s$-categories of dg-functors out of an auxiliary dg-category that we first introduce.

Recall from Appendix \ref{app} that the $\s$-category $\dgcat_k$ of dg-categories is equivalent to the $\s$-category of $\s$-categories enriched in $\D(k)$. For each $q\geq 0$, the lax symmetric monoidal functor $\LGamma_k^q\colon \D(k)\to \D(k)$ induces a lax symmetric monoidal functor
$$
\LGamma_{k*}^q\colon \dgcat_k\simeq Cat_\infty(\D(k))\longrightarrow Cat_\infty(\D(k))\simeq \dgcat_k.
$$
Informally this sends a dg-category $\C$ to the dg-category obtained by applying $\LGamma_k^q$ to each of its mapping complexes.

\begin{df}\label{dscgamma}
	For $\C \in \dgcat_k$, the dg-category $\gamma^q_k(\C) \in \dgcat_k$ is defined by
	$$\gamma_k^q(\C) := \LGamma_{k*}^q(\C).$$
\end{df}

\begin{rmk}
The dg-category $\gamma_k^q(\C)$ can be identified explicitly as follows. We first use Proposition \ref{psc1} to turn
$\C$ to a category enriched in simplicial-cosimplicial $k$-modules $\C^{sc}$ with
a chosen equivalence $\C \simeq Tot_*(\C^{sc})$. Without loss of generality we can chose
$\C^{sc}$ with cofibrant Hom objects, so in particular for any two objects $x$ and $y$ in $\C^{sc}$
the simplicial-cosimplicial module $\C^{sc}(x,y)$ is levelwise projective. The genuine
levelwise constructions of the \S \ref{subsec:GradedMonads} therefore apply and
$\LGamma^q$ has a symmetric lax-monoidal structure in the genuine $1$-categorical way. We can in particular
apply $\Gamma^q$ individually to each Hom object of $\C^{sc}$ and get this way
a new $\Mod_k^{sc}$-enriched category sharing the same set of objects as $\C$ and with
$$\Gamma^q_*(\C^{sc})(x,y)=\Gamma^q(\C^{sc}(x,y))$$
for any $x$ and $y$ in $\C^{sc}$. The composition is precisely given
by the lax-monoidal structure on $\Gamma^q$, which comes with genuine associativity, unit and
symmetry constraints. Therefore, as defined $\Gamma^q_*(\C^{sc})$ is an object in $\sccat_k$. We then have that $\gamma^q_k(\C)\simeq Tot_*(\Gamma^q_*(\C^{sc}))$.
\end{rmk}

Since $\LGamma_k^1 \simeq Id$, the dg-category $\gamma_k^1(\C)$ is naturally identified with $\C$.
Similarly, $\LGamma^0_k$ is the constant functor with value $k$, and thus $\gamma_k^0(\C)$
is naturally equivalent to the unit dg-category $k$ (a single object and $k$ as its endomorphisms),
presented as a dg-category with the same set of objects as $\C$ and with a unique isomorphism
between any two such objects.

The dg-categories $\gamma_k^q(\C)$ all have the same set of objects, and we can therefore define
$$\gamma_k^{\leq q}(\C) := (\prod_{i\leq q})^r \,\gamma_k^i(\C),$$
where $(\prod)^r$ is the product taken in the category of dg-categories with a fixed set of objects.
More concretely, $\gamma_k^{\leq q}(\C)=\LGamma^{\leq q}_{k*}(\C)$ has the same set of objects as $\C$, and we have
$$\gamma_k^{\leq q}(\C)(x,y) = \prod_{i\leq q} \LGamma_k^i(\C(x,y)).$$
The direct product decomposition of $\gamma_k^{\leq q}(\C)$ implies that
the dg-functors out of it can be computed as a direct sum of dg-functors on each component,
as explained in the following lemma.

\begin{lem}\label{l1}
	For any $k$-linear dg-category $\D$ which is Karoubian closed, the projections
	$p_i : \gamma_k^{\leq q}(\C) \to \gamma_k^i(\C)$, $i\leq q$, induce an equivalence of
	$\s$-categories of $k$-linear dg-functors
	$$\bigoplus_i p_i^* :
		\prod_{i\leq q} \Fun_{\dgcat_k}(\gamma_k^i(\C),\D) \simeq \Fun_{\dgcat_k}(\gamma_k^{\leq q}(\C),\D).$$
\end{lem}

\begin{proof} This is a general fact. The Karoubian completion of
	a finite disjoint union of dg-categories $\coprod_i \C_i$ is the direct product of the Karoubian
	completions of the $C_i$'s. Moreover, if all the $\C_i$'s share the same set of objects $O$,
	the natural inclusion
	dg-functor
	$$(\prod_i)^r \C_i \to \prod_i \C_i,$$
	from the restricted product to the direct product is a Karoubian equivalence. Indeed,
	it is clearly fully faithful, and moreover any object $(x_1,\dots,x_n)$ in
	$\prod_i \C_i$ is, in the Karoubian completion,
	a direct factor of the diagonal element $(y,\dots,y)$ with $y=\oplus_i x_i$.
\end{proof}

We can pass to $q=\infty$ in the construction of $\gamma_k^{\leq q}(\C)$ in a similar way as in Definition \ref{dgam}, using ind-pro-objects. More precisely, let us write
$$
\dgcat_k^{ipp} = Cat_\infty(\D_{ipp}(k))
$$
for the $\s$-category of $\s$-categories enriched over $\D_{ipp}(k)=\mathsf{Ind}(\mathsf{Pro}_\omega(\Perf(k)))$. The lax symmetric monoidal functor $\Gamma_k^\infty\colon \D(k)\to \D_{ipp}(k)$ then induces
$$
\gamma^\infty_k:= \Gamma^\infty_{k*}\colon \dgcat_k\to \dgcat_k^{ipp}.
$$
Explicitly, $\gamma_k^\infty(\C)$
is defined
as the $\s$-category enriched over the $\s$-category of ind-pro-perfect complexes with the same set of objects
as $\C$ and ind-pro-perfect complexes of morphisms defined by
$$\gamma_k^\infty(\C)(x,y) := \LGamma_k^{\infty}(\C(x,y)).$$
The composition and units are defined using the lax monoidal structure on $\LGamma_k^{\s}$. 

The canonical projection to the degree $1$ piece
$$\gamma_k^\infty(\C) \to \gamma_k^1(\C) \simeq \C$$
has a canonical (non-linear) geometric section that we are now going to describe. Recall from Definition \ref{UnivPol} that any complex of $k$-modules $E$ has a universal polynomial map
$$
s\colon \W(E)\to \W(\LGamma_k^\s(E))
$$
in $\Fun(\LCAlg_k,\T)$, corresponding to the identity map on $\LGamma_k^\s(E)$ in $\D_{ipp}(k)$.

\begin{lem}
This determines a natural transformation $s: \W(-)\to \W(\LGamma_k^\s(-))$ of lax monoidal functors $\D(k)\to \Fun(\LCAlg_k,\T)$.
\end{lem}
\begin{proof}[Proof of the lemma]
All functors and monoidal structures preserve filtered colimits, so it suffices to produce a lax monoidal natural structure on $s$ when restricted to $\Perf(k)$. When restricted to $\Perf(k)$, $\W(\LGamma_k^\s(-))\simeq \prod_q \W(\LGamma_k^q(-))$ is a product of lax monoidal functors. Let us therefore fix $q$ and produce a lax monoidal structure on $s_q\colon \W(-)\to \W(\LGamma_k^q(-))$.

Recall that $\W(F)$ is corepresented by $\LSym_k(F^\vee)$ for all $F\in \Perf(k)$ and that $\LGamma_k^q(F)^\vee\simeq \LSym_k^q(F^\vee)$. The natural transformation $s_q$ is then the image under the Yoneda embedding of the natural transformation
$$
s_q^*\colon \LSym(\LSym^q(-^\vee))\to \LSym(-^\vee)
$$
of colax monoidal functors $(\Perf(k), \otimes)\to (\LCAlg_k, \otimes)$. Unravelling the definitions, $s_q^*$ is the map given by the monad structure on $\LSym$, which has a colax monoidal structure by Remark \ref{rhopfmonad}.
\end{proof}

Recall from \S \ref{subsec:algebraicCategories} that every $\C\in\dgcat_k$ (or $\C\in \dgcat_k^{ipp}$, by Remark \ref{ripp1}) gives rise to an enriched category over $\Fun(\LCAlg_k, \T)$ with the same objects as $\C$, and mapping objects $\W(\C(x, y))$. This enriched category in turn determines a functor $|-\otimes_k\C|\colon \LCAlg_k\to \scat$ (which is constant on sets of objects). 
Applying the lax monoidal natural transformation $s$, we therefore obtain  a natural transformation, that we still denote with the
same symbol
$$s : |- \otimes_k \C| \longrightarrow |- \otimes_k \gamma_k^\infty(\C)|,$$
inside the $(\s,2)$-category of $\s$-functors $\LCAlg_k\to \scat$.

\begin{df}\label{d4}
	The natural transformation $s : |- \otimes_k \C| \to |- \otimes_k \gamma_k^\infty(\C)|$ defined above
	is called the \emph{universal polynomial $\s$-section} of the small dg-category $\C$.
\end{df}

\begin{lem}\label{l4}
For all $n\geq 0$, the functor $s\colon |\C|\to |\gamma_k^\infty(\C)|$ preserves all geometric realisations of $n$-skeletal simplicial diagrams that exist in $|\C|$.
\end{lem}

\begin{proof}[Proof of the lemma]
Consider the geometric realisation of an $n$-skeletal simplicial diagram in $\C$
$$
c\simeq \colim{i\in \Delta^{op}}\, c_i.
$$
For any $d\in \C$, we have that $\C(c, d)\simeq \lim_{i\in \Delta} \C(c_i, d)$ is the totalisation of an $n$-coskeletal diagram in $\D(k)$. Applying the functor $s$, we obtain a natural map $\gamma_k^\infty(\C)(s(c),s(d))\to \lim_{i\in \Delta} \gamma_k^\infty(\C)(s(c_i),s(d))$ in $\D_{ipp}(k)$, which is equivalent to
$$
\LGamma_k^\infty(\C(c, d))\simeq \LGamma_k^\infty\big(\lim_{i\in \Delta}\C(c_i, d)\big)\to \lim_{i\in \Delta}\LGamma^\infty\big(\C(c_i, d)\big).
$$
Note that $\LGamma_k^\infty$ preserves $n$-skeletal totalisations, because it is obtained under filtered limits and colimits from the functors $\LGamma_k^{\leq q}$, each of which preserves $n$-skeletal totalisations because it is $q$-excisive. 
The above map is therefore an equivalence. As every object in $\gamma^\infty_k(\C)$ is of the form $s(d)$ for some $d$, it follows that $s(c)\simeq \colim{i\in \Delta^{op}} s(c_i)$.
\end{proof}

Now, let $\C$ and $\D$ be two compactly generated presentable $k$-linear $\s$-categories, with associated algebraic $\s$-categories $\widetilde{\C}$ and $\widetilde{\D}$ (notations from \S \ref {subsec:GeometricCategories}).
As before, we will present $\C$ and $\D$ by $k$-linear dg-categories using \cite{cohn2016differentialgradedcategoriesklinear} and we consider the full sub-dg-category $\C_c\subset \C$ of compact objects.
We have the universal polynomial $\s$-section of $\C_c$
$$s : |- \otimes_k \C_c| \longrightarrow |- \otimes_k\gamma_k^\infty(\C_c)|.$$
By precomposition with $s$, any $k$-linear dg-functor $\gamma_k^\infty(\C_c) \to \D$ induces
a natural transformation of $\s$-functors
$$|- \otimes_k \C_c| \to \widetilde{\D}= \D(-) \hotimes_{k} \D .$$
Because dg-functors preserve finite colimits, Lemma \ref{l4} implies that each $|\C_c|\to |A\otimes_k \C_c|\to \widetilde{\D}_A$ preserves skeletal geometric realisations.
It now follows from Proposition \ref{p3} that the natural transformation $|- \otimes_k \C_c| \to \widetilde{\D}$
can be extended uniquely to a sifted colimit preserving geometric $\s$-functor
$$\widetilde{\C} \longrightarrow \widetilde{\D}.$$
Gathering all together the previous constructions, we have defined an $\s$-functor
$$\phi : \Fun_{\dgcat_k^{ipp}}(\gamma^\s_k(\C_c),\D) \longrightarrow
	\Fun_{\gscat_k}(\widetilde{\C},\widetilde{\D}),$$
taking its values in the full sub-$\s$-category of sifted colimit preserving geometric $\s$-functors. \\

We are now ready to state and prove the main result of this section.

\begin{thm}\label{t1}
	The above $\s$-functor $\phi$ is fully faithful and induces an equivalence
	of $\s$-categories
	$$\Fun_{\dgcat_k^{ipp}}(\gamma^\s_k(\C_c),\D) \simeq
		\Fun^{\Sigma}_{\gscat_k}(\widetilde{\C},\widetilde{\D})$$
	where the right hand side is the full sub $\s$-category of
	$\Fun_{\gscat_k}(\widetilde{\C},\widetilde{\D})$ consisting of sifted
	colimit preserving geometric $\s$-functors.
\end{thm}

\begin{proof}
	Proposition \ref{p3} gives an equivalence of $\s$-categories
	$$
	\Fun^{\Sigma}_{\gscat_k}(\widetilde{\C},\widetilde{\D})\simeq \Fun^\sigma(|-\otimes_k \C_c|,\widetilde{D}).
	$$
	In order to prove the theorem, it is therefore
	enough to show that the universal polynomial section $s : |- \otimes_k \C_c| \to
		|- \otimes_k \gamma_k^\infty(\C_c)|$ induces
	an equivalence of $\s$-categories
	$$\phi : \Fun_{\dgcat_k^{ipp}}(\gamma^\s_k(\C_c),\D) \simeq \Fun^\sigma(|-\otimes_k \C_c|,\widetilde{\D}).$$
	This is now a statement about an arbitrary small dg-category $C = \C_c$, without any extra conditions. We denote
	by
	$$\phi_C : \Fun_{\dgcat_k^{ipp}}(\gamma^\s_k(C),\D) \longrightarrow \Fun(|-\otimes_k C|,\widetilde{\D})$$
	the morphism induced from the universal polynomial section, and we will show that it is
	an equivalence. Note that this implies that the functor $\phi$ above is an equivalence, and that every natural transformation $|-\otimes_k \C_c|\to \widetilde{\D}$ is in fact contained in $\Fun^\sigma(|-\otimes_k \C_c|,\widetilde{\D})$.

	As a first reduction, we can always replace $\D$ with the dg-category $\rh(\Delta^1_k,\D)$ of morphisms in $\D$,
	and thus see that it is enough to show that $\phi_C$ induces an equivalence of the corresponding
	maximal subgroupoids of equivalences (or equivalently the corresponding mapping spaces)
	$$\phi_C :  \Map_{\dgcat_k^{ipp}}(\gamma^\s_k(C),\D) \simeq \Map(|-\otimes_k C|,\widetilde{\D}).$$

	We form the standard free resolution of $C$ as a small $k$-linear dg-category with a \emph{fixed} set of objects
	$$\colim{[n] \in \Delta^{op}} C_n \simeq C.$$
	This also applies to categories enriched in $\D_{ipp}(k)$ by Remark \ref{r5}.
	As the construction $\LGamma^*\colon \D(k)\to \D_{ipp}(k)$ commutes with sifted colimits, we have
	$$\colim{[n] \in \Delta^{op}} \gamma^\s_k(C_n) \simeq \gamma_k^\s(C)$$
	$$\lim_{[n] \in \Delta} \Map(|-\otimes_k C_n|,\widetilde{\D}) \simeq \Map(|-\otimes_k C|,\widetilde{\D}).$$
	The morphism $\phi_C$ is functorial in $C$, and we are thus
	reduced to the case where $C$ is a free $k$-linear dg-category. In this case, we have a commutative diagram
	of $\s$-categories
	$$\xymatrix{
			\Map_{\dgcat_k^{ipp}}(\gamma^\s_k(C),\D) \ar[dr]\ar[rr]^-{\phi_C}&  & \Map(|-\otimes_k C|,\widetilde{D}) \ar[dl] \\
			& |\D|^I &
		}$$
	where $I$ is the set of objects in $C$. The fiber, over
	a map $u : I \to |\D|$, of the two vertical $\s$-functors
	can be described as a morphism between certain infinite products over pairs of objects in $C$
	$$\prod_{x,y}\Map_{\D_{ipp}(k)}(\gamma_k^\s(C(x,y)),\D(u(x),u(y))) \to
		\prod_{x,y}\Map(\WW(C(x,y)),\widetilde{\D}(u(x),u(y))).$$
	The fact that the morphism induced on these fibers is an equivalence follows from Proposition \ref{p1}.
	Indeed, when $u(x)$ is compact in $\D$, $\widetilde{\D}(u(x),u(y))$ is of the form $\WW(\D(u(x),u(y)))$. In
	general, writing $x$ as a colimit of compact objects implies that $\widetilde{\D}(u(x),u(y))$
	is a limit of $\s$-functors of the form $\WW(E)$, and thus Proposition \ref{p1} still applies.

	This shows that $\phi_C$ induces an equivalence fiberwise, and thus
	is an equivalence of spaces. This concludes the proof of the theorem.
\end{proof}

We keep $\C$ and $\D$ as in the statement of Theorem \ref{t1}. For a fixed $q$ we have
a direct product decomposition of categories with a fixed set of objects and enriched over ind-pro-perfect $k$-modules
$$\gamma_k^{\infty}(\C_c) \simeq \gamma^{\leq q}_k(\C_c) \times \gamma^{>q}_k(\C_c).$$
Since for Karoubian closed $k$-linear dg-categories finite products are Morita equivalent to finite
coproducts, by the universal property of Karoubian completion, the previous direct product decomposition implies that, for any Karoubian closed $k$-linear dg-category $D$, we have
a natural identification
$$\Fun_{\dgcat_k^{ipp}}(\gamma_k^{\s}(\C_c),D) \simeq
	\Fun_{\dgcat_k}(\gamma_k^{\leq q}(\C_c),D) \times \Fun_{\dgcat_k^{ipp}}(\gamma_k^{>q}(\C_c),D).$$
The inverse of this equivalence is induced by the $\s$-functor $u_q^*\oplus v_q^*$ where
$u_q$ and $v_q$ are the natural
projections
$$u_q : \gamma_k^{\s}(\C_c) \to \gamma^{\leq q}_k(\C_c) \qquad
	v_q : \gamma^{\s}_k(\C_c) \to \gamma^{>q}_k(\C_c).$$
As a consequence, we see that for any fixed $q$ the $\s$-functor
$$u_q^* : \Fun_{\dgcat_k}(\gamma_k^{\leq q}(\C_c),\D) \longrightarrow \Fun_{\dgcat_k^{ipp}}(\gamma_k^{\s}(\C_c),\D)$$
is fully faithful with a right adjoint $(u_q)_*$. Using Theorem \ref{t1} we find, for any $q$, a
fully faithful $\s$-functor
$$\phi_q := u_q^* : \Fun_{\dgcat_k}(\gamma_k^{\leq q}(\C_c),\D) \longrightarrow
	\Fun_{\dgcat_k^{ipp}}(\gamma_k^{\s}(\C_c),\D) \hookrightarrow  \Fun_{\gscat_k}(\widetilde{\C},\widetilde{\D}).$$
The $\s$-functor $\phi_q$ admits a right adjoint, which is called \emph{truncation at degree} $q$. When $q$ varies,
we get therefore an increasing sequence of fully faithful $\s$-functors
$$\D = \Fun_{\dgcat_k}(\gamma_k^{\leq 0}(\C_c),\D) \hookrightarrow \Fun_{\dgcat_k}(\gamma_k^{\leq 1}(\C_c),\D)
	\hookrightarrow \dots $$
$$ \Fun_{\dgcat_k}(\gamma_k^{\leq q}(\C_c),\D)\hookrightarrow \Fun_{\dgcat_k}(\gamma_k^{\leq q+1}(\C_c),\D)
	\hookrightarrow \dots \hookrightarrow
	\Fun_{\gscat_k}(\widetilde{\C},\widetilde{\D}),$$
(induced by the projections $\gamma_k^{\leq q+1}(\C_c) \to \gamma_k^{\leq q}(\C_c)$), and a corresponding tower of right adjoints
$$\Fun_{\gscat_k}(\widetilde{\C},\widetilde{\D}) \to \dots \Fun_{\dgcat_k}(\gamma_k^{\leq q+1}(\C_c),\D) \to
	\Fun_{\dgcat_k}(\gamma_k^{\leq q}(\C_c),\D) \to \dots $$
$$\to \Fun_{\dgcat_k}(\gamma_k^{\leq 1}(\C_c),\D) \to \Fun_{\dgcat_k}(\gamma_k^{\leq 0}(\C_c),\D) = \D.$$

As a consequence, for any $\s$-geometric $\s$-functor $f : \widetilde{\C} \to \widetilde{\D}$, we
obtain a tower of approximations of $f$ by geometric $\s$-functors
$$f_0 \to f_{\leq 1} \to \dots \to  f_{\leq q} \to f_{\leq q+1} \to \dots \to f,$$
where $f_{\leq q} := u_q^*((u_q)_*(f)) \in \Fun_{\gscat_k}(\widetilde{\C},\widetilde{\D})$.

\begin{df}\label{d5}
	\begin{enumerate}
		\item  With the above notations, the sequence of geometric $\s$-functors $\{f_{\leq q}\}_q$
		      is called the \emph{polynomial approximation of $f$}. The cofiber of $f_{\leq q-1} \to f_{\leq q}$ is
		      denoted by $f_q$ and is called the \emph{homogeneous piece of degree $q$} of $f$.
		\item The geometric $\s$-functor $f$ is called \emph{polynomial of degree at most $q$} if the
		      natural transformation $f_{\leq q} \to f$ is an equivalence.  It is called \emph{homogeneous polynomial of
			      degree $q$} if moreover $f_{\leq q-1} \simeq 0$.
		\item The geometric $\s$-functor $f$ is called \emph{algebraic} if the natural transformation
		      $\colim{q} f_{\leq q} \to f$ is an equivalence.
		\item The full sub-$\s$-category of $\Fun_{\gscat_k}(\widetilde{\C},\widetilde{\D})$ consisting of
		      polynomial (resp. homogeneous polynomial) geometric $\s$-functors of degree $\leq q$ (resp. of degree $q$) is denoted by
		      $$\Fun_k^{pol,\leq q}(\C,\D) \qquad (\text{resp. } \Fun_k^{pol,q}(\C,\D)).$$
	\end{enumerate}
\end{df}

The direct product decomposition, as dg-categories with fixed set
of objects, $\gamma_k^{\leq q}(\C_c) \simeq \prod_{i\leq q} \gamma_k^i(\C_c)$ yields a
canonical direct sum decomposition
$$f_{\leq q} \simeq \bigoplus_{i\leq q} f_i,$$
where each $f_i$ is a homogeneous polynomial geometric $\s$-functor of degree $i$. Therefore, being polynomial of degree at most $q$ is equivalent to being a direct sum of
homogeneous polynomial $\s$-functors whose degrees are at most $q$. Similarly, algebraic $\s$-functors $f$
are direct sums of homogeneous polynomial $\s$-functors of arbitrary degree and can be written as
$$f \simeq \bigoplus_{i\geq 0} f_i.$$


Using the filtered comonad structure on $\LGamma_k^*$ (Section \ref{subsec:GradedMonads}), we get natural
dg-functors $\gamma_k^{\leq q}(C) \to \gamma_k^{\leq i}(\gamma_k^{\leq j}(\C))$, for any $i$ and $j$ such that $i+j=q$.
These dg-functors can be used to see that polynomial $\s$-functors are stable by
composition. Moreover, for $f : \C_1 \to \C_2$ homogeneous polynomial of degree $n$ and $g : \C_2 \to \C_3$
homogeneous polynomial of degree $m$, the composition $g\circ f : \C_1 \to \C_3$ is homogeneous polynomial of degree $nm$.

\begin{df}
	The full sub $\s$-category of algebraic $\s$-functors, between two compactly generated presentable $k$-linear $\s$-categories
	$\C$ to $\D$  will be denoted by
	$$\Fun_{\ascat_k}(\widetilde{\C},\widetilde{\D}) \subset \Fun_{\gscat_k}(\widetilde{\C},\widetilde{\D}).$$
	The \emph{}$(\s, 2)$-category of (stable) algebraic $\s$-categories over $k$ and algebraic $\s$-functors
	will be denoted by $\ascat_k$.
\end{df}

Let $\C$ and $\D$ be two compactly generated presentable $k$-linear $\s$-categories, and let
$f : \widetilde{\C} \to \widetilde{\D}$ be an algebraic $\s$-functor.
The association $f \mapsto \{f_i\}_{i\geq 0}$ induces an equivalence of $\s$-categories
$$\Fun_{\ascat_k}(\widetilde{\C},\widetilde{\D}) \simeq \prod_{i\geq 0}\Fun_k^{pol,i}(\C,\D).$$
An inverse to this equivalence is given by the direct sum of homogeneous polynomial $\s$-functors. \\

We finish this section with the stability of algebraic $\s$-functors by change of base rings.
For this, the following lemma is essential.

\begin{lem}\label{l2}
	For a small triangulated
	dg-category $\C$ over $k$ and a $k$-linear $LSym$-algebra $A$, the natural inclusion of $A$-linear dg-categories
	$$A \otimes_k \C \to \Parf(A\otimes_k \C)$$
	induces a Morita equivalence of $A$-linear dg-categories
	$$A\otimes_k \gamma_k^{\leq q}(\C) \simeq \gamma^{\leq q}_A(A\otimes_k \C) \to \gamma_A^{\leq q}(\Parf(A\otimes_k \C)).$$
\end{lem}

\begin{proof}[Proof of the lemma] 
Any object
$E \in \Parf(A\otimes_k \C)$, as an object in $\D(A\otimes_k \C)$, can be written as a colimit
$$E \simeq \colim{i \in I} \, A \otimes_k x_i$$
for some objects $x_i \in \C$ and a sifted small $\s$-category $I$. In particular, we have for any
$E_0 \in \Parf(A\otimes_k \C)$
$$\Parf(A\otimes_k \C)(E_0,E) \simeq \colim{i\in I}\Parf(A\otimes_k \C)(E_0,A\otimes_k x_i).$$
As the $\s$-functor $\LGamma^{\leq q}_k$ commutes with sifted colimits, we find
$$\gamma_k^{\leq q}(\Parf(A\otimes_k \C))(E_0,E) \simeq \colim{i\in I} \gamma_k^{\leq q}(\Parf(A\otimes_k \C))
	(E_0,A\otimes_k x_i).$$
This implies that, as an object in $\D(\gamma_k^{\leq q}(A\otimes_k \C))$, $E$ is also expressed
as a sifted colimit
$E \simeq \colim{i \in I} \, A \otimes_k x_i$
with $x_i \in \gamma_k^{\leq q}(\C)$. This proves the lemma.
\end{proof}

The consequence of the above lemma is the fact that algebraic $\s$-functors can be base changed.
For any $A \in \LCAlg_k$ we have the $\s$-category of $A$-linear $\s$-algebras $\LCAlg_A$,
defined as the comma $\s$-category $A/\LCAlg_k$. It comes equipped with a natural
forgetful $\s$-functor $\LCAlg_A \to \LCAlg_k$. By restricting the$\s$-functors along
this forgetful $\s$-functor we find an induced $(\s,2)$-functor between $(\s,2)$-categories of
geometric $\s$-categories
$$A\otimes_k - : \gscat_k \longrightarrow \gscat_A.$$
This is, by definition, the base change of geometric $\s$-functor from $k$ to $A$.

\begin{cor}\label{cl2}
	Let $f : \C \to \D$ be an algebraic $\s$-functor between two dg-categories, then
	for any $A \in \LCAlg_k$ the base change
	$$A\otimes_k f : A\otimes_k \C \to A\otimes_k \D$$
	remains an algebraic $\s$-functor and for any $q$ the natural transformation
	$$(A\otimes_k f)_q \to (A\otimes_k f_q)$$
	is an equivalence.
\end{cor}

\begin{proof}[Proof of the corollary] This is a direct consequence of Lemma \ref{l2}
and the description of polynomial $\s$-functors
as dg-functors using the construction $\LGamma^{\leq q}_k$.
\end{proof}

\subsection{Algebraic and filtered monads}\label{sec:AlgebraicMonads}


The direct product decompositions of the $\s$-categories of algebraic $\s$-functors
make the $(\s,2)$-category $\ascat_k$ into a
\emph{locally filtered $(2,\s)$-category} in the following sense.
We let $\scat^{\NN_\leq}$ be the $\s$-category of $\s$-functors $\NN_{\leq} \to \scat$, where
$\NN_{\leq }$ is category associated with the poset of natural integers with its natural
order. An object in $\scat^{\NN_\leq}$ is thus a family of
$\s$-categories $\C^{\leq *}=\{\C^{\leq p}\}_{p \in\NN}$, and $\scat^\NN_\leq$ comes equipped with the multiplicative 
convolution product
$$(\C^{\leq *} \otimes \D^{\leq *})^{\leq n} = \colim{pq \leq n}{ \,\C^{\leq p}\times \D^{\leq q}},$$
endowing $\scat^\NN_\leq$ with a symmetric monoidal $\s$-structure. By definition, a \emph{locally filtered 
$(2,\s)$-category}
is an $\s$-category enriched in $\scat^{\NN_\leq}$. With this notion, the decomposition of
any algebraic $\s$-functor as a direct sum exhibits $\ascat_k$ as a locally filtered $(2,\s)$-category: the filtration
on the $\s$-category of polynomial $\s$-functors being given by the filtration by polynomial degrees
$$\dots \to \Fun_{k}^{pol, \leq i}(\C,\D) \to  \Fun_{k}^{pol, \leq i+1}(\C,\D) \to \dots $$

The existence of the above enrichment has an interesting consequence.
Recall from \cite[\S 4.1]{raksit2020} the notion of filtered monad on an object
$x$ in a $(\s,2)$-category, which is a monoid in the
monoidal $\s$-category $\Fun(\NN_\leq,End(x))$ (where the monoidal
structure is given by the convolution product, assuming that the $\s$-category $End(x)$ has
finite colimits). When $End(x)$ furthermore possesses
arbitrary colimits, any filtered monad defines an underlying monad
realized as the colimits of its components: the $\s$-functor
$$\colim{\NN_\leq}{} : \Fun(\NN_\leq,End(x)) \to End(x)$$
is lax monoidal and thus induces an $\s$-functor between the corresponding $\s$-categories of monoids.
This defines an $\s$-functor
$Mon^{\NN_\leq}(x) \to Mon(x)$ from the $\s$-category of filtered monads
on $x$ to the $\s$-category of genuine monads on $x$.

In the specific situation of $\ascat_k$, we
call a filtered monad $M^{\leq *} : \NN_\leq \to End(\widetilde{\C})$
\emph{pure} if for all $m \leq n$ the natural transformations
$M^{\leq m} \to M^{\leq n} \to \tau_{\leq m}(M^{\leq n})$ induce an equivalence
$$M^{\leq m} \simeq \tau_{\leq m}(M^{\leq n}).$$
Equivalently, $M^{\leq *}$ is pure if and only if 
\begin{itemize}
    \item for all $n\geq 0$ the geometric functor $M^{\leq n}$ is polynomial of degree $n$
    \item for all $m\leq n$ the morphism $M^{\leq m} \to M^{\leq n}$ exhibits 
    $M^{\leq m}$ as the $m$-truncation of $M^{\leq n}$: the universal map $\tau_{\leq m}(M^{\leq n}) \to M^{\leq m}$
    is an equivalence.
\end{itemize}
We will denote by $Mon^{\NN_{\leq},pure}(\widetilde{\C})$ the full
sub-$\s$-category of $Mon^{\NN_{\leq}}(\widetilde{\C})$ consisting of pure
filtered monads, and by $Mon^{alg}(\widetilde{\C})$ the
$\s$-category of \emph{algebraic monads} (i.e. monads over $\widetilde{\C}$
as an object in $\ascat_k$).

The following purity result will be a key observation for us.

\begin{cor}\label{corpol}
	The $\s$-functor
	$$\Mon^{\NN_\leq,pure}(\widetilde{\C}) \to \Mon^{alg}(\widetilde{\C})$$
	sending $M^*{\leq }$ to $\colim{n}{M^{\leq n}}$, is an equivalence of $\s$-categories.
\end{cor}

\textit{Proof of the corollary.} An inverse is given by sending $M \in \Mon^{alg}(\widetilde{\C})$
to the filtered monad 
$$M^{\leq *} := \tau_{\leq *}(M)$$
given by its polynomial approximations. \hfill $\Box$ \\ 

As algebraic $\s$-functors fully faithfully embed into
geometric $\s$-functors, the above corollary has the following
equivalent reformulation.

\begin{cor}\label{corpol2}
	The $\s$-functor
	$$\Mon^{\NN_\leq,pure}(\widetilde{\C}) \to \Mon^{geo}(\widetilde{\C}) = \Fun_{\gscat_k}(\widetilde{\C},\widetilde{\C})$$
	sending $M^*{\leq }$ to $\colim{n}{M^{\leq n}}$, is fully faithful and its essential
	image consists of all algebraic monads on $\C$.
\end{cor}

\section{\texorpdfstring{$\Theta$}{}-Structures}

This part consists of a recast of the notion of $\Theta$-structures from \cite{nuitentoen} in the new
setting of geometric $\s$-categories. The definitions and results are very much the same. We remind here the content
of \cite{nuitentoen} for sake of completeness, but the extension to the theory of geometric $\s$-categories
does not present any difficulties. 

\subsection{\texorpdfstring{Geometric $\mu$}{}-categories}

We consider the $(\s,2)$-category $\gscat_k$ of geometric $\s$-categories over $k$, and the associated
$(\s,2)$-category $\Fun(\Delta^1,\gscat_k)$  of morphisms in $\gscat_k$.

\begin{df}\label{d6}
	An object $f : \C' \to \C$ in $\Fun(\Delta^1,\gscat_k)$ is called a \emph{geometric $\mu$-category}
	if it satisfies the following conditions.
	\begin{enumerate}
		\item The morphism $f$ is a right adjoint in the $(\s,2)$-category $\gscat_k$.
		\item For any $A \in \LCAlg_k$ the induced $\s$-functor $f_A : \C'_A \to \C_A$
		      is a conservative and commutes with sifted colimits.
	\end{enumerate}
\end{df}

Note that the first condition in the above definition is equivalent to the combination of the following two conditions.
\begin{enumerate}
	\item For any $A \in \LCAlg_k$ the $\s$-functor $f_A : \C'_A \to \C_A$ admits a left adjoint.
	\item For any morphism $A \to B$ in $\LCAlg_k$ the commutative square of $\s$-functors
	      $$\xymatrix{
			      \C'_A \ar[d]_-{f_A} \ar[r]^-{-\otimes_A B} & \C'_B \ar[d]^-{f_B} \\
			      \C_A \ar[r]^-{-\otimes_A B} & \C_B
		      }$$
	      is right adjointable in the sense of \cite[Def. 4.7.4.13]{HA}. In other words, if $f_A^*$ and $f_B^*$ are the
	      left adjoints of $f_A$ and $f_B$, then the natural transformation
	      $$f_A^*(-)\otimes_A B \to f_B^*(-\otimes_A B)$$
	      is an equivalence.
\end{enumerate}

We now define morphisms between geometric $\mu$-categories.

\begin{df}\label{d7}
	Let $f \colon \C_1' \to \C_1$  and $g \colon \C_2' \to \C_2$ be two geometric $\mu$-categories in the sense of
	definition \ref{d6}.
	A \emph{$\mu$-morphism} from $\C_1' \to \C_1$ to $\C_2' \to \C_2$ consists of a right adjointable commutative square
	in $\gscat_k$
	$$\xymatrix{
			\C_1' \ar[r]^{u}  \ar[d]_-{f} & \C_2' \ar[d]^-{g} \\
			\C_1 \ar[r]_{v} & \C_2,
		}$$
	We will write
	$$\mgscat_k \subset \Fun(\Delta^1,\gscat_k)$$
	for the (non-full) sub-$(2,\s)$-category of geometric $\mu$-categories and geometric $\mu$-morphisms.
\end{df}

Note again that the right adjointability condition in the above definition is equivalent to the fact that
$u$ and $v$ are left adjoints and the natural transformation
$$g^* \circ v \to u \circ f^*$$
is an equivalence of geometric $\s$-functors, where $f^*$ and $g^*$ are the left adjoints of $f$ and $g$ respectively.
Or equivalently, the natural transformation
$$f\circ u_* \to v_* \circ g$$
is an equivalence, where $u_*$ and $v_*$ are the right adjoints of $u$ and $v$ respectively.
This property ensures that the forgetful $\s$-functor $\mgscat_k \to \gscat_k$ sending
$f : \C' \to \C$ to $\C$ is conservative. \\

\begin{rmk}\label{r1}
	By the Barr-Beck theorem of \cite[Thm. 4.7.0.3]{HA} any geometric $\mu$-category $f : \C' \to \C$
	is equivalent to the forgetful $\s$-functor from the geometric $\s$-category of modules over
	the geometric $\s$-monad $f\circ f^* : \C \to \C$, where $f^*$ is the left adjoint of $f$ in
	the $(\s,2)$-category $\gscat_k$. A geometric $\mu$-category $f : \C' \to \C$ can thus be
	thought of as a pair $(\C,M)$ of a  geometric $\s$-category $\C$ and a sifted colimit preserving
	geometric $\s$-monad $M : \C \to \C$.
	Morphisms
	in $\mgscat_k$ can then be viewed as
	geometric $\s$-functors endowed with compatibility data with the geometric monads; see \cite{MR4367222}
	for more details. This is our justification
	for the terminology \emph{geometric $\mu$-category}, where $\mu$ stands for \emph{monad}.
\end{rmk}

We finish this first section by noticing that $\mgscat_k$ receives a natural $(2,\s)$-functor
from the $(2,\s)$-category of presentable symmetric monoidal $k$-linear $\s$-categories. For this, we let
$\scat^{\otimes,pr}_{k}$ be the $(2,\s)$-category of presentable symmetric monoidal $k$-linear $\s$-categories,
and colimit preserving $k$-linear symmetric monoidal $\s$-functors as morphisms.
To each $\C \in \scat^{\otimes,pr}_{k}$ we can associate the $\s$-category of commutative algebras in $\C$,
formally defined as $\CAlg(\C) := \Fun^{lax-\otimes}(*,\C)$, the $\s$-category of symmetric lax-monoidal
$\s$-functors from the punctual $\s$-category (with its canonical symmetric monoidal
structure) to $\C$. Evaluation at the unique object $*$ provides a well-defined
right adjoint $\s$-functor $\CAlg(\C) \to \C$. We can perform this construction on
each $A\hotimes_k \C$ for $A$ varying in $\LCAlg_k$, and get this way
a geometric $\s$-functor
$\CAlg(\widetilde{\C}) \to \widetilde{\C}.$
This clearly defines a geometric $\mu$-category, and thus an object in $\mgscat_k$.

The previous construction extends to
a full $(2,\s)$-functor
$$\scat^{\otimes,pr}_{k} \to \mgscat_k; \quad \C \mapsto (\CAlg(\widetilde{\C}) \to \widetilde{\C})$$
from presentable symmetric monoidal $k$-linear $\s$-categories to geometric $\mu$-categories over $k$.
To see this, note that each symmetric monoidal left adjoint $\s$-functor
$u\colon \C_1\to \C_2$ defines a left adjoint in the $(2,\s)$-category of symmetric monoidal
$k$-linear $\s$-categories and symmetric lax-monoidal $\s$-functors (see \cite[Cor.~7.3.2.7]{HA}).
Composition with $(u, u_*)$ then defines an adjunction between $\s$-categories of commutative algebras,
which commutes with the forgetful functors; this implies that $u$ induces a natural transformation from
$\CAlg(\widetilde{\C_1})\to \widetilde{\C_1}$ to $\CAlg(\widetilde{\C_2})\to \widetilde{\C_2}$ that is right adjointable.

In terms of monads, one can think of $\scat^{\otimes,pr}_{k} \to \mgscat_k$ as sending
a presentable symmetric monoidal $k$-linear $\s$-category $\C$ to the pair
$(\widetilde{\C},\Sym_{\E_\s})$, consisting of the
underlying geometric $\s$-category $\widetilde{\C}$ endowed with the $\E_\s$-algebra geometric monad
$$\Sym_{\E_\s}(x) = \bigoplus_{n\in \NN}(x^{\otimes n})_{h\Sigma_n}.$$

\subsection{Geometric \texorpdfstring{$\Theta$}{}-categories}

Let $C$ be the $(2,\s)$-category defined by the following lax-cartesian square
$$\xymatrix{
		\scat^{\otimes,pr}_{k} \ar[r]^-{q} \ar@{}[rd]^(0.3){}="s"^(0.7){}="t"\ar@{=>} "s";"t" & \Fun(\Delta^1, \gscat_k)^{op} \\
		C \ar[r] \ar[u] & \mcat. \ar[u]_-{p}
	}$$
In this diagram, the top right corner is the (opposite of the) $(2,\s)$-category of
morphisms between geometric $\s$-categories over $k$.
The top horizontal arrow $q$ arises from the canonical construction discussed at the end of the last section:
it sends
$\C \in \scat_{k}^{\otimes,pr}$ to the pair $\CAlg(\widetilde{\C}) \to \widetilde{\C}$,
and a symmetric monoidal $\s$-functor $u \colon \C_1 \to \C_2$ to its right adjoint
$$\xymatrix{
		\CAlg(\widetilde{\C_2}) \ar[r]^-{u_*} \ar[d] & \CAlg(\widetilde{\C_1}) \ar[d] \\
		\widetilde{\C_2} \ar[r]_-{u_*} & \widetilde{\C_1}.}$$
The morphism $p$ is the tautological inclusion sending a $\mu$-category $(\C'\to \C)$ to the morphism
$\C' \to \C$, and a morphism $(u,v)$, presented as a right adjointable square
$$\xymatrix{
		\C_1' \ar[r]^{u}  \ar[d]_-{f} & \C_2' \ar[d]^-{g} \\
		\C_1 \ar[r]_{v} & \C_2,
	}$$
to its right adjoint commutative square
$$\xymatrix{
		\C_1'  \ar[d]_-{f} & \ar_-{u_*}[l] \C_2' \ar[d]^-{g} \\
		\C_1 & \ar[l]^{v_*}  \C_2,
	}$$

Objects in $C$ can be thought of as triples $(\C_1, (\C_2'\to \C_2), u)$, where $\C_1$ is a presentable
symmetric monoidal $k$-linear $\s$-category, $(\C_2' \to \C_2)$ is a geometric $\mu$-category and
$u$ is a commutative diagram in $\gscat_{k}$
$$\xymatrix{
		\C_2' \ar[r] \ar[d] & \CAlg(\widetilde{\C_1}) \ar[d]  \\
		\C_2 \ar[r] &\widetilde{\C_1}.
	}$$

\begin{df}\label{d8}
	The \emph{$(2,\s)$-category of geometric $\Theta$-categories} is the full sub-$(2,\s)$-category
	of the $(2, \s)$-category $C$ defined above consisting of the objects
	$(\C_1,(\C_2'\to \C_2),u)$ that satisfy the following conditions.
	\begin{enumerate}
		\item The induced geometric $\s$-functor $\C_2 \to \C_1$ is an equivalence.
		\item The induced geometric $\s$-functor $\C_2' \to \CAlg(\widetilde{\C_1})$ is a right adjoint and
		      commutes with arbitrary colimits.
	\end{enumerate}
	This $(2,\s)$-category is denoted by $\tgscat_k$.
\end{df}

In more intuitive terms, objects in $\tgscat_k$ are presentable symmetric monoidal $\s$-categories
$\C$ together with a sifted colimit preserving geometric $\s$-monad $M$ on $\widetilde{\C}$, as well as a
morphism of geometric monads $\Sym_{\E_\s} \to M$
satisfying condition $(2)$ from Definition \ref{d8}. Note that, because push-outs
of $\E_\s$-algebras are given by tensor products, this condition has the following equivalent reformulations.
\begin{enumerate}
	\item[(2')] For any $A \in \LCAlg_k$ and any $x, y\in \widetilde{\C}_A$,
	      the natural maps of $\E_\infty$-algebras $A\otimes_k \mathbf{1} \to M_A(\emptyset)$ and
	      $M_A(x)\otimes M_A(y) \to M_A(x\amalg y)$ are equivalences in $\widetilde{\C}_A$.

	\item[(2'')] The forgetful geometric $\s$-functor $\LMod_M(\widetilde{\C})\to \CAlg(\widetilde{\C})$ preserves push-outs.
\end{enumerate}
The equivalence of these conditions with condition (2) from Definition \ref{d8}
follows from the fact  that $\LMod_M(\widetilde{\C})\to \CAlg(\widetilde{\C})$ already preserves
sifted colimits, so that it preserves all colimits if and only if it preserves finite coproducts of free algebras.

There is an obvious forgetful $(2,\s)$-functor
$$\tgscat_k \to \scat^{\otimes,pr}_{k},$$
which forgets the geometric $\s$-monad $M$. Note that it is conservative by definition of the morphisms
between geometric $\mu$-categories.
On the other hand, any presentable
symmetric monoidal $k$-linear $\s$-category $\C$ can be sent to the object in
$\tgscat_k$ defined by taking $M=\Sym_{\E_\s}$,
or equivalently to the triple $(\C, (\CAlg(\widetilde{\C})\to \widetilde{\C}), id)$.
By construction, it is a fully faithful $(2,\s)$-functor and provides a full embedding
of $(2,\s)$-categories
$$\scat_{k}^{\otimes,pr} \hookrightarrow \tgscat_k.$$

\begin{nota}
	A geometric $\Theta$-category will be denoted symbolically by
	$\C^\Theta$, and its underlying presentable symmetric monoidal
	$\s$-category will be denoted by $\C$. The \emph{$\Theta$-structure} of $\C^\Theta$ is by definition
	the data of the extra right adjoint geometric $\s$-functor
	$\C'\simeq \LMod_M(\widetilde{\C}) \to \CAlg(\widetilde{\C}) \to \widetilde{\C}$. It will be symbolically denoted by
	$$\TCAlg(\C^\Theta):=\widetilde{\C'} \to \CAlg(\widetilde{\C}).$$
	The geometric $\s$-category $\TCAlg(\C^\Theta)$ is the \emph{geometric $\s$-category of $\Theta$-algebras in $\C^\Theta$}.
	For any $A \in \LCAlg_k$, objects in $\TCAlg(\C^\Theta)_A$ will be called \emph{$A$-linear $\Theta$-algebras in $\C^\Theta$}.
	These are also the algebras over the $\s$-monad $M_A$ induced on $\widetilde{C}_A$
	$$\TCAlg(\C^\Theta)_A \simeq \LMod_{M_A}(\widetilde{\C}_A).$$
\end{nota}

The geometric $\s$-category
of $\Theta$-algebras comes equipped with a natural adjunction of geometric
$\s$-categories
$$F^\Theta_{\E_\s} \colon \CAlg(\widetilde{\C}) \leftrightarrows \TCAlg(\C^\Theta) : U_{\E_\s}^{\Theta}.$$
The right adjoint $U_{\E_\s}^{\Theta}$ is conservative and, more
importantly, also a left adjoint, as it commutes with arbitrary colimits by assumption.
In particular, it preserves
the initial objects. The initial object in $\CAlg(\C)$ is the monoidal unit $\mathbf{1} \in \C$, which therefore
possesses a canonical compatible $\Theta$-algebra structure. The corresponding object
will still be denoted by $\mathbf{1} \in \TCAlg(\C^\Theta)_k$. \\

We finish this part with a basic description of the $\s$-categories of
morphisms in $\tgscat_k$. Let $\C_1^\Theta$ and $\C_2^\Theta$ be two geometric $\Theta$-categories
and $\C_1$ and $\C_2$ their underlying symmetric monoidal $\s$-categories.
Recall that $\tgscat_k$ is defined as a full sub-$(2,\s)$-category of $C$, the lax-fiber product below
$$\xymatrix{
		\scat^{\otimes, pr}_{k} \ar[r]^-{q} \ar@{}[rd]^(0.3){}="s"^(0.7){}="t"\ar@{=>} "s";"t" &
		\Fun(\Delta^1, \gscat_{k})^{op} \\
		C \ar[r] \ar[u] & \mgscat_k. \ar[u]_-{p}
	}$$
Consequently, the $\s$-category $\Fun_{\tgscat_k}(\C_1^{\Theta}, \C_2^{\Theta})$ of morphisms in $\tgscat_k$ can be identified with a natural fiber product as well. More precisely, the mapping $\s$-category fits into a square of $\s$-categories
$$\xymatrix{
		\Fun_{\tgscat_k}(\C_1^{\Theta}, \C_2^{\Theta})\ar[r]\ar[d] &
		\Fun^R_{\gscat_{k}}\big(\TCAlg(\C_2^{\Theta}), \TCAlg(\C_1^{\Theta})\big)\ar[d]\\
		\Fun_{\scat^{\otimes, pr}_{k}}(\C_1,\C_2)\ar[r] &
		\Fun^R_{\gscat_{k}}\big(\TCAlg(\C_2^\Theta), \CAlg(\widetilde{\C_1})\big).
	}$$
Here the bottom functor sends a left adjoint $k$-linear symmetric monoidal functor $f^*\colon \C_1\to \C_2$
to the composite right adjoint
$$
	f_*\circ U^\Theta_{\E_\infty}\colon \TCAlg(\C_2^\Theta)\to \CAlg(\C_2)\to \CAlg(\C_1).
$$
The right functor sends a right adjoint $u_*\colon \TCAlg(\C_2^\Theta)\to \TCAlg(\C_1^\Theta)$
to the composite $U^{\Theta}_{\E_\infty}\circ u_*$.

\begin{lem}\label{l3}
	The above square exhibits $\Fun_{\tcat}(\C_1^{\Theta}, \C_2^{\Theta})$ as the full sub-$\s$-category
	of the fiber product on those tuples of a morphism $f^*\colon \C_1\to \C_2$ in
	$\scat_{k}^{\otimes,pr}$ and a right adjoint $u_*\colon \TCAlg(\C_2^\Theta)\to \TCAlg(\C_1^\Theta)$
	such that the commutative square of right adjoints in $\gscat_{k}$
	$$\xymatrix{
			\TCAlg(\C_2^\Theta) \ar[d]_-{U^\Theta_{\E_\infty}} \ar@{.>}[r]^-{u_*} & \TCAlg(\C_1^\Theta)
			\ar[d]^{U^\Theta_{\E_\infty}} \\
			\CAlg(\widetilde{\C_2}) \ar[r]_-{f_*} & \CAlg(\widetilde{\C_1})
		}$$
	is left adjointable: the induced natural transformation
	$f^* \circ U^\Theta_{\E_\infty} \Rightarrow U^\Theta_{\E_\infty}\circ u^*$ is an equivalence.
\end{lem}

\begin{proof}
	Let us write $U^{\E_\infty}\colon \CAlg(\C_1)\to \widetilde{\C_1}$ and
	$U^{\Theta}=U^{\E_\infty}\circ U^{\Theta}_{\E_\infty}$ for the forgetful functors.
	Unravelling the definitions, one sees that
	$\Fun_{\tgscat_k}(\C_1^{\Theta}, \C_2^{\Theta})$ is
	the full sub-$\infty$-category of the fiber product on the pairs $(f^*, u_*)$ such that
	the natural transformation $f^*\circ U^\Theta\Rightarrow U^\Theta\circ u^*$ (of geometric $\s$-functors)
	is an equivalence.
	This natural transformation is equivalent to the composition
	$f^*\circ U^{\E_\infty}\circ U^{\Theta}_{\E_\infty} \Rightarrow U_{\E_\infty}\circ f^*\circ U^{\Theta}_{\E_\infty}\Rightarrow U_{\E_\infty}\circ U^{\Theta}_{\E_\infty}\circ u^*$.
	The result follows because the first map is an equivalence and $U^{\E_\infty}$ is conservative.
\end{proof}

Taking the fiber of $\Fun_{\tgscat_k}(\C_1^{\Theta}, \C_2^{\Theta}) \to \Fun_{\scat_{k}^{\otimes, pr}}(\C_1, \C_2)$ over a fixed morphism $f \colon \C_1 \to \C_2$ in $\scat_{k}^{\otimes, pr}$, we obtain the following proposition.

\begin{prop}\label{p4}
	For two geometric $\Theta$-categories $\C_1^{\Theta}$ and $\C_2^{\Theta}$, and
	$f \colon \C_1 \to \C_2$ in $\scat_{k}^{\otimes, pr}$ a fixed $k$-linear symmetric monoidal $\s$-functor,
	we have a cartesian square
	$$ \xymatrix{\ar[d] \Fun^{R, adj}_{/\CAlg(\widetilde{\C_1})}(\TCAlg(\C_2^\Theta),\TCAlg(\C_1^\Theta))
			\ar[r] &
			\Fun_{\tcat}(\C_1^\Theta,\C_2^\Theta) \ar[d] \\
			\{*\} \ar[r]_{f} & \Fun_{\scat_{k}^{\otimes, pr}}(\C_1,\C_2),
		}$$
	where
	$$\Fun^{R, adj}_{/\CAlg(\widetilde{\C_1})}(\TCAlg(\C_2^\Theta),\TCAlg(\C_1^\Theta))  \subset \Fun^{R}_{/\CAlg(\widetilde{\C_1})}(\TCAlg(\C_2^\Theta),\TCAlg(\C_1^\Theta)) $$
	is the full sub-$\s$-category of right adjoints geometric $\s$-functors $u_*$
	making the square from Lemma \ref{l3} commute and left adjointable.
\end{prop}

\begin{rmk}\label{r2}
	The $\s$-category
	$\Fun^R_{/\CAlg(\widetilde{\C_1})}(\TCAlg(\C_2^\Theta),\TCAlg(\C_1^\Theta))$, and
	hence the fiber of $f$, is automatically an $\s$-groupoid because the forgetful
	$\s$-functor $\TCAlg(\C_1^\Theta) \to \CAlg(\C_1^\Theta)$
	is a conservative geometric $\s$-functor.
\end{rmk}

\subsection{Geometric \texorpdfstring{$\Theta$}{}-categories of modules}

To conclude this part on geometric $\Theta$-categories, we will
introduce geometric $\Theta$-categories of left $B$-modules for a given
$\Theta$-algebra $B$. As a first comment, if $\C^\Theta$ is a geometric $\Theta$-category,
we have the geometric $\s$-category $\TCAlg(\C^\Theta)$ of $\Theta$-algebras in $\C^\Theta$.
By convention a $\Theta$-algebra $B$ in $\C^\Theta$ is an object in $\TCAlg(\C^\Theta)_k$.
Equivalently, $B$ is a global cartesian section of the $\s$-functor
$\TCAlg(\C^\Theta) : \LCAlg_k \to \scat$.

Let us fix such a $\Theta$-algebra $B$ in $\C^\Theta$. We first consider
the underlying $\E_\s$ algebra in the underlying symmetric monoidal $\s$-category $\C$, namely
$B_0:=U_{\E_\s}^{\Theta}(B) \in \CAlg_k(\C)$. The
corresponding presentable symmetric monoidal $k$-linear $\s$-category
$\LMod_{B_0}(\C)$ of left $B_0$-modules
in $\C$ endowed with its natural symmetric monoidal structure $\otimes_{B_0}$ will
be denoted by $B_0\text{-}\Mod(\C)$.

We define a geometric $\Theta$-structure on $B_0\text{-}\Mod(\C)$ by considering the
composition of forgetful geometric $\s$-functors
$$B/\TCAlg(\C^\Theta) \longrightarrow B_0/\CAlg(\widetilde{\C})
	\longrightarrow B_0\text{-}\Mod(\widetilde{\C}).$$
On a fixed $A \in \LCAlg_k$ this corresponding forgetful $\s$-functor is given by the composition
{\footnotesize
\[
(A\otimes_k B)/\TCAlg(\C^\Theta)_A \to (A\otimes_k B_0)/\CAlg(\widetilde{\C}_A) \simeq \CAlg((A\otimes_k B_0)\text{-}\Mod(\widetilde{\C}_A)) \to (A\otimes_k B_0)\text{-}\Mod(\widetilde{\C}_A).
\]
}


The above geometric $\s$-functor $B/\TCAlg(\C^\Theta) \longrightarrow
	B_0\text{-}\Mod(\widetilde{\C})$
defines a new geometric $\Theta$-category whose underlying
presentable $k$-linear symmetric monoidal$\s$-category is $B_0\text{-}\Mod(\C)$,
and whose geometric $\s$-category of $\Theta$-algebras
is $B/\TCAlg(\C^\Theta)$.

\begin{df}\label{d9}
	We will refer to the geometric $\Theta$-category constructed above
	$$B/\TCAlg(\C^\Theta) \longrightarrow B_0\text{-}\Mod(\widetilde{\C})$$
	as the \emph{geometric $\Theta$-category of $B$-modules in $\C$}, and denote it simply by
	$B\text{-}\Mod(\C^\Theta)$.
\end{df}

The geometric $\Theta$-category of $\Theta$-modules in $\C^\Theta$ receives a
natural geometric $\Theta$-functor from $\C^\Theta$
by tensoring with $B$. This natural morphism $\C^\Theta \to B\text{-}\Mod(\C^\Theta)$
can be represented by the following commutative diagram of geometric $\s$-categories
$$\xymatrix{
		\TCAlg(\C^\Theta) \ar[r] \ar[d]_-{B \coprod -} & \CAlg(\widetilde{\C}) \ar[d]^-{B_0\otimes} \ar[r] &
		\widetilde{\C} \ar[d]^-{B_0\otimes} \\
		B/\TCAlg(\C^\Theta)  \ar[r] & B_0/\CAlg(\widetilde{\C}) \ar[r] & B_0\text{-}\Mod(\widetilde{\C}).
	}$$
Here the rows are right adjoints whereas the vertical morphisms are left adjoints,
whose right adjoints (forgetting the maps from $B$ and from $B_0$) commute with the horizontal functors.

We can now state the following proposition, which is an extension to the context of
geometric $\Theta$-categories
of the results \cite[Cor.~4.8.5.21]{HA} on symmetric monoidal $\s$-categories and commutative algebras.

\begin{prop}\label{p5}
	Let $\C^\Theta$ be a geometric $\Theta$-category. The $\s$-functor sending a
	$\Theta$-algebra $B \in \TCAlg(\C^\Theta)$
	to $\C^\Theta \to B\text{-}\Mod(\C^\Theta)$ induces a
	fully faithful left adjoint $\s$-functor
	$$\TCAlg(\C^\Theta) \longrightarrow \C^\Theta/\tgscat_k.$$
\end{prop}

\begin{proof}
	Unwinding the definitions, this is a consequence of the following two statements.
	\begin{enumerate}
		\item For any presentable $k$-linear symmetric monoidal $\s$-category $\C$,
		      the $\s$-functor sending a commutative algebra $B_0 \in \CAlg(\C)$
		      to $\C \to B_0\text{-}\Mod(\C)$ induces a fully faithful left adjoint functor of $(2, \s)$-categories
		      $$\CAlg(\C) \longrightarrow \C/\scat_{k}^{\otimes,pr}.$$
		\item For any $\s$-category $\C$, the $\s$-functor
		      $$\C \to (\scat/\C)^{op}$$
		      sending $x \in \C$ to the comma $\s$-category $x/\C$ with the projection $x/\C \to \C$,
		      and a morphism $u \colon y\to x$ to the composition $x/\C \to y/\C$ with $u$,
		      defines a full embedding.
	\end{enumerate}

	Note that the $\infty$-category of maps $B\text{-}\Mod(\C)\to \C'$ in $\C/\scat^{\otimes,pr}_k$
	is in fact a space:
	any natural transformation $\mu\colon f\Rightarrow g$ between morphisms
	$f, g\colon B\text{-}\Mod(\C)\to \C'$ in $\C/\scat_{k}^{\otimes,pr}$ is an equivalence.
	Indeed, the class of $B$-modules $M$ such that $\mu_M$ is an equivalence
	is closed under colimits and contains the free $B$-modules.
	In light of this, statement $(1)$ is proven in \cite[Thm.~4.8.5.11, Cor.~4.8.5.21]{HA},
	whereas statement $(2)$ is simply a version of the Yoneda lemma. \\

	Let $B\in \TCAlg(\C^\Theta)$ be a $\Theta$-algebra in $\C^\Theta$
	and $g\colon \C^\Theta\to \C_2^{\Theta}$ a geometric $\Theta$-functor.
	Let $g_*(\mathbf{1})\in \TCAlg(\C^\Theta)_k$ be the image of $\mathbf{1}\in \TCAlg(\C_2^{\Theta})_k$
	under the right adjoint $g_*$.
	We then have the following commutative square of mapping spaces
	(rather than $\s$-categories, by Remark \ref{r2})
	$$\xymatrix{
			\Map_{\C^\Theta/\tgscat_k}(B\text{-}\Mod(\C^\Theta),\C_2^{\Theta}) \ar[r] \ar[d] &
			\Map_{\TCAlg(\C^\Theta)_k}(B,g_*(\mathbf{1})) \ar[d] \\
			\Map_{\C/\scat_{k}^{\otimes,pr}}(B_0\text{-}\Mod(\C),\C_2) \ar[r] & \Map_{\CAlg(\C)}(B_0,g_*(\mathbf{1})).}
	$$
	Here the top horizontal map sends a geometric $\Theta$-functor
	$f\colon B\text{-}\Mod(\C^{\Theta})\to \C_2^{\Theta}$ to the unit map
	$B\to f_*(\mathbf{1})$ in $\TCAlg(B\text{-}\Mod(\C^{\Theta}))_k$.
	The bottom horizontal map is defined similarly.

	It now suffices to verify that the top horizontal map is an equivalence.
	Indeed, this shows that the functor $B\mapsto B\text{-}\Mod(\C^\Theta)$
	is a left adjoint. Taking $\C_2^{\Theta}=B_2\text{-}\Mod(\C^\Theta)$,
	so that $g_*(\mathbf{1})=B_2$, shows that it is fully faithful.

	By property (1) reminded above, the bottom horizontal map is an equivalence.
	Let us therefore fix a $k$-linear symmetric monoidal $\s$-functor
	$f\colon B\text{-}\Mod(\C)\to \C_2$ under $\C$,
	and let us compare the induced map between the fibers of the two vertical maps.
	By Proposition \ref{p4}, there is a canonical equivalence
	between $\Map_{\C^\Theta/\tgscat_k}(B\text{-}\Mod(\C^\Theta),\C_2^\Theta)_f$ and the
	space of all possible limit preserving geometric $\s$-functors $u$ filling up the diagram below
	of right adjoints between geometric $\s$-categories
	$$\xymatrix{
			\ar@{.>}@/_4pc/[dd]_ -{u} \TCAlg(\C_2^\Theta) \ar[d]_-{g_*} \ar[r] & \ar@/_3pc/[dd]_>>>>>>>{f_*}
			\CAlg(\widetilde{\C_2}) \ar[d]^-{g_*} \\
			\TCAlg(\C^\Theta) \ar[r]|(0.635)\hole & \CAlg(\widetilde{\C}) \\
			B/\TCAlg(\C^\Theta) \ar[r] \ar[u] & B_0/\CAlg(\widetilde{\C}) \ar[u]
		}$$
	such that $f^*\circ U^{\Theta}_{\E_\infty}\Rightarrow U^{\Theta}_{\E_\infty}\circ u^*$ is an equivalence.

	Note that there is an equivalence of geometric $\s$-categories
	$$
		\TCAlg(\C_2^{\Theta})\times_{\TCAlg(\C^\Theta)} B/\TCAlg(\C^\Theta) \simeq g(B)/\TCAlg(\C_2^{\Theta})
	$$
	since $g\colon \TCAlg(\C^\Theta)\to \TCAlg(\C_2^{\Theta})$ is left adjoint to $g_*$, and similarly for commutative algebras. Property (2) recalled at the start of the proof therefore identifies the space of $u$ filling the diagram with the fiber at $f$ of the natural morphism
	$$\Map_{\TCAlg(\C_2^\Theta)_k}(g(B),\mathbf{1}) \to \Map_{\CAlg(\C_2)}(g(B_0),\mathbf{1}).$$
	By adjunction, this is equivalent to the fiber at $f$ of the natural morphism
	$$\Map_{\TCAlg(\C^\Theta)_k}(B,g_*(\mathbf{1})) \to \Map_{\CAlg(\C)}(B_0,g_*(\mathbf{1})).$$
	The result now follows by noting that for each map of $\Theta$-algebras $B\to g_*(\mathbf{1})$, the natural transformation $g_*(\mathbf{1})\otimes_{B_0}
		U^{\Theta}_{\E_\infty}(-)\Rightarrow U^{\Theta}_{\E_\infty}(g_*(\mathbf{1})\amalg_B -)$ is an equivalence since $U^{\Theta}_{\E_\infty}$ preserves colimits.
\end{proof}

Proposition \ref{p5} can be usefully combined with the following recognition result.
For this, we note that a geometric $\Theta$-functor $f \colon \C_1^\Theta \to \C_2^\Theta$ always induces
an adjunction on the level of the corresponding geometric $\s$-categories of $\Theta$-algebras
$$f \colon \TCAlg(\C_1^\Theta) \leftrightarrows \TCAlg(\C_2^\Theta) : f_*$$
where $f$ and $f_*$ commute
with the forgetful $\s$-functors to $\widetilde{\C_1}$ and $\widetilde{\C_2}$.
For any $B \in \TCAlg(\C_1^\Theta)$, this yields
a well-defined $\Theta$-functor at the level of modules
$$f \colon B\text{-}\Mod(\C_1^\Theta) \to f(B)\text{-}\Mod(\C_2^\Theta).$$
Applying this to $B = f_*(\mathbf{1})$, and composing with the base change along the counit
$f(f_*(\mathbf{1})) \to \mathbf{1}$, we obtain a natural geometric $\Theta$-functor
$$f_*((\mathbf{1}))\text{-}\Mod(\C_1^\Theta) \to \C_2^\Theta$$
whose underlying adjunction of geometric $\s$-categories takes the form
$$
	\mathbf{1}\otimes_{f(f_*(\mathbf{1}))} f(-)\colon f_*(\mathbf{1})\text{-}\Mod(\C_1)\leftrightarrows
	\widetilde{\C_2} : f_*.
$$

\begin{prop}\label{p6}
	Let $\C_1^\Theta \to \C_2^\Theta$ be a geometric $\Theta$-functor and $f \colon \C_1 \to \C_2$ the
	underlying $k$-linear
	symmetric monoidal $\s$-functor. We assume that the right adjoint $f_* \colon \C_2 \to \C_1$ of $f$ satisfies the following conditions.
	\begin{enumerate}
		\item The $\s$-functor $f_*$ is conservative and preserves geometric realizations.
		\item For $y \in \C_2$ and $x \in \C_1$, the natural morphism
		      $$x\otimes f_*(y) \to f_*(f(x) \otimes y)$$
		      is an equivalence in $\C_1$.
	\end{enumerate}
	Then the natural geometric $\Theta$-functor
	$$f_*(\mathbf{1})\text{-}\Mod(\C_1^\Theta) \longrightarrow \C_2^\Theta$$
	is an equivalence of geometric $\Theta$-categories.
\end{prop}

\begin{proof}
	The underlying $k$-linear symmetric monoidal $\s$-functor
	$f_*(\mathbf{1})\text{-}\Mod(\C_1) \to \C_2$ is an equivalence by the second part of
	\cite[Cor.~4.8.5.21]{HA}. As forgetting the $\Theta$-structure $\tgscat_k \to \scat_{k}^{\otimes,pr}$
	is conservative, this implies the proposition.
\end{proof}

\subsection{Algebraic and rigid \texorpdfstring{$\Theta$}{}-categories}

We finish the section with the notion of algebraic and rigid $\Theta$-categories. These are, for the purpose
of the application to Tannaka duality, the most important classes of $\Theta$-categories.

\begin{df}\label{d10}
	A geometric $\Theta$-category $\C^\Theta$ (over $k$) is \emph{algebraic} if it satisfies the following two conditions.
	\begin{enumerate}
		\item The underlying presentable symmetric monoidal $\s$-category $\C$ is compactly generated.
		\item The geometric $\s$-monad $M$ associated to the $\Theta$-structure of $\C^\Theta$ is an
		      algebraic monad over $\widetilde{\C}$ in the sense of \S \ref{sec:AlgebraicMonads}.
	\end{enumerate}
	The \emph{$(2,\s)$-category of algebraic $\Theta$-categories} (over $k$) is the full sub-$(2,\s)$-category
	of $\tgscat_k$ spanned by the algebraic $\Theta$-categories. It will be denoted by $\atcat_k$.
\end{df}

From an intuitive point of view, an \emph{algebraic $\Theta$-category $\C^\Theta$} over $k$
then consists of the following pieces of data.

\begin{enumerate}
	\item A $k$-linear presentable symmetric monoidal
	      $\s$-category $\C$.
	\item A commutative diagram of right adjoints in $\scat_k^{geo}$
	      $$\xymatrix{\TCAlg(\C^\Theta) \ar[d] \ar[r] & \CAlg(\widetilde{\C}) \ar[dl]^-{U} \\
			      \widetilde{\C}. & }$$
\end{enumerate}

We ask moreover that the data above satisfies the following conditions.

\begin{enumerate}
	\item The $\s$-category $\C$ is compactly generated: $\C \simeq \Ind(\C_c)$ for
	      $\C_c \subset \C$ the full sub-$\s$-category of compact objects in $\C$.
	\item The right adjoint $\TCAlg(\C^\Theta) \to \CAlg(\widetilde{\C})$ is conservative
	      and preserves all colimits.
	\item The geometric monad associated to the right adjoint $\TCAlg(\C^\Theta) \to \widetilde{\C}$
	      is an algebraic monad over $\widetilde{\C}$.
\end{enumerate}

\begin{rmk}
	By definition $\atcat_k$ is a full sub-$(2,\s)$-category of $\tgscat_k$.
	In particular, the morphisms between algebraic $\Theta$-categories simply are
	the geometric $\Theta$-functors. We will however sometimes use \emph{algebraic $\Theta$-functor}
	to refer to a morphism in $\atcat_k$.
\end{rmk}

Using our corollary \ref{corpol2} we can easily describe an algebraic
$\Theta$-category $\C^\Theta$ as a pair $(\C, \Theta^{\leq *})$ consisting of a
$k$-linear compactly generated symmetric monoidal $\s$-category $\C$, and
a pure filtered monad $\Theta^{\leq *}$ on
$\widetilde{\C}$, together with a morphism of algebraic filtered monads
$$\Sym_{\E_\s}^{\leq *} \to \Theta^{\leq *}.$$
Note that, as mere endofunctors, we have a canonical decomposition
$$\Theta^{\leq n} \simeq \bigoplus_{i\leq n} \Theta^i$$
where each $\Theta^i$ is homogeneous of degree $i$. In particular, 
forgetting the filtered monad structure, the algebraic endofunctor $\Theta^{\leq *}$
is canonical equivalent to the direct sums of $\Theta^i$.
We ask moreover that the data above satisfies the following conditions:
for two objects $x$ and $y$ in $\C$,
the natural morphisms
$$\Sym^0(0) = \mathbf{1}_\C \to \Theta^0(0)$$
$$\bigoplus_{i+j = n}\Theta^i(x)\otimes \Theta^j(y) \to \Theta^{n}(x\oplus y)$$
are equivalences in $\C$ (the second of these morphism being
defined because $\Theta-\CAlg(\C^\Theta)_k \to \CAlg(\widetilde{\C})$ preserves
push-outs). The individual operations $\Theta^i$ are polynomial
endomorphisms of $\widetilde{\C}$ homogeneous of degree $i$, and
can be seen as a categorification of the divided power function
$x \mapsto \frac{x^i}{i!}$. The algebraic monad $\Theta^{\leq *}$ itself, which is the core
of the $\Theta$-structure is then a \emph{categorified exponential function defined on $\C$}. \\

The following definition is meant to fix notations and terminology.

\begin{df}\label{d11}
	For an algebraic $\Theta$-category $\C^\Theta$ the geometric endofunctor
	$$\Theta^i : \widetilde{\C} \to \widetilde{\C}$$
	is called the \emph{$i$-th $\Theta$-operation}. The pure filtered monad
	$\Theta^{\leq *}$ is called the \emph{algebraic $\Theta$-structure} of $\C^\Theta$.
\end{df}

\begin{rmk}
	\begin{enumerate}
		\item For a given $A \in \LCAlg_k$, if necessary, we will use the notation
		      $\Theta^i_A$ for the induced endofunctor on the $\s$-category $\widetilde{\C}_A$.
		\item  In \cite{nuitentoen} the notion of (non-geometric) $\Theta$-categories have been presented.
		      The individual operations $\Theta^i$ of the definition above are typically not available to the notion of
		      $\Theta$-categories of \cite{nuitentoen}. This is the reason for the imperfect Tannakian duality statements
		      proved in \cite{nuitentoen}.
	\end{enumerate}

\end{rmk}

Note that the operations $\Theta^i$ are not only endofunctors, but
polynomial endofunctors homogeneous of degree $i$ (relative to $k$). As explained above,
they come equipped with
functorial equivalences
$$\bigoplus_{i+j = n}\Theta^i(x) \otimes \Theta^j(y) \simeq \Theta^{n}(x\oplus y) \qquad \Theta^0(x) \simeq \mathbf{1}_T \qquad \Theta^1(x) \simeq x$$
and with natural transformation as well
$$\Theta^j(\Theta^i(x)) \to \Theta^{ij}(x)$$
reflecting the monadic behavior. The
complete $\Theta$-structure provides higher coherences for theses natural
morphisms in the $(\s,2)$-category of algebraic $\s$-categories over $k$.

As a final comment, we note that an algebraic $\Theta$-functor $f : \C_1^\Theta \to \C_2^\Theta$
induces a $k$-linear symmetric monoidal $\s$-functor $f : \C_ 1 \to \C_2$, and comes equipped with
canonical equivalences
$$\Theta^i (f) \simeq f(\Theta^i).$$
Therefore, algebraic $\Theta$-functors strictly preserve the $\Theta^*$-operations,
as this follows from the right adjointable property found inside the definition of morphisms
of geometric $\mu$-categories. There obviously is another weaker definition of \emph{lax algebraic $\Theta$-functor},
which merely comes equipped with, possibly non invertible, natural transformations
$$\Theta^i (f) \Rightarrow f(\Theta^i).$$
These will not be studied in the present paper. \\

We finish with the notion of rigid (algebraic) $\Theta$-categories.

\begin{df}\label{d12}
	An algebraic $\Theta$-category $\C^\Theta$ is \emph{rigid} if it satisfies the following two
	conditions.
	\begin{enumerate}
		\item
		      For all $i$, and all $A \in \LCAlg_k$
		      the $\Theta$-operation $\Theta_A^i$ preserves the compact objects in $\widetilde{\C}_A$.
		\item For any $A \in \LCAlg_k$ the compact objects in $\widetilde{\C}_A$
		      are precisely the dualizable objects with respect to the symmetric monoidal structure.
	\end{enumerate}
	The full sub-$(\s,2)$-category of $\atcat_k$ spanned by rigid $\Theta$-categories
	is denoted by $\ratcat_k$.
\end{df}

It is a standard fact that any natural transformation between colimit preserving
symmetric monoidal $\s$-functors between rigid symmetric monoidal $\s$-categories
is in fact an equivalence. Combined with remark \ref{r2} we deduce that
the $(\s,2)$-category $\ratcat_k$ is in fact an $(\s,1)$-category. \\

One important property of rigid $\Theta$-categories is
the existence of limits. We state this as the theorem below.

\begin{thm}\label{t2}
	The $\s$-category $\ratcat_k$ admits small limits.
\end{thm}

\begin{proof}
	We construct the limit of a small diagram $\C^\Theta(-) : I \to \ratcat_k$ explicitly as follows.
	As a start we fix some notations. Forgetting the $\Theta$-structure provides
	an underlying diagram of geometric $\s$-categories $\C(-) : I \to \gscat_k$. The $\Theta$-structures
	define a diagram of filtered monads $i \mapsto \Theta^{\leq *}(i)$ on $i\mapsto \C(i)$, which
	can be seen as a filtered monad on $\C$ considered as an object in
	$\Fun(I,\scat)$.

	We also have an induced diagram of rigid symmetric monoidal $k$-linear
	$\s$-categories obtained by forgetting the $\Theta$-structure and the geometric $\s$-categorical structure
	$$\C(-) : I \to \scat_k.$$
	As symmetric monoidal $\s$-functors preserve dualizable objects, they also preserve
	compact objects under the rigid condition. Therefore, by considering the small
	$\s$-category of compact objects we obtain an induced diagram of symmetric monoidal,
	stable, karoubian complete, $k$-linear $\s$-categories
	$$\C(-)_c : I \to \scat_k^{\otimes}.$$
	This diagram has a limit in $\scat_k^{\otimes}$, $\C_c = \lim_{i \in I}\C(i)_c$, which can be
	completed by filtered colimits to get a presentable, rigid symmetric monoidal $k$-linear $\s$-category
	$$\C := \Ind(\C_c).$$
	Note that $\C$ is a priori not equivalent to the naive limit of the diagram
	of $\s$-categories $i \mapsto \C(i)$,
	except when this limit is already known to be compactly generated.

	By the rigidity conditions the filtered monad $\Theta^{\leq *}(-)$ restricts to a filtered
	monad on compact (or rigid) objects. Therefore, for any $q$ and any $i \in I$, the $\Theta^q$-operation
	on $\C(i)$ is represented by a $k$-linear dg-functor between small dg-categories
	$$\Theta^q_i : \gamma_k^q(\C(i)_c) \to \C(i)_c.$$
	Passing to the limit along $i \in I$ we get an induced $\Theta^q$-operation on $\C_c=\lim_{i \in I}\C(i)_c$
	$$\Theta^q : \gamma_k^q(\C_c) = \gamma_k^q(\lim_{i\in I}\, \C(i)_c) \to \lim_{i\in I}\gamma_k^q(\C(i)_c) \to
		\lim_{i \in I}\C(i)_c = \C_c.$$
	These combine into a pure filtered monad $\Theta^{\leq *}$ on $\C = \Ind(\C_c)$ and thus an algebraic
	monad $\Theta$ on $\C$, which is called the \emph{limit algebraic monad} induced on $\C$.

	It remains to construct the morphism of algebraic monads $\Sym_{\E_\s} \to \Theta$. For this,
	we write $\E_\s$ as a filtered colimit of the algebraic $\E_n$-monads (we simplify notations here,
	by writing $\E_n$ instead of $\Sym_{\E_n}$)
	$$\E_\s = \colim{n}\, \E_n.$$
	For any $n$, the graded pieces of the $\E_n$-monad preserve the compact objects. We can thus
	do the same construction as we have done for the construction of the limit
	algebraic monad $\Theta$. Starting from the morphism
	of algebraic pure filtered monads $\E^{\leq *}_n \to \Theta^{\leq *}$, on the object $\C^\Theta(-)$,
	and performing the limit along $I$, provides a well defined morphism of algebraic monads
	$\phi_n : \E_n \to \Theta$ over the geometric $\s$-category $\widetilde{\C}$. These morphisms $\phi_n$
	are compatible with respect $n$, and provides a diagram of morphisms of algebraic monads
	$$\E_1 \to \E_2 \to \dots \to \E_n \to \dots \to \Theta.$$
	Finally, passing to the colimit along $n$ we obtain the wanted morphism
	$$\phi : \E_\s = \colim{n}\, \E_n \to \Theta$$
	of algebraic monads over $\C$.

	The above construction of $\C$, $\Theta$ and $\phi$ defines a rigid $\Theta$-category which can be
	checked to be a limit of the diagram $\C^\Theta(-)$ in $\ratcat_k$ by applying
	the decomposition of mapping spaces of Proposition \ref{p4}.\\
	Let us verify that this is indeed the limit of the diagram $\C^\Theta(-)$ in $\ratcat_k$, i.e. (by Remark \ref{r2}) that for any rigid $\Theta$-category $\mathcal{D}$, the canonical map $$\Map_{\ratcat_k}(\mathcal{D}^\Theta,\C^\Theta)\;\xrightarrow{\ \sim\ }\;\lim_{i\in I}\Map_{\ratcat_k}(\mathcal{D}^\Theta,C^\Theta(i))$$ is an equivalence.
		First of all, by definition of $\mathcal{C}$, it is clear that the limit property holds at the level of the underlying symmetric monoidal $\s$-categories. For an arbitrary map $f: \mathcal{D} \to \C$ in $\scat_k^{\otimes}$, limit of $f_i: \mathcal{D} \to \mathcal{C}(i)$, by Proposition \ref{p4}, the fiber over $f$ of $$\mathsf{Map}_{\tgscat}(\mathcal{D}^{\Theta},\C^{\Theta}) \longrightarrow \mathsf{Map}_{\scat_k^{\otimes}} (\mathcal{D}, \mathcal{C})$$ is the space $\Fun^{R, adj}_{/\CAlg(\widetilde{\D})}(\TCAlg(\C^\Theta),\TCAlg(\mathcal{D}^\Theta))$. By Barr-Beck (Remark \ref{r1}) and purity (Corollaries \ref{corpol} and \ref{corpol2}), a functor in this fiber consists of coherent families of equivalences $$ f(\Theta^q(x))\simeq \Theta_D^q(f(x)), \qquad q\ge 0,$$
		compatible with the co-associativity/unit constraints of the graded (co)monad structure. Since $\Theta^q$ was constructed as the limit over $i$ of the $\Theta_i^q$ , this space of coherent families is the limit over $i$ of the analogous spaces for the $f_i$'s, i.e. $$\Fun^{R, adj}_{/\CAlg(\widetilde{\D})}(\TCAlg(\C^\Theta),\TCAlg(\mathcal{D}^\Theta)) \simeq \lim_i \Fun^{R, adj}_{/\CAlg(\widetilde{\D})}(\TCAlg(\C(i)^\Theta),\TCAlg(\mathcal{D}^\Theta)).$$ We conclude by the functoriality in the variable $\mathcal{C}_2^{\Theta}$ of the pullback diagram of Proposition \ref{p4}.

\end{proof}

\subsection{Base change of geometric \texorpdfstring{$\Theta$}{}-categories}

Geometric $\Theta$-categories can be base changed as follows. For $\C^\Theta \in \gscat_k$,
and any $A \in \LCAlg_k$, we have a base change
$A \otimes_k \C$, also denoted by $\C_A$ defined as follows. The underlying
symmetric monoidal $A$-linear $\s$-category of $\C_A$ simply is $\D(A)\hotimes_k\C = \widetilde{\C}_A$.
We represent the $\Theta$-structure as a geometric $\s$-functor over $k$
$$\Theta-\Alg(\C^\Theta) \to \widetilde{\C}.$$
Geometric $\s$-categories and geometric $\s$-functors can be base changed along
the morphism of $LSym$-algebras by the restriction
along the forgetful $\s$-functor $\LCAlg_A \to \LCAlg_k$
$$A\otimes_k : \gscat_k \to \gscat_A.$$
We base change of the $\Theta$-structure then
provides a geometric $\s$-functor between geometric $\s$-categories over $A$
$$A\otimes_k \Theta-\Alg(\C^\Theta) \to A\otimes_k \widetilde{\C} = \widetilde{\C_A}.$$
This data now defines a geometric $\Theta$-category over $A$, and this procedure defines
a $(\s,2)$-functor
$$A\otimes_k - : \tgscat_k \to \tgscat_A.$$

\begin{df}\label{dbasechange}
	With the notation above the geometric $\Theta$-category $A\otimes \C^\Theta$ is
	called the \emph{base change of $C^\Theta$ along $k\to A$}. It is also denoted by
	$\C^\Theta_A \in \gscat_A$.
\end{df}

We have seen that algebraic $\s$-functors are stable by change of base (see Corollary \ref{cl2}), and
it is therefore easy to check
that the base change of geometric $\Theta$-categories does preserve algebraic $\Theta$-categories.
Similarly, the following proposition shows that the base change preserves rigid $\Theta$-categories as well.

\begin{prop}\label{pbasechange}
	Let $\C^\Theta \in \ratcat_k$ be a rigid $\Theta$-category over $k$. Then for any $k \to A$ in
	$\LCAlg_k$ the base change $\C^\Theta_A$ remains a rigid $\Theta$-category.
\end{prop}

\begin{proof}
	We first need to prove that the symmetric monoidal $\s$-category $\C_A = \D(A)\hotimes_k\C$ remains
	rigid. But this follows from the fact that its compact objects are generated by colimits
	and retracts by objects of the form $A \otimes x$ for $x$ compact in $\C$. This implies
	that all compact objects in $\C_A$ are dualizable. Conversely,
	$A \otimes \mathbf{1}$, which is the unit in $\C_A$ is compact because $\mathbf{1}$ is compact
	in $\C$. This implies that all dualizable
	objects in $\C_A$ are also compact.

	To finish the proof of the proposition we need to show that
	the $\Theta$-structure on $\widetilde{\C_A}$ preserves compact objects, but this is obvious
	as, by definition, $\Theta^i_B$ preserve compact objects in $\widehat{\C}_B$ for any
	$i$ and any $B$.

\end{proof}

\section{Algebraic stacks and \texorpdfstring{$\Theta$}{}-categories}

We work over a discrete ground commutative ring $k$.

\subsection{\texorpdfstring{$\Theta$}{}-Structures on quasi-coherent and perfect complexes}

We let $\St_k$ be the $\s$-category of (underived) stacks over $k$, for the fpqc topology.
For any $k$-linear $\LSym$-algebra $A \in  \LCAlg_k$,
we have a commutative diagram of right adjoints
$$\xymatrix{
		\CAlg_A \ar[r] \ar[rd] & \LCAlg_A \ar[d] \\
		& \D(A),
	}
$$
induced from the morphism of monads $\E_\s \to \LSym$ over $\D(A)$. We can apply this
to $A \otimes_k B$ for $A$ varying in $\LCAlg_k$ and fixed $B$
and get this way a commutative diagram of right adjoints
functorial in $A \in \LCAlg_k$
$$\xymatrix{
		\CAlg_{A\otimes_k B} \ar[r] \ar[rd] & \LCAlg_{A\otimes_k B} \ar[d] \\
		& \D(A\otimes_k B).
	}
$$
This defines a geometric $\Theta$-category $\D^\Theta(B)$, and more generally an $\s$-functor
$$\D^\Theta(-) : \LCAlg_k \to \tgscat_k$$
sending $B \in \LCAlg_k$ to $\D^\Theta(B)$, and a morphism $B \to B'$ to the
base change $B'\otimes_B -$. Note that the $\Theta$-structure on $\D^{\Theta}(B)$
has $\D(B)$ an underlying symmetric monoidal $k$-linear $\s$-category, and
the corresponding algebraic monad is $\LSym_B$ together with its natural
morphism $\E_\s \to \LSym_B$ of monads over $\D(B)$. For any $B$ the geometric
$\Theta$-category $\D(B)$ is moreover algebraic and rigid in the sense of Definition \ref{d12}.

We can pre-compose the above $\s$-functor with the inclusion of discrete commutative
$k$-algebras $\CAlg_k^\heart \hookrightarrow \LCAlg_k$ and get this way an $\s$-functor
$$\CAlg_k^\heart \to \ratcat_k.$$

\begin{lem}
	The above $\s$-functor $\D^{\Theta}(-) : \CAlg_k^\heart \to \ratcat_k$
	is a stack for the fpqc topology on $\Aff_k = (\CAlg_k^\heart)^{op}$.
\end{lem}

\begin{proof}
	By the explicit construction of limits in $\ratcat_k$ given in the proof of Theorem \ref{t2},
	we have to show that the underlying $\s$-functor sending $B$ to the $\s$-category of compact
	objects in $\D(B)$ is a stack. But compact objects in $\D(B)$ are precisely the perfect
	complexes of $B$-modules, and we know that the $B\mapsto \Parf(B)$ is indeed an fpqc-stack
	(see \cite[Cor. 1.3.7.4]{hagII}).
\end{proof}

\begin{df}\label{d13}
	The stack of rigid $\Theta$-categories $B \to \D^\Theta(B)$ will be denoted by $\IP^{\Theta}$,
	and is called the \emph{stack of ind-perfect complexes}.
\end{df}

The above notation and terminology is justified as follows. For any stack $X \in \St_k$,
we can form the value of $\IP^\Theta$ on $X$ by left Kan extension in the usual manner
$$\IP^\Theta(X) = \lim_{\Spec\, B \to X}\IP^{\Theta}(\Spec\, B).$$
The limit in the above formula is taken in $\ratcat_k$, and thus on the level of $\s$-categories
it can be identified with the ind-completion
of $\Parf(X) = \lim_{\Spec\, B \to X}\Parf(\Spec\, B)$. This is by definition the $\s$-category
$\IP(X)$ of ind-objects in $\Parf(X)$.

\begin{rmk}\label{r3}
	We warn the reader that for $X \in \St_k$ there is a canonical morphism
	$$\IP(X) \to \QCoh(X)$$
	induced from the inclusion $\Parf(X) \hookrightarrow \QCoh(X)$. However, this
	$\s$-functor is, in general, far from being an equivalence. It is an equivalence precisely when
	$X$ is a perfect stack in the sense of \cite[\S 1.1]{zbMATH05797887},
	but most of the stacks involved in the Tannakian
	duality are not perfect.
\end{rmk}

We have thus defined an $\s$-functor
$$\St_k \to (\ratcat_k)^{op}$$
sending $X$ to $\IP^\Theta(X)$. We will refine this construction by introducing
$t$-structures in the picture. These are exposed in the next
section.

\subsection{Positive and faithfully positive objects}

Let $\C$ be a presentable, stable symmetric monoidal $\s$-category. We assume that $\C$
is equipped with a $t$-structure $\C^{\leq 0} \subset \C$, which is compatible with
the symmetric monoidal structure. We use here the cohomological convention
and $\C^{\leq 0}$ thus refers to the full sub-$\s$-category of connective objects. The compatibility
condition states that $\C^{\leq 0}$ is stable by the monoidal structure and that
$\mathbf{1} \in \C^{\leq 0}$.

\begin{df}\label{d14}
	Let $\C$ be as above and $x$ an object in $\C$.
	\begin{enumerate}
		\item The object $x$ is called \emph{of positive Tor-dimension} if
		      $$x\otimes - : \C \to \C$$
		      preserves the sub-$\s$-category $\C^{\geq 0} \subset \C$ of co-connective objects.
		\item The object $x$ is called \emph{faithfully of positive Tor-dimension} if
		      it is of positive Tor-dimension and if moreover $x\otimes - : \C \to \C$ is
		      a conservative $\s$-functor.
	\end{enumerate}
\end{df}

We pursue with the interaction between $t$-structure and rigidity. We set the following definition.

\begin{df}\label{d15}
	\begin{enumerate}
		\item Let $\C$ be a presentable, stable and compactly generated $\s$-functor endowed
		      with a $t$-structure. We say that the $t$-structure is \emph{compactly generated} if
		      connective objects are filtered colimits of connective and compact objects
		      $$\C^{\leq 0} \simeq  \Ind(\C^{\leq 0}\cap \C_c).$$
		\item  Let $\C$ be a presentable, stable symmetric monoidal $\s$-category,
		      equipped with a $t$-structure $\C^{\leq 0} \subset \C$, which is compatible with
		      the symmetric monoidal structure. We say that the pair $(\C^{\leq 0},\C)$
		      is \emph{rigid}, if $\C$ is rigid and the $t$-structure is compactly generated.
	\end{enumerate}

\end{df}

The main result that we will use on rigid t-structures is the following preservation of
objects of positive Tor-dimension.

\begin{prop}\label{p7}
	Let $f : \C \to \D$ be a symmetric monoidal colimit preserving $\s$-functor between
	presentable and stable symmetric monoidal $\s$-categories
	equipped with compatible $t$-structures $\C^{\leq 0} \subset \C$ and $\D^{\leq 0} \subset \D$.
	We assume that $(\D^{\leq 0},\D)$ is rigid, $\C$ is rigid, and that $f$ is right $t$-exact. Then,
	$f$ preserves objects of positive Tor-dimension. If moreover the right adjoint $f_* : \D \to \C$
	of $f$ is conservative then $f$ preserve objects faithfully of positive Tor-dimension.
\end{prop}

\begin{proof}
	Let $x \in \C$ of positive Tor-dimension and $y \in \D^{>0}$. For $z \in \D^{\leq 0} \cap \D_c$,
	we have
	$$\Map_\D(z,f(x)\otimes y) \simeq \Map_\D(\mathbf{1},f(x)\otimes y \otimes z^\vee) \simeq
		\Map_\C(\mathbf{1},f_*(f(x)\otimes y \otimes z^\vee)).$$
	But, as $\C$ and $\D$ are rigid, the projection formula holds and we have
	$$f_*(f(x)\otimes y \otimes z^\vee) \simeq x \otimes f_*(y\otimes z^\vee).$$
	For any other connective compact object $z' \in \D^{\leq 0} \cap \D_c$ we have
	$$\Map_\D(z',y\otimes z^\vee) \simeq \Map_{\D}(z'\otimes z,y) \simeq 0$$
	because $y \in \D^{>0}$ and $z'\otimes z$ is connective. As
	$(\D^{\leq 0},\D)$ is assumed to be rigid, this implies that $y\otimes z^\vee$ lies in $\D^{>0}$.
	Finally, $f$ is right $t$-exact and thus its right adjoint $f_*$ is left $t$-exact.
	Therefore, $f_*(y\otimes z^\vee) \in \C^{>0}$ and thus by hypothesis on $x$ we have
	$x \otimes f_*(y\otimes z^\vee) \in \C^{>0}$. We can then conclude that
	$$\Map_\D(z,f(x)\otimes y) \simeq \Map_\C(\mathbf{1},x \otimes f_*(y \otimes z^\vee)) \simeq 0.$$
	This shows that for any $z \in \D^{\leq 0} \cap \D_c$ the mapping space $\Map_\D(z,f(x)\otimes y)$
	vanishes and thus that $f(x)\otimes y$ lies in $\D^{>0}$, and this for all $y \in \D^{>0}$. This
	implies that $f(x)$ is of positive Tor-dimension as required.

	The second assumption follows from the projection formula too, as if $x$ is
	faithfully of positive Tor-dimension, the condition
	$f(x) \otimes y \simeq 0$ implies
	$f_*(f(x)\otimes y) \simeq x \otimes f_*(y) \simeq 0$, and in turn implies that $f_*(y)\simeq 0$.

\end{proof}

Another important feature of rigid t-structure is exactness of filtered colimits.

\begin{prop}\label{pexfiltered}
	Let $\C$ be a compactly generated stable $\s$-category with a $t$-structure
	$\C^{\leq 0} \subset \C$. We assume that the $t$-structure is compactly generated
	$$\C^{\leq 0} = \Ind(\C^{\leq 0}\cap \C_c).$$
	Then filtered colimits in $\C$ are $t$-exact.
\end{prop}

\begin{proof}
	Filtered colimits are, as any colimits, right $t$-exact. To see that they are
	also left $t$-exact we have to show that they preserve the co-connective objects.
	For a filtered diagram of co-connective objects $i \mapsto x_i$ in $\C$,
	$x=\colim{i}x_i$ is co-connective if and only if $\Map(z[1],x) \simeq 0$
	for any connective $z$. By assumption this can be checked only for $z$ a connective and
	compact object in $\C$. We thus have $\Map(z[1],x) \simeq \colim{i}\Map(z[1],x_i) \simeq 0$.
\end{proof}

\subsection{The stack of fiber \texorpdfstring{$\Theta$}{}-functors}

We come back to our $\s$-functor
$$\IP^\Theta(-) : \St_k \to (\ratcat_k)^{op}$$
which we will now refine by adding $t$-structures. For any $X \in \St_k$, the underlying $\s$-category
of $\IP^\Theta(X)$ is
$$\IP(X) = \Ind(\lim_{\Spec\, B \to X}\Parf(B))$$
the ind-completion of the $\s$-category of perfect complexes on $X$. We define
a $t$-structure on $\IP(X)$ as the limit of the standard $t$-structures
$$\IP(X)^{\leq 0} = \Ind(\lim_{\Spec\, B \to X}\Parf(B)^{\leq 0}),$$
where $\Parf(B)^{\leq 0}$ stands for the full sub-$\s$-category consisting of perfect
complexes of $B$-modules of Tor amplitude contained in $]-\s,0]$. The pair
$(\IP(X)^{\leq 0},\IP(X))$ defines a $t$-structure which is compatible with the
symmetric monoidal structure and which is also rigid in the sense of Definition \ref{d15}.
By construction, for any morphism of stacks $f : X \to Y$, the induced symmetric monoidal
$\s$-functor $f^* : \IP(Y) \to \IP(X)$ is right $t$-exact with respect to this $t$-structure.

We therefore introduce a new $\s$-category $\ratcat_{k,t}$ whose objects are pairs $(\C^\Theta,\C^{\leq 0})$
consisting of the following data.
\begin{enumerate}
	\item A rigid $\Theta$-category $\C^\Theta$.
	\item A compatible and rigid $t$-structure $\C^{\leq 0} \subset \C$.
\end{enumerate}

The $\s$-categories (which are $\s$-groupoids by rigidity)
of morphisms in $\ratcat_{k,t}$ are defined by the following cartesian square
of $\s$-categories
$$\xymatrix{
		\Fun_{\ratcat_{k,t}}((\C^\Theta,\C^{\leq 0}),(\D^\Theta,\D^{\leq 0})) \ar[r]  \ar[d] &
		\Fun_{\ratcat_k}(\C^\Theta,\D^\Theta) \ar[d] \\
		\Fun^{t-rex}_{\scat^{\otimes,Pr}_k}((\C,\C^{\leq 0}),(\D,\D^{\leq 0})) \ar[r] &
		\Fun_{\scat^{\otimes,Pr}_k}(\C,\D)
	}$$
where $\Fun^{t-rex}_{\scat^{\otimes,Pr}_k}((\C,\C^{\leq 0}),(\D,\D^{\leq 0}))$ is the full sub-$\s$-category
of $\Fun_{\scat^{\otimes,Pr}_k}(\C,\D)$ consisting of right t-exact $\s$-functors (or equivalently
$\s$-functors sending $\C^{\leq 0}$ to $\D^{\leq 0}$). The objects in $\ratcat_{k,t}$ will
simply be called \emph{rigid $\Theta$-categories with compatible $t$-structures}.

With the definitions above, the $\s$-functor $\IP^\Theta$ lifts to an $\s$-functor
$$\IP_t^\Theta : \St_k \to (\ratcat_{k,t})^{op}.$$
For sake of simplicity we will often drop the index "$t$" in the notation above, and use
$\IP^\Theta$ for this lifted $\s$-functor to $(\ratcat_{k,t})^{op}$. Similarly, objects in
$\ratcat_{k,t}$ will simply be denoted by $\C^\Theta$, and the $t$-structure part $\C^{\leq 0}$
will remain implicit in our notations. \\

The $\s$-functor $\IP^\Theta$ possesses a right adjoint, which can be described as follows.
Let $\C^\Theta \in \ratcat_{k,t}$ be a rigid $\Theta$-category with compatible $t$-structure.
We define a stack of $\s$-categories
$$\Fib_k^\Theta(\C^\Theta) : \CAlg_k^\heart \to \scat$$
by the formula
$$\Fib_k^\Theta(\C^\Theta)(B) := \Fun_{\ratcat_{k,t}}(\C^\Theta,\IP^\Theta(B)).$$
By rigidity, this stack of $\s$-categories is in fact a stack of $\s$-groupoids
(see Proposition \ref{p4} and Remark \ref{r2}), and thus is an object in $\St_k$.\\

For the specific application to Tannakian duality we will also need
a relative version of the stack $\Fib_k^\Theta(\C^\Theta)$, in order to take into account the compatibility with the
base ring $k$. For this, we start with a rigid $\Theta$-category with a compatible $t$-structure
$\C^\Theta \in \ratcat_{k,t}$, together
with a morphism in $\ratcat_{k,t}$
$$s : \IP^\Theta(k) \to \C^\Theta.$$
The stack $\Fib_k^\Theta(\IP^\Theta(k))$ possesses a canonical global point, given by the identity of
$\IP^\Theta(k)$.

\begin{df}\label{dfib}
	In this situation, the morphism $s$ is called a \emph{$k$-linear structure on $\C^\Theta$}, and
	the \emph{stack of $k$-linear fiber $\Theta$-functors} $\Fib_k^\Theta(\C^\Theta)$ is defined by the fiber sequence
	$$\Fib^\Theta_k(\C^\Theta) \to \Fib_k^\Theta(\C^\Theta) \to \Fib_k^\Theta(\IP^\Theta(k)),$$
	with respect to the canonical base point of $\Fib_k^\Theta(\IP^\Theta(k))$.
\end{df}

\section{Tannaka duality}

We work over a ground discrete commutative ring $k$.

\subsection{Tannakian \texorpdfstring{$\Theta$}{}-categories}

\begin{df}\label{d16}
	Let $\C^\Theta \in \ratcat_{k,t}$ be a rigid $\Theta$-category with $t$-structure together with
	a $k$-linear structure $s : \IP^\Theta(k) \to \C^\Theta$.
	\begin{enumerate}
		\item For any $k' \in \CAlg_k^\heart$,
		      a \emph{Tannakian fiber $\Theta$-functor over $k'$} is $\omega \in \Fib_k^\Theta(\C^\Theta)(k')$
		      such that the induced $k$-linear $\s$-functor on the underlying $\s$-categories with $t$-structures
		      $$\omega : \C \to \D(k')$$
		      defines by change of scalar a conservative and $t$-exact $k'$-linear $\s$-functor
		      $$\omega_{k'} : \widetilde{\C}_{k'} \to \D(k').$$
		\item We say that pair $(\C^\Theta,s)$
		      is \emph{Tannakian} if there exists a faithfully flat morphism of rings $k \to k'$ and
		      a Tannakian fiber $\Theta$-functor over $k'$.
	\end{enumerate}
\end{df}

The above definition requires a couple of explanations. As a start, by definition the t-structure only
exists on the underlying $\s$-category $\C$. For any $A \in \LCAlg_k$ it is extended to
$\widetilde{\C}_{A} = \D(A)\hotimes_k \C$ simply by defining
$(\widetilde{\C}_{A})^{\leq 0} \subset \widetilde{\C}_A$ to be the full sub-$\s$-category generated
by colimits by objects of the form $A \otimes_k x$ with $x \in \C^{\leq 0}$. This in particular applies to
$\widetilde{\C}_{k'}$ of the definition above.

A second important comment is that the conservativity and $t$-exactness conditions on $\omega_{k'}$
are strictly stronger than the conservativity and $t$-exactness of $\omega$ (see example
at the end of this section). This
is a major difference with the standard Tannakian duality over fields: if $k'/k$ is a field
extension the exactness of $\omega$ is in fact equivalent to the exactness of $\omega_{k'}$ thanks
to a theorem of Deligne (see \cite{Deligne} and also comments after \cite[Thm 5.4]{zbMATH06358027}
for a more direct proof). 
In the derived situation, working over general base rings,
this does not hold anymore and the correct definition of being Tannakian is to impose the conditions
on $\omega_{k'}$ and not on $\omega$ alone. \\

We fix the terminology and notations on Tannakian $\Theta$-categories in the following definition.

\begin{df}\label{d17}
	The {$\s$-category of Tannakian $\Theta$-categories over $k$} is defined to be the full
	sub-$\s$-category of $\IP^\Theta(k)/\ratcat_{k,t}$ spanned by the Tannakian pairs
	$(\C^\Theta,s)$ in the sense of Definition \ref{d16}. It is denoted by
	$\Tan_k$ and its objects will be called \emph{Tannakian $\Theta$-categories over $k$}.
\end{df}

We start with some basic properties of Tannakian $\Theta$-categories.

\begin{prop}\label{ptstruct}
	Let $\C^\Theta$ be a Tannakian $\Theta$-category over $k$ and
	$\omega : \C^\Theta \to \IP^\Theta(k')$ be a fiber functor as in Definition \ref{d16}.
	\begin{enumerate}
		\item The underlying $\s$-functor $\omega : \C \to \D(k')$ is $t$-exact and conservative.
		\item The induced $t$-structure on the underlying stable $\s$-category $\C$ is non-degenerate and bounded
		      on compact objects.
		\item For any $B \in \CAlg_k^\heart$ the base change $\C^\Theta_B$ is a Tannakian $\Theta$-category
		      over $B$.
		\item For any $B \in \CAlg_k^\heart$ the induced $t$-structure on the underlying stable
		      $\s$-category $\widetilde{\C}_{B}$ is non-degenerate and bounded on compact objects.

	\end{enumerate}
\end{prop}

\begin{proof}
	$(1)$ The $\s$-functor $\C \to \D(k')$ factors as
	$$\xymatrix{
			\C \ar[r]^-{\omega} \ar[d]_-{k'\otimes_k -}& \D(k') \\
			\C_{k'}. \ar[ru]_-{\omega_{k'}} &
		}$$
	and it is thus enough to show that $k'\otimes_k - \C \to \C_{k'}$ is $t$-exact and conservative.
	By Deligne-Lazard we can write $k'$ as a filtered colimit of projective $k$-modules, which
	shows that $k'\otimes_k-$ is $t$-exact because the $t$-structure is rigid
	(see Proposition \ref{pexfiltered}). It remains to show that $k'\otimes_k-$ is also conservative.

	Let $x \in \C$ such that $k' \otimes_k x \simeq 0$. For any compact $z \in \C_c$, the canonical morphism
	induced on the complexes of morphisms
	$$k'\otimes_k \C(z,x) \to \C(z,k'\otimes_k x)$$
	is an equivalence. As $k'$ is faithfully flat over $k$ this implies that
	$C(z,x) \simeq 0$ for any compact $z$, and thus that $x \simeq 0$. \\

	$(2)$ This follows from $(1)$ and the factorization of $\omega$ as the composition
	$\omega_{k'}(k'\otimes_k -)$.  \\

	$(3)$ We already know that the base change $\C^\Theta_B$ is a rigid $\Theta$-category over $B$.
	It remains to produce a faithfully flat extension $B'$ of $B$ and a Tannakian fiber $\Theta$-functor
	$\C_B^\Theta \to \IP^\Theta(B')$. For this we simply set $B' = k' \otimes_k B$ and
	consider the fiber $\s$-functor
	$$B\otimes_k \omega : \C_B^\Theta \to \IP^\Theta(B')$$
	obtained by base change from $k$ to $B$ of $\omega : \C^\Theta \to \IP^\Theta(k')$. It remains to
	show that the induced $B'$-linear $\s$-functor
	$$(B\otimes_k \omega)_{B'} : \C_{B'} \to \D(B')$$
	is $t$-exact and conservative, which follows from the next lemma
	applied to $f = \omega_{k'} : \C_{k'} \to \D(k')$, $k=k'$ and $B=B'$.

	\begin{lem}
		Let $f : \C \to \D$ be a colimit preserving $\s$-functor between stable compactly generated
		$k$-linear $\s$-categories endowed with $t$-structures. We assume that $f$
		is $t$-exact and conservative and that the $t$-structures are compactly generated
		in the sense of Definition \ref{d15}.
		Then, for any $B \in \CAlg_k^\heart$  the induced
		$\s$-functor obtained by base change
		$$f_B : \C_B=B\hotimes_k \C \to \D_B = B\hotimes_k \D$$
		remains $t$-exact and conservative.
	\end{lem}

	\textit{Proof of the lemma.} We contemplate the commutative diagram of $\s$-categories with $t$-structures
	$$\xymatrix{
			\C_B \ar[r]^-{f_B} \ar[d] & \D_B \ar[d] \\
			\C \ar[r]_-{f} & \D
		}$$
	where the vertical $\s$-functors are the forgetful $\s$-functors. By the definition of the induced
	$t$-structures on $\C_B$ and $\D_B$ the vertical $\s$-functors are $t$-exact and conservative.
	This automatically implies that $f_B$ is $t$-exact and conservative.
	\hfill $\Box$\\

	$(4)$ Follows from $(3)$ and $(2)$ applied to $k=B$ and $\C^\Theta_B$.

\end{proof}

We finish with the following simple example concerning the condition of being
Tannakian and the distinction with the classical situation over base fields.
We consider $\C^\Theta=\IP^\Theta(\mathbb{P}^1_k)$ as a rigid $\Theta$-category over $k$
endowed with its canonical morphism $\IP^\Theta(k) \to \C^\Theta$ induced from
$\mathbb{P}^1_k \to \Spec\, k$. We can even assume here that $k$ is an algebraically closed
field of characteristic zero.
The standard covering
$X = \Spec\, k' = \mathbb{A}^1_k\coprod \mathbb{A}^1_k \to \mathbb{P}^1_k$ induces a fiber $\s$-functor
over the ring $k'=k[t]\times k[t]$
$$\omega : \C^\Theta \to \IP^\Theta(X).$$
This $\s$-functor is $t$-exact and conservative. Moreover, we also have the extra condition
that the unit $\OO \in \C$ has no non-trivial endomorphisms
$\C(\mathbf{1},\mathbf{1}) \simeq k.$
This condition is required in the classical setting in order to define fiber functors
over field extensions of the base field. However, the base change $\s$-functor
$$\omega_{k'} : \C_{k'} \to \D(k')$$
is here not $t$-exact and not conservative, and thus
$\omega$ is not a Tannakian fiber $\Theta$-functor.
Indeed,
$\omega_{k'}$ can be identified with the pull-back along the graph of $X \to \mathbb{P}^1_k$
$$\QCoh(X\times \mathbb{P}^1_k) \to \QCoh(X).$$
This graph is a closed sub-scheme of codimension $1$ and thus this pull-back is not $t$-exact and
not conservative. This is thus an example of a $t$-exact and conservative fiber $\s$-functor
on $\IP^\Theta(\mathbb{P}^1_k)$, which is not Tannakian in the sense of Definition \ref{d16}.
The $\Theta$-category $\IP^\Theta(\mathbb{P}^1_k)$ is clearly not Tannakian in any sense, as
various points in $\mathbb{P}^1_k$ will produce non-isomorphic (even for the fpqc topology)
fiber $\s$-functors. This example also shows that the analogue of Deligne's theorem
does not hold in the $\s$-categorical setting and explains why we are forced to
impose stronger conditions on fiber $\s$-functors in order to be Tannakian.

\begin{rmk}\label{r4}
	The stronger notion of fiber functors obtained by imposing that $\omega_{k'}$ remains
	exact and conservative has already been considered in the classical setting by
	Grothendieck. It is discussed in a letter to Deligne (dated 28.12.1985) as a possible and acceptable
	solution to fill the famous "gap" found in Saavedra's thesis.
\end{rmk}

\subsection{Tannakian gerbes}

Recall from \cite{chaff} the existence of a fully faithful $\s$-functor
$$\Spec\, : (\LCAlg_k^{\geq 0})^{op} \to \St_k$$
from the opposite $\s$-category of co-connective $k$-linear $LSym$-algebras
to the $\s$-category of stacks. The essential image of this full embedding
is by definition the $\s$-category of affine stacks. This notion can
be used in order to define the higher analogue of the notion of (flat) affine gerbes.

\begin{df}\label{daffgerbe}
	A stack $X \in \St_k$ is a \emph{flat affine gerbe} if it satisfies the following two conditions.
	\begin{enumerate}
		\item The stack is connected $\pi_0(X)\simeq *$ (as $fpqc$-sheaves).
		\item For any $k' \in \CAlg_k^\heart$ and any $k'$-point $x : \Spec\, k' \to X$, the
		      group stack $\underline{aut}(x)$ over $\Spec\, k'$ of self-equivalences of $x$, is an affine
		      stack of the form $\Spec\, B$ where $B$ is a $k'$-linear co-connective $LSym$-algebra
		      which is furthermore of positive Tor-dimension as a $k'$-dg-module.
	\end{enumerate}
\end{df}

The definition above can be stated equivalently as follows. A stack $X \in \St_k$ is a flat
affine gerbe if it is locally equivalent, for the fpqc-topology, to a stack of the form
$BG$ for $G$ an affine group stack of positive Tor-dimension. \\

Flat affine gerbes can be rather pathological over general ground rings. We thus introduce
an extra condition ensuring that these are somewhat determined by their theory of perfect
complexes. This must be understood as a categorical version of the classical Adams' condition
one finds on certain Hopf algebras.

Recall that a morphism of stacks $Y \to Z$ is called a $\PP$-equivalence if the induced
$\s$-functor $\Parf(Z) \to \Parf(Y)$ is an equivalence. A stack $X \in \St_k$ is then
$\PP$-local if for any $\PP$-equivalence $Y \to Z$ the induced morphism
$\Map_{\St_k}(Z,X) \to \Map_{\St_k}(Y,X)$ is an equivalence.

\begin{df}\label{dtangerbe}
	A stack $X \in \St_k$ is a \emph{Tannakian gerbe} if it is
	a $\PP$-local flat affine gerbe.
\end{df}

By adjunction, it is immediate to see that any stack of the form $\Fib_k^\Theta(\C^\Theta)$,
for $\C^\Theta$ a rigid $k$-linear $\Theta$-category, is automatically $\PP$-local. We will see below
that it is also a flat affine gerbe when $\C^\Theta$ is Tannakian.

\subsection{The Tannaka duality theorem}

\begin{thm}\label{ttan}
	The $\s$-functor
	$$\Fib_k^\Theta : \Tan_k \to \St^{op}_k$$
	is fully faithful and its image is contained in the full sub-$\s$-category
	of Tannakian gerbes in the sense of Definition \ref{dtangerbe}.
\end{thm}

As the $\s$-functor $\Fib_k^\Theta$ possesses a right adjoint, the theorem above is
equivalent to the fact that for any $\C^\Theta \in \Tan_k$ the adjunction morphism
$$\phi : \C^\Theta \to \IP^\Theta(\Fib_k^\Theta(\C^\Theta))$$
is an equivalence of algebraic $\Theta$-categories with $t$-structures. As the forgetful $\s$-functor
from geometric $\Theta$-categories to $\s$-categories is conservative it is even
enough to show that the adjunction morphism $\phi$ above induces an (t-exact) equivalence
on the underlying $\s$-categories
$$\phi : \C \simeq \IP(\Fib_k^\Theta(\C^\Theta)).$$

\subsubsection{The neutralized case}

We start by proving the pointed, also called neutralized, version of Theorem \ref{ttan}.
We start with a $k$-linear Tannakian $\Theta$-category $\C^\Theta \in \Tan_k$
which admits a Tannakian fiber $\Theta$-functor defined over $k$
$$\omega : \C^\Theta \to \IP^\Theta(k).$$
We consider $\Fib^\Theta_{k,\omega}(\C^\Theta) \subset \Fib^\Theta_{k}$ the full sub-stack
of fiber $\Theta$-functors that are locally equivalent to $\omega$. It is equivalent to
the classifying stack $B\underline{aut}^\Theta(\omega)$, of self-equivalences of $\omega$ as a
$k$-linear $\Theta$-functor. We get this way an adjunction
$\Theta$-functor
$$\C^\Theta \to \IP^\Theta(\Fib^\Theta_k(\C^\Theta)) \to \IP^\Theta(B\underline{aut}^\Theta(\omega)).$$
The neutralized Tannakian duality statement is the following result.

\begin{prop}\label{pneutralized}
	The above $\Theta$-functor
	$$\C^\Theta \to  \IP^\Theta(B\underline{aut}^\Theta(\omega))$$
	is an equivalence of $\Theta$-categories.
\end{prop}

\begin{proof}

	We start by the following interpretation of the Tannakian fiber $\Theta$-functor.
	Note that $\omega$ induces a geometric adjunction on the geometric $\s$-categories
	of $\Theta$-algebras
	$$\omega : \Theta\text{-}\Alg(\IP^\Theta(k))_k \simeq \widetilde{\LCAlg} \leftrightarrows
		\Theta\text{-}\Alg(\C^\Theta) : \omega_*.$$
	Here $\widetilde{\LCAlg}$ is the geometric $\s$-category determined by the
	$\Theta$-structure of  $\IP^\Theta(k)$. In concrete terms it is the $\s$-functor
	$\LCAlg_k \to \scat$ sending $A$ to $\LCAlg_A = A/\LCAlg$.

	\begin{lem}\label{lpneutralized}
		There is an equivalence of algebraic $\Theta$-categories under $\C^{\Theta}$ (with compatible $t$-structures)
		$$\xymatrix{
				& \C^{\Theta}\ar[ld]_-{\omega}\ar[rd]^-{\hspace{5pt}\omega_*(\mathbf{1})\otimes -}\\
				\IP^\Theta(k)\ar[rr]^-{\omega_*}_-\sim & & \omega_*(\mathbf{1})\text{-}\Mod(\C^{\Theta}).
			}$$
	\end{lem}

	\textit{Proof of the lemma.}
	It suffices to verify that $\omega \colon \C^\Theta \to \IP^{\Theta}(k)$
	satisfies the conditions of Proposition \ref{p6} to get the equivalence as wanted (the t-exactness property
	of this equivalence is easy to check).
	As dualizable objects are preserved by symmetric monoidal $\s$-functors,
	$\omega$ preserves compact objects.
	This implies that its right adjoint $\omega_* \colon \IP^\Theta(k) \to \C^\Theta$ preserves colimits,
	so in particular geometric realizations. Condition $(2)$ of Proposition \ref{p6} is
	obvious when $x$ is a dualizable object, because we have for any $z \in T$
	\begin{align*}
		\Map_{T}(z,x \otimes \omega_*(y)) & \simeq \Map_{T}(z\otimes x^\vee,\omega_*(y)) \simeq
		\Map_T(\omega(z) \otimes \omega(x)^\vee,y)                                                                                    \\
		                                  & \simeq\Map_T(\omega(z),\omega(x)\otimes y) \simeq \Map_T(z,\omega_*(\omega(x)\otimes y)).\end{align*}
	The general case follows by writing $x$ as a colimit of compact
	and thus dualizable objects.
	\hfill $\Box$ \\

	We now use the previous lemma to describe the stack
	$B\underline{aut}^\Theta(\omega)$ in more detail.
	Let us write
	$$
		B := \omega_*(\mathbf{1})\in \TCAlg(\C^{\Theta})_k
	$$
	and let $B^*\colon \Delta_+^{op}\to \TCAlg(T^{\Theta})_k$ be
	the augmented cosimplicial diagram given by the co-nerve of the map
	$\mathbf{1}\to B$ (so $B^{-1}=\mathbf{1}$ and $B^0=B$).
	We obtain an augmented cosimplicial diagram of rigid $\Theta$-categories
	$$
		B^*\text{-}\Mod(\C^{\Theta}) : \Delta_+ \longrightarrow \C^{\Theta}/\ratcat_{k,t},
	$$
	sending $n$ to $B^n\text{-}\Mod(\C^{\Theta})$.
	By Proposition \ref{p5}, the co-Segal maps exhibit each
	$B^n\text{-}\Mod(\C^{\Theta})$ as the $(n+1)$-fold coproduct
	of $B\text{-}\Mod(\C^{\Theta})$ in $\C^{\Theta}/\ratcat_{k,t}$.
	It follows that the simplicial diagram of stacks of fiber $\Theta$-functors
	$$
		G_*:=\Fib^{\Theta}_k(B^*\text{-}\Mod(\C^{\Theta}))
	$$
	is equivalent to the nerve of the map
	$\Fib^{\Theta}_k(B\text{-}\Mod(\C^{\Theta}))\to \Fib^{\Theta}_k(\C^{\Theta})$.
	By Lemma \ref{lpneutralized}, this is equivalent to the nerve of the base point
	$x\colon \ast\to \Fib_k^{\Theta}(\C^{\Theta})$ corresponding to $\omega$.
	Consequently, we obtain an equivalence of group stacks
	$$
		\underline{aut}^\Theta(\omega)\simeq \Fib_k^{\Theta}\big(B^{\otimes 2}\text{-}\Mod(\C^{\Theta})\big)=: G
	$$
	where the group structure on $G$ is encoded by the simplicial diagram $G_*$
	(in particular, $G_n\simeq G^{\times n}$ via the Segal maps).
	The stack $G$ can be identified more explicitly as follows.

	\begin{lem}\label{lpneutralized2}
		Then the stack of $\Theta$-self-automorphisms of its fiber functor $\omega$
		is an affine stack, given by
		$$
			\underline{aut}^\Theta(\omega) \simeq \Spec\, \omega(B).
		$$
		In addition, the $k$-linear $\LSym$-algebra $\omega(B)$ has positive Tor-dimension over $k$.
	\end{lem}

	\begin{proof}[Proof of the lemma]
		Let $\omega_*(\mathbf{1})\otimes B\to\omega_*(\omega(B))$ be the natural map
		of $\LSym$-algebras adjoint to the map
		$\omega(\omega_*(\mathbf{1}))\otimes \omega(B)\to \mathbf{1}\otimes \omega(B)$.
		This is an equivalence by the projection formula.
		Lemma \ref{lpneutralized} therefore gives an equivalence of rigid $\Theta$-categories over $k$
		$$
			B^{\otimes 2}\text{-}\Mod(\C^{\Theta})\simeq \omega(B)\text{-}\Mod(\IP^\Theta(k)).
		$$
		We now note that the stack of $\Theta$-fiber functors of
		$\omega(B)\text{-}\Mod(\IP^\Theta(k))$ is equivalent to $\Spec\, \omega(B)$
		by Proposition \ref{p5}.

		To see that $\omega(B)$ has positive Tor-dimension, let $E$ be a
		coconnective complex of $k$-modules.
		Then the projection formula shows that
		$$E \otimes \omega(B)\simeq \omega(\omega_*(E))$$
		remains coconnective,
		since $\omega$ is t-exact and $\omega_*$ is (hence) left t-exact.
	\end{proof}

	All in all, we see that $B\underline{aut}^\Theta(\omega)\simeq BG$ where
	$G=\Spec\, \omega(B)$ is the group stack whose group structure
	is encoded by the simplicial diagram $G_*$. \\

	We are now ready to prove the proposition: the induced $\s$-functor
	$$\C \to \IP(B\underline{aut}^\Theta(\omega))$$
	is an equivalence of $\s$-categories. By rigidity it is even
	enough to prove that the induced $\s$-functor induces an equivalence
	on the $\s$-categories of rigid, or compact, objects.

	The unit map fits into a natural transformation of an
	augmented cosimplicial diagram of stable, rigid symmetric monoidal $\s$-categories and stable (exact) symmetric
	monoidal $\s$-functors
	$$\xymatrix@C=1.5pc{
				\C^{rig}\ar[r]\ar[d]_-{\beta} &
				B\text{-}\Mod(\C^{\Theta})^{rig}\ar@<3pt>[r]\ar@<-3pt>[r]\ar[d]^-{\beta_0} &
				B^{\otimes 2}\text{-}\Mod(\C^{\Theta})^{rig}\ar[r]\ar@<6pt>[r]\ar@<-6pt>[r]\ar[d]^-{\beta_1}  &
				\dots\\
				\Parf(BG)\ar[r] &
				\Parf(k) \ar@<1ex>[r]\ar@<-1ex>[r] &
				\Parf(G) \ar[r]\ar@<6pt>[r]\ar@<-6pt>[r] &
				\dots
			}$$
	The bottom row is a limit diagram by definition of $BG$.
	For the top row, note that $B$ has positive Tor-dimension because
	(by Lemma \ref{lpneutralized2}) $\omega(B)$ has positive Tor-dimension
	and $\omega$ is $t$-exact and conservative.
	In addition, $B\otimes -\colon \C\to B\text{-}\Mod(\C)$ is conservative,
	since it is equivalent to $\omega$ by Lemma \ref{lpneutralized}.
	An abstract version of flat descent, for which we refer to Proposition \ref{pa},
	therefore shows that the top row restricts to an equivalence on
	eventually co-connective objects
	$$
		\C^{>-\infty} \simeq \lim_{n\in \Delta}\big(B^*\text{-}\Mod(\C^{>-\infty})\big).
	$$
	Since dualizable objects in $\C$ are bounded for the $t$-structure (see Proposition \ref{ptstruct}),
	we deduce that the top row is also a limit diagram.

	For each $n\geq 0$, the functor
	$\beta_n\colon B^{\otimes 1+n}\text{-}\Mod(\C)\longrightarrow \Parf(G^{\times n})$
	can be identified as follows.
	By the same projection formula argument as in the proof of Lemma \ref{lpneutralized2}, there
	is a symmetric monoidal equivalence
	$$
		B^{\otimes 1+n}\text{-}\Mod(\C)\simeq \omega(B)^{\otimes n}\text{-}\Mod.
	$$
	By construction, this equivalence identifies $\beta_n$ with
	the canonical symmetric monoidal left adjoint $\s$-functor
	$$
		\OO\otimes_{\omega(B)^{\otimes n}} -\colon
		\omega(B)^{\otimes n}\text{-}\Mod^{rig}\longrightarrow
		\Parf(G^{\times n}) \simeq \Parf(\Spec\, \omega(B)^{\otimes n})
	$$
	coming from the canonical equivalence, as an $E_\s$-algebra,
	between $\omega(B)^{\otimes n}$ and the endomorphisms of the
	unit $\OO\in \Parf(\Spec\, \omega(B)^{\otimes n})$. This $\s$-functor
	is obviously fully faithful on the single object $\omega(B)^{\otimes B}$, and thus
	on all rigid objects as well.
	In addition, $\beta_0$ is evidently an equivalence.
	It follows that the induced functor on limits over $\Delta$
	$$
		\beta_{T^\Theta} \colon \C^{rig}\xrightarrow{\simeq} \Parf(BG)
	$$
	is an equivalence as well and finishes the proof of the proposition.
\end{proof}

The next corollary is taken from the proof of the last proposition.

\begin{cor}\label{cpneutralized}
	Keeping the notations as above, the stack
	$B\underline{aut}^\Theta(\omega)$ is a flat affine gerbe over $k$.
\end{cor}

\subsubsection{The neutral case}

We keep the same situation as in the previous section, with a Tannakian $\Theta$-category
$\C^\Theta$ over $k$, endowed with a Tannakian fiber $\Theta$-functor
$$\omega : \C^\Theta \to \IP^\Theta(k).$$

\begin{prop}\label{pneutral}
	With the notation above the natural
	inclusion of stacks $B\underline{aut}^\Theta(\omega) \subset \Fib_k^\Theta(\C^\Theta)$
	is an equivalence.
\end{prop}

\begin{proof}
	We have to prove that for any $k' \in \LCAlg_k$ and any (possibly non-Tannakian)
	fiber $\Theta$-functor $\omega' : \C^\Theta \to \IP^\Theta(k')$,
	$k'\otimes_k \omega$ and $\omega'$ are locally equivalent for the fpqc topology on $k'$.
	Replacing $k$ by $k'$ and $\C^\Theta$ by $\C^\Theta_{k'}$ (see Proposition \ref{ptstruct})
	we can always assume that $k'=k$. We thus have to show that any
	fiber $\Theta$-functor $\omega'$ over $k$ becomes equivalent to $\omega$
	in $\Fib_k^{\Theta}(\C^\Theta)(k')$ for some faithfully flat extension $k'/k$.

	For this, we consider the stack $\underline{eq}^\Theta(\omega,\omega')$, of equivalences
	between $\omega$ and $\omega'$. This is the stack of paths between the two global sections $\omega$ and
	$\omega'$ of $\Fib^\Theta_k(\C^\Theta)$.

	\begin{lem}\label{lpneutral}
		The stack $\underline{eq}^\Theta(\omega,\omega')$ is an affine stack of the
		form $\Spec\, B_0$, where $B_0$ is a coconnective $LSym$-algebra faithfully of positive Tor-dimension
		over $k$.
	\end{lem}

	\begin{proof}[Proof of the lemma] We already know the existence of a
		triangle of algebraic $\Theta$-categories over $k$
		$$\xymatrix{
				& \C^{\Theta}\ar[ld]_-{\omega}\ar[rd]^-{\hspace{5pt}\omega_*(\mathbf{1})\otimes -}\\
				\IP^\Theta(k)\ar[rr]^-{\omega_*}_-\sim & & \omega_*(\mathbf{1})\text{-}\Mod(\C^{\Theta}).
			}$$
		This implies that the natural transformation of $k$-linear $\Theta$-functors $\omega \to \omega'$
		can be computed as the space of morphisms in $\C^\Theta/\ratcat_{k,t}$, from
		$\omega_*(\mathbf{1})-\Mod(\C^\Theta)$ to $\omega' : \C^\Theta \to \IP^\Theta(k)$.
		From  Proposition \ref{p5} we thus see that the stack $\underline{eq}^\Theta(\omega,\omega')$
		can be described as the $\s$-functor $\CAlg^\heart_k \to \T$ sending $R$ to
		$$\Map_{\TCAlg(\C^\Theta)}(\omega_*(\mathbf{1}),\omega'_*(R)) \simeq
			\Map_{\LCAlg_k}(\omega'(\omega_*(\mathbf{1})),R).$$
		In other words we have $\underline{eq}^\Theta(\omega,\omega') \simeq \Spec\, B_0$ where
		$B_0 = \omega'(\omega_*(\mathbf{1}))$.

		We have seen that $\omega_*(\mathbf{1})$ is of positive Tor-dimension. Moreover
		$B = \omega(\omega_*(\mathbf{1}))$ contains $k$ as a direct factor (as a $k$-module), and thus
		is faithfully of positive Tor-dimension. The conservativity and $t$-exactness of $\omega$ therefore
		implies that $\omega_*(\mathbf{1})$ is also faithfully of positive Tor-dimension.
		Moreover, the $k$-linear structure $s : \IP(k) \to \C$ is by definition a section of $\omega'$.
		As a result, we see that $\omega_*'$ is a section of $s_*$ (the right adjoint of $s$). This
		implies that $\omega'_*$ is automatically conservative.
		We can then apply Proposition \ref{p7} to see that
		$B_0 = \omega'(\omega_*(\mathbf{1}))$ also is faithfully of positive Tor-dimension over $k$
		as required.
	\end{proof}

	To finish the proof of the proposition we have to prove that the structural morphism
	$X = \Spec\, B \to \Spec\, k$, of any affine stack $X$ with $B$ faithfully of positive Tor-dimension,
	is an fpqc epimorphism. In other words, we need to prove the existence of a faithfully flat extension
	$k'/k$ together with a morphism of $k$-linear $LSym$-algebras $B \to k'$. This can be achieved by
	considering a cofibrant cosimplicial model for $B$ for the model category structure on cosimplicial
	commutative $k$-algebras (see \cite{chaff}). We know that such a cofibrant model can be chosen to be
	a cellular object with respect to the canonical generating cofibrations.
	We consider the natural augmentation $B \to B^0$ and its fiber $B^{>0}$. Passing to the normalized
	complexes we find a short exact sequence of complexes of $k$-modules $B^{>0} \to B \to B^0$, with
	$B^{>0}$ being a cofibrant complex of $k$-modules concentrated in degree $[1,\s[$. It is thus
	of Tor-dimension strictly positive. We deduce from this  and the positive Tor-dimension
	condition on $B$ that $B^0$ must be of positive Tor-dimension
	as well. As $B^0$ is discrete it is thus a flat $k$-algebra. Moreover, if $M$ is
	a discrete $k$-module, $B \otimes_k M$ can be computed as the totalization
	of the cosimplicial $k$-module $n\mapsto B^n\otimes_k M$. If $B^0\otimes_k M \simeq 0$, then
	for any $n$ $B^n\otimes_k M$ must also vanish. As a result we have $B\otimes_k M \simeq 0$ and
	therefore $M\simeq 0$ by the faithfulness assumption on $B$. This shows that $B_0$ is not only flat
	over $k$ but is a faithfully flat cover. The augmentation $B \to B_0$ provides the
	point of $\Spec\, B$ with values in a faithfully flat extension of $k$ as required.

\end{proof}

\begin{cor}\label{cpneutral}
	We keep the notations of Proposition \ref{pneutral}.
	\begin{enumerate}
		\item The stack $\Fib^\Theta_k(\C^\Theta)$ is a Tannakian gerbe.
		\item For any Tannakian $\Theta$-category $\C^\Theta \in \Tan_k$, if
		      $\C^\Theta$ possesses a Tannakian fiber $\Theta$-functor over $k$, then the adjunction morphism
		      $$\C^\Theta \to \IP^\Theta(\Fib^\Theta_k(\C^\Theta))$$
		      is an equivalence of rigid $\Theta$-categories.
	\end{enumerate}

\end{cor}

\begin{proof}[Proof of the corollary]
	$(1)$
	This is immediate as we know from Proposition \ref{cpneutralized} that $B\underline{aut}^\Theta(\omega)$
	is a flat affine gerbe, and $\Fib^\Theta_k(\C^\Theta)$ is $\PP$-local by construction.

	$(2)$ Combine both propositions \ref{pneutral} and \ref{pneutralized}.
\end{proof}

\subsubsection{The general case}

We can now prove Theorem \ref{ttan}. We let $\C^\Theta \in \Tan_k$ be a Tannakian
$\Theta$-category over $k$. Let $k'/k$ be a faithfully flat extension such that $\C_{k'}^\Theta$ admits
a Tannakian fiber $\Theta$-functor over $k'$. We consider the cosimplicial
$k$-algebra $R^*$ which is the conerve of $k \to k'$ ($R^n = (k')^{\otimes_k n}$) In the $\s$-category
	of stacks $X_*=\Spec\, R^* \to \Spec\, k$ induces an equivalence
	on geometric realization
$$\colim{n}X_n \simeq \Spec\, k.$$

	We have the adjunction morphism
$$\phi : \C^\Theta \to \IP^\Theta(\Fib_k^\Theta(\C^\Theta))$$
	and we must show that $\phi$ is an equivalence. For this, we can forget the $\Theta$ structures
	and simply prove that the underlying $\s$-functor
$$\phi : \C \to \IP(\F)$$
	is an equivalence, where $\F = \Fib_k^\Theta(\C^\Theta)$. Restricting
	on compact (or equivalently rigid) objects it will be enough to show that the induced $\s$-functor
$$\phi : \C^{rig} \to \Parf(\F)$$
	is an equivalence of small stable and Morita complete $\s$-categories.
	For this, we use
	descent along $R^*$. We have a first coaugmented cosimplicial diagram of $\s$-categories, obtained
	by tensoring $\C$ with $R^*$. As $\C$ is compactly generated we know that it has fpqc descent
	(see \cite[Prop. 2.7]{MR2957304}) and thus the canonical $\s$-functor
$$\C \longrightarrow \lim_{n}\C_{R^n}$$
	is an equivalence of $\s$-categories. Considering rigid objects we find an equivalence of
	small $\s$-categories
$$\C^{rig} \longrightarrow \lim_{n}(\C_{R^n})^{rig},$$
	where $\hotimes_k$ means here the tensor product of Morita complete small stable $k$-linear
$\s$-categories.

	Similarly, the simplicial affine scheme $X_* = \Spec\, R^*$ provides an equivalence
$$\colim{n}X_n \times \F \simeq \F,$$
	and thus a corresponding
$\s$-functor on the $\s$-categories of perfect complexes
$$\Parf(\F) \longrightarrow \lim_{n} \Parf(X_n \times \F)$$
	is also an equivalence.

	The construction $\Fib_-^\Theta$ provides a natural transformation between these two
	coaugmented cosimplicial diagrams of small $\s$-categories, and provides a commutative square on the
	respective limits
$$\xymatrix{
	\C^{rig} \ar[r]^-{\phi} \ar[d] & \Parf(\F) \ar[d] \\
	\lim_n (\C_{R^n})^{rig} \ar[r] & \lim_{n} \Parf(X_n \times \F).
}$$
	The vertical $\s$-functors are equivalences by fpqc descent, and moreover the bottom horizontal $\s$-functor
	is induced by a levelwise equivalence in the cosimplicial direction thanks to Corollary \ref{cpneutral} $(2)$.
	It is therefore also an equivalence and we conclude that $\phi$ is an equivalence of small $\s$-categories
	as required. This finishes the proof of the fully faithful assumption of  Theorem \ref{ttan}.
	In order to finish the proof we need to show that $\Fib_k^\Theta(\C^\Theta)$ is a Tannakian gerbe.
	But its base change along $k \to k'$ is $\Fib_{k'}^\Theta(\C^\Theta)$, which is a Tannakian
	gerbe over $k'$ by Corollary \ref{cpneutral} $(1)$. As being a Tannakian gerbe is local for the fpqc
	topology on $k$, we have that $\Fib_k^\Theta(\C^\Theta)$ is indeed a Tannakian gerbe.

	\appendix

	\section{Models for \texorpdfstring{$k$}{k}-linear \texorpdfstring{$\s$}{∞}-categories}\label{app}
	
	For a commutative ring $k$, we let $\dgcat_k$ be the $\s$-category of $k$-linear dg-categories, that is, the $\s$-category corresponding to the Dwyer--Kan model structure on the category $dgcat_k$ of categories enriched in complexes of $k$-modules. Some of our constructions make use of another description of $\dgcat_k$, using the theory of $\infty$-categories enriched over $\D(k)$ from \cite{MR3345192}, which we briefly recall here.
	
	For any monoidal $\s$-category $(\A, \otimes)$ and any set $S$, there is an $\s$-category $Cat_S(\A)$ of $\A$-enriched categories with fixed set of objects $S$. Explicitly, $Cat_S(\A)$ is the $\s$-category of algebras over an operad (in sets) with objects $(x, y)\in S\times S$ and multi-morphisms $(x_1, y_1), \dots, (x_n, y_n)\to (x_n, y_1)$ whenever $x_i=y_{i+1}$ for all $1\leq i\leq n-1$.
	Every map of sets $S\to S'$ induces an natural map of operads and hence a natural restriction map $Cat_{S'}(\A)\to Cat_S(\A)$. The Grothendieck construction then gives a cartesian fibration that we will denote
	$$
	Cat(\A)\to Set.
	$$
	When $\A$ is an ordinary category, $Cat(\A)$ is precisely the category of $\A$-enriched categories; in general, an object $\C\in Cat(\A)$ is given by a set of objects, together with mapping objects $\C(x, y)\in \A$ for each $x, y\in S$, equipped with homotopy-coherent compositions and units. 
	
	\begin{rmk}\label{r5}
	Suppose that $\A$ is a presentable monoidal $\s$-category. For each set $S$, we then obtain a monadic adjunction
	$$
	Cat_S(\A)\leftrightarrows \Fun(S\times S, \A)
	$$
	where the right adjoint simply sends $\C$ to the collection of mapping objects $\{\C(x, y)\}_{x, y}$. Every object in $Cat_S(\A)$ can therefore be written as the geometric realisation of a simplicial diagram of free $\A$-enriched categories with set of objects $S$.
	\end{rmk}	
	
	Every lax monoidal $\s$-functor $F\colon \A\to \B$ induces a functor 
	$$
	F_*\colon Cat(\A)\to Cat(\B)
	$$
	given by $F$ on mapping objects. By applying this to $[1_{\A}, -]\colon \A\to Set$, we can associate to each $\C\in Cat(\A)$ a homotopy category $[\C]$. By inverting the maps in $Cat(\A)$ that are fully faithful and induce essentially surjective functors on homotopy categories, we obtain the $\s$-category $Cat_\infty(\A)$ of $\A$-enriched $\s$-categories \cite[Thm.~5.3.17]{MR3345192}. The functor $F_*$ induces a natural functor $F_*\colon Cat_\infty(\A)\to Cat_\infty(\B)$.
	
	Let us note that when $\A$ is symmetric monoidal, then $Cat(\A)$ inherits a symmetric monoidal structure, taking the product of sets of objects and the tensor product of mapping objects in $\A$. This descends to a symmetric monoidal structure on $Cat_\infty(\A)$ \cite[Cor.~5.7.12]{MR3345192}. A (lax) symmetric monoidal $\s$-functor $F\colon \A\to\B$ induces a (lax) symmetric monoidal $\s$-functor $F_*\colon Cat_\infty(\A)\to Cat_\infty(\B)$.\\
	
	Finally, suppose that $\M$ is a combinatorial monoidal model category satisfying the monoid axiom, with associated $\infty$-category $\mathbf{M}$. Then the category $Cat(\M)$ of $\M$-enriched categories carries a Dwyer--Kan model structure by the main result of \cite{zbMATH06451815}. The composite $\s$-functor
	$$
	Cat(\M)\to Cat(\mathbf{M})\to Cat_\infty(\mathbf{M})
	$$
	is then the univeral $\s$-functor inverting the weak equivalences in the Dwyer--Kan model structure \cite{MR3402334}. If $\M$ is symmetric monoidal, then the tensor $Cat(\M)$ inherits a tensor product, whose restriction to locally cofibrant enriched categories (i.e. with cofibrant Hom's) preserves Dwyer--Kan equivalences in each variable. The above composite functor then induces a symmetric monoidal equivalence of $\s$-categories.
	
	We now apply this to the model category $C(k)$ of complexes of $k$-modules, whose associated $\s$-category is $\dg_k=\D(k)$. It follows that the functor $Cat(C(k))\to Cat_\infty(\D(k))$ induces a symmetric monoidal equivalence
	$$
	\dgcat_k\simeq Cat_\infty(\D(k)).
	$$
	We can also apply this to the model structure on the category $\Mod_k^{\sc}$ of simplicial-cosimplicial $k$-modules, whose associated $\s$-category comes with an equivalence $\scdg_k\simeq \dg_k=\D(k)$ given by the $Tot$ functor. Lemma \ref{lsc1} implies that there exists a Dwyer--Kan model structure on categories enriched over $\Mod_k^{sc}$. Let us write $\sccat_k$ for the associated $\s$-category. 
	
	The lax monoidal functor $Tot\colon \Mod_k^{sc}\to C(k)$ induces a functor $Tot_*\colon Cat(\Mod_k^{sc})\to Cat(C(k))$ on enriched categories. This functor preserves Dwyer--Kan equivalences and hence descends to an $\s$-functor $Tot_*\colon \sccat_k\to \dgcat_k$ on $\infty$-categories. 
	
	\begin{prop}\label{psc1}
	The $\s$-functor $Tot_*\colon \sccat_k\to \dgcat_k$ fits into a commuting square of symmetric monoidal equivalences of $\s$-categories
	$$\xymatrix{
	\sccat_k\ar[r]^-{Tot_*}_-{\sim}\ar[d]_-{\sim} & \dgcat_k\ar[d]^-{\sim}\\
	Cat_\infty(\scdg_k)\ar[r]^-{Tot_*}_-{\sim} & Cat_\infty(\dg_k).
	}$$
	In particular, it inherits the natural structure of a symmetric monoidal equivalence.
	\end{prop}
	\begin{proof}
	Without symmetric monoidal structures, the existence of the above commuting square follows by the universal properties of $\sccat_k$ and $\dgcat_k$. The vertical functors have the structure of symmetric monoidal equivalences by the discussion above. Using that the $\s$-functor $Tot\colon \scdg_k\to \dg_k$ has the structure of a symmetric monoidal equivalence by Remark \ref{rsc0}, it follows that the bottom functor is a symmetric monoidal equivalence.
	\end{proof}

	\section{Positive Tor-dimension and descent}

	Let $\C$ be a stable presentable symmetric monoidal $\s$-category endowed with
	a non-degenerate and multiplicative t-structure. For a morphism of commutative algebras
$u \colon \mathbf{1} \to B$ in $\C$, we can consider the co-nerve of $u$, which is a coaugmented
	cosimplicial object
$$CN(u)^* \colon \Delta_+ \longrightarrow \CAlg(\C)$$
	sending $n\geq -1$ to $B^{\otimes n+1}$.
	Tensoring along $\mathbf{1} \to CN(u)^*$ yields a colimit preserving $\s$-functor
$$\psi \colon \C=\mathbf{1}\text{-}\Mod(\C) \to \lim_{n\in \Delta}(CN(u)^n\text{-}\Mod(\C)).$$
	The right adjoint to this $\s$-functor is obtained as the composition
$$\xymatrix{
	\lim_{n\in \Delta}\big(CN(u)^n\text{-}\Mod(\C)\big) \ar[r] &  \C^{\Delta} \ar[r]^-{\lim} & \C}$$
	where the first $\s$-functor is the levelwise forgetful $\s$-functor to $\C$.

	We now assume that $B$ has positive Tor-dimension. That is, the $\s$-functor $M \mapsto B\otimes M$
	preserves the sub-$\s$-category $\C^{[0,\s[} \subset \C$ of coconnective objects with respect to the
$t$-structure. We will denote by $\C^{>-\s}$ the full sub-$\s$-category
	of eventually coconnective objects, that is, the union of sub-$\s$-categories
$$\bigcup_{a <0} \C^{[a,\s[} \subset \C.$$
	Similarly, for $B \in \CAlg(\C)$ we denote by
$B\text{-}\Mod(\C)^{>-\s} \subset B\text{-}\Mod(\C)$ the full sub-$\s$-category
	of modules whose underlying objects lie in $\C^{>-\s}$.

	\begin{prop}\label{pa}
	Assume that $B \in \CAlg(\C)$ is of positive Tor-dimension and that
$B\otimes - \colon \C^{>-\s} \to \C^{>-\s}$ is conservative. Then the $\s$-functor
$$\psi \colon \C^{>-\s} \to  \lim_{n\in \Delta}\big(CN(u)^n\text{-}\Mod(\C)^{>-\s}\big)$$
	is an equivalence of $\s$-categories.
	\end{prop}

	\begin{proof}
	Let us first assume that $B$ is augmented via a morphism of
	commutative algebras $B \to \mathbf{1}$. In this case, the constant diagram
$\mathbf{1}$ becomes a homotopy retract of the cosimplicial diagram $CN(u)^*$. The augmentation
	induces a retraction $CN(u)^* \to \mathbf{1}$, and the composition
$CN(u)^* \to \mathbf{1} \to CN(u)^*$ is simplicially homotopic to the identity as a morphism
	of cosimplicial objects in $\CAlg(\C)$. This implies that
	the cosimplicial diagram of categories $CN(u)^*\text{-}\Mod(\C)$ is homotopy equivalent to the constant
	diagram $T$, and thus that we have
$$T \simeq \lim_n CN(u)^n\text{-}\Mod(\C).$$
	In this special case, the proposition holds even without the restriction to $\C^{>-\s}$ and without
	the positive Tor-dimension condition, and without any need of a t-structure: it remains true
	for any augmented commutative algebra $B$ in a stable presentable symmetric monoidal $\s$-category.

	Let us now treat the general case. We first observe that $B \otimes -$ commutes with
	limits of diagrams $x_* \colon \Delta \to \C^{[a,\s[}$, that is, limits of uniformly bounded below
	cosimplicial diagrams. Indeed, in this case, for all $i$ there is a $k$, depending on $a$ and $i$ only,
	such that
$$\lim_n(x_n) \to \lim_{n\leq k}(x_n)$$
	induces an equivalence on $\tau^{\geq i}$. As $B$ is of positive Tor-dimension the same
	holds for the limit $\lim(B\otimes x_n)$ instead. Because $B\otimes-$ commutes with finite limits,
	we see that the canonical morphism
$$B\otimes \lim_n(x_n) \to \lim_n(B\otimes x_n)$$
	is an equivalence on all truncations $\tau^{\geq i}$ for all $i$, and thus must be an equivalence in $T$.

	Because $B\otimes -$ is conservative and commutes with the involved limits,
	we can base change to $B$ to prove this last statement. After base change the statement is true
	as it is related to the co-nerve of $B \to B\otimes B$ inside $B\text{-}\Mod(\C)$, which is augmented via
	the multiplication map $B\otimes B \to B$.
\end{proof}

\bibliographystyle{alpha}
\bibliography{Biblio.bib}

\noindent Joost Nuiten, {\sc IMT,  Université de Toulouse, Toulouse (France)}\\
Joost.Nuiten@math.univ-toulouse.fr \\

\noindent Bertrand Toen, {\sc IMT, CNRS, Université de Toulouse, Toulouse (France)}\\
Bertrand.Toen@math.univ-toulouse.fr \\

\noindent Gabriele Vezzosi, {\sc  Dipartimento di Matematica ed Informatica U. Dini,
		Università di Firenze, Firenze (Italy)}\\
gabriele.vezzosi@unifi.it \\

\end{document}